\documentclass[11pt,a4paper]{amsart}
\usepackage[utf8]{inputenc}
\usepackage[T1]{fontenc}
\usepackage{amsmath,amssymb,amsthm,mathtools}
\usepackage{enumitem}
\usepackage{xcolor}
\usepackage[margin=1.1in]{geometry}

\usepackage{microtype}
\usepackage[
    colorlinks=true,
    linkcolor=blue!50!black,
    citecolor=blue!50!black,
    urlcolor=blue!50!black
]{hyperref}

\hypersetup{
  pdftitle={The Omega-adic Topology, Linearly Compact Modules and Matlis--Macdonald Duality},
  pdfauthor={N. Caro-Tuesta},
  pdfsubject={Commutative Algebra and Topological Duality},
  pdfkeywords={Linearly compact modules, Omega-adic topology, Matlis duality, Macdonald duality, topological Morita duality, pro-categories, derived completion}
}

\theoremstyle{plain}
\newtheorem{theorem}{Theorem}[subsection]

\newtheorem{lemma}[theorem]{Lemma}
\newtheorem{proposition}[theorem]{Proposition}
\newtheorem{corollary}[theorem]{Corollary}
\theoremstyle{definition}
\newtheorem{definition}[theorem]{Definition}
\newtheorem{example}[theorem]{Example}
\newtheorem{counterexample}[theorem]{Counterexample}
\theoremstyle{remark}
\newtheorem{remark}[theorem]{Remark}

\newcommand{\Om}{\Omega}
\newcommand{\Ical}{\mathcal{I}}

\newcommand{\Rs}{R^{*}}
\newcommand{\LR}{\mathcal{L}_R}
\newcommand{\Dual}{\mathrm{D}}
\newcommand{\frm}{\mathfrak{m}}
\newcommand{\frn}{\mathfrak{n}}
\newcommand{\fra}{\mathfrak{a}}
\newcommand{\frp}{\mathfrak{p}}

\DeclareMathOperator{\Hom}{Hom}
\DeclareMathOperator{\Ann}{Ann}
\DeclareMathOperator{\Supp}{Supp}
\DeclareMathOperator{\Soc}{Soc}

\title{The $\Om$-adic topology, linearly compact modules and Matlis--Macdonald duality}
\author{N.~Caro-Tuesta}
\address{Department of Mathematics, Federal University of Para\'iba (UFPB), Jo\~ao Pessoa, Brazil}
\email{napoleon.caro.tuesta@academico.ufpb.br}

\date{December 15, 2026}

\begin{document}

\begin{abstract}
Let $R$ be a nonzero commutative Noetherian ring
and $\Omega$ its set of maximal ideals. Assume that
$R$ is equipped with the $\Omega$-adic topology,
that is, the linear topology whose basis at zero
consists of finite intersections of powers of
maximal ideals. We characterize Hausdorff
linearly compact $R$-modules as inverse limits of
discrete Artinian modules and show that their
category $\mathcal L_R$ is co-Grothendieck, with
injective cogenerator
$\prod_{\mathfrak m\in\Omega}E_R(R/\mathfrak m)$.
The canonical map from the $\Omega$-adic completion
of $R$ onto $\prod_{\mathfrak m\in\Omega}R/\mathfrak m$
is a projective cover in $\mathcal L_R$. We further
prove that an $\Omega$-adically separated module is
Matlis reflexive if and only if it is finitely generated
and $\Omega$-adically complete.

We identify $\mathcal L_R$ with the pro-category of
Artinian $R$-modules and establish a global form of
Matlis--Macdonald duality, yielding an equivalence
between $\mathcal L_R$ and the opposite of the product
of the module categories over the completed local rings
of $R$. We relate this duality to the general theory
of topological Morita duality and develop its categorical,
monoidal and derived consequences. In the transported
symmetric monoidal structure, the dualizable objects,
equivalently those for which tensoring admits a right
adjoint, are precisely the products of finite powers
of the local injective envelopes, with no uniform bound
required on the multiplicities. The monoidal product
admits a description in terms of Hom modules endowed
with the topology of pointwise convergence.

Finally, derived $\Omega$-adic completion in
$D(\mathcal L_R)$ is a reflector onto the full
subcategory of complexes with profinite cohomology,
and the resulting local homology of modules is computed
by inverse limits of Tor modules. After forgetting
the topologies, this construction is naturally
isomorphic to algebraic derived $\Omega$-adic completion.
We establish its compatibility with the global MGM
equivalence and show that, when $R$ has infinite Krull
dimension, the derived completion of a single module
may have unbounded cohomology.
\end{abstract}

\maketitle

\begin{center}
\emph{This paper is dedicated to Roberto Callejas Bedregal, in memoriam.}
\end{center}

\section*{Introduction}

Linear compactness provides an algebraic analogue of
compactness that is particularly well suited to the study
of topological modules and duality theories. Introduced
in the context of topological vector spaces
and developed for modules by Zelinsky \cite{Ze}
and Leptin \cite{Le,Le2}, the notion plays a fundamental
role in the work of Macdonald \cite{Ma}.
Over a complete Noetherian local ring, Macdonald
characterized linearly compact modules as inverse limits
of Artinian modules and established a duality between
linearly compact modules and arbitrary modules, extending
the classical Matlis duality \cite{Matlis} between finitely generated
and Artinian modules. Fakhruddin \cite[Theorems~2.1, 2.3 and~2.5]{Fa}
established the Artinian inverse-limit characterization and local
decomposition over Noetherian $h$-local domains,
while Z\"oschinger \cite{Zo} obtained a fundamental
structure theorem for discretely linearly compact modules
over arbitrary commutative Noetherian rings.
For the relationship with algebraic compactness and
the general theory of linear topologies, we refer to
\cite{Wf,Wa}.

Leptin \cite[\S6]{Le2}, Fleischer \cite{Fl}, M\"uller \cite{Mu,Mu71} and Anh \cite[Theorem~4.11]{Anh} provide the topological duality background. Ooishi \cite[Theorem~1.6]{Oo} treats semilocal Matlis duality and projective covers; Sandomierski \cite{Sa}, Onodera \cite{On} and Ballet \cite{Ba} study related algebraic compactness and cogenerator questions. Krause \cite{Kr} describes Matlis reflexivity and locally finitely supported modules over the completion. Nascimento Filho \cite{NF} treats semilocal topological duality and local homology. Our emphasis is the case of infinitely many maximal ideals and the distinction between the direct sum and product of the local injective envelopes.

The purpose of this paper is to develop a global theory
of linearly compact modules over an arbitrary commutative
Noetherian ring, without imposing any local or semilocal
hypothesis.

Throughout this paper, let $R$ be a nonzero commutative
Noetherian ring with identity and let
$\Om=\operatorname{Max}(R)$ denote its set of maximal
ideals. We equip $R$ with the \emph{$\Om$-adic topology},
that is, the linear topology for which finite
intersections of powers of maximal ideals form a
neighborhood basis at zero.
When $R$ is semilocal with Jacobson radical $J$,
the $\Om$-adic topology coincides with the $J$-adic
topology (see Lemma~\ref{lem:I}\textup{(iii)}).
We denote by $\widehat R$ the Hausdorff
$\Om$-adic completion of $R$.

Let $\LR$ be the category of Hausdorff linearly
compact topological $R$-modules and continuous
$R$-linear homomorphisms. Although $R$ is equipped
with the $\Om$-adic topology, the objects of $\LR$
may carry other compatible linear topologies.

The passage from the local or semilocal setting to an
arbitrary Noetherian ring raises several structural
questions. Indeed, the $\Omega$-adic completion of $R$
admits a canonical decomposition
\[
\widehat R\cong
\prod_{\mathfrak m\in\Omega}\widehat{R_{\mathfrak m}},
\]
where $\widehat{R_{\mathfrak m}}$ denotes the completion
of the local ring $R_{\mathfrak m}$ with respect to its
maximal ideal. If $\Omega$ is infinite, this product is
neither Noetherian nor semilocal. Consequently, the
classical theory over complete Noetherian local rings
cannot simply be applied to $\widehat R$ as a whole.

Moreover, several properties familiar from the classical
setting require additional care. Completeness alone does
not imply Matlis reflexivity, even over a complete
semilocal ring; Artinian $\widehat R$-modules need not
be Artinian as $R$-modules; and algebraic homomorphisms
between topological modules need not be continuous.
These difficulties indicate that a satisfactory global
theory must take into account both the algebraic structure
of the modules and the topologies they carry.

Our approach is to establish the fundamental structural
and categorical properties of $\mathcal{L}_R$ directly
over $R$, before invoking the classical duality theory
over complete local rings. The decomposition into local
components is thus obtained as a consequence of the
global theory rather than imposed as a preliminary
reduction. This distinction is central to the organization
of the paper.

The first main result is a characterization of the
objects of $\mathcal{L}_R$. We prove that, over $R$
endowed with the $\Omega$-adic topology, a topological
module is linearly compact if and only if it is an
inverse limit of discrete Artinian $R$-modules, and
that these conditions are also equivalent to strict
linear compactness (Theorem~\ref{thm:main}).

The proof uses the essentiality and finite length of the
socle of a semi-discrete linearly compact torsion module,
adapting an argument in M\"uller \cite[Lemma~11]{Mu71}.
In particular, this proof does not require Z\"oschinger's
minimax theorem. In Leptin's terminology \cite[Satz~4]{Le},
linear compactness and strict linear compactness coincide
in our setting.

As a consequence, continuous homomorphisms between
linearly compact modules have closed images and are
open onto their images. In particular, $\mathcal{L}_R$
is an abelian category satisfying $\mathrm{AB5}^{*}$
(Corollary~\ref{cor:abelian}). Furthermore, every object of
$\mathcal{L}_R$ admits a canonical $\widehat R$-module
structure extending its original $R$-module structure,
and every morphism in $\mathcal{L}_R$ is automatically
$\widehat R$-linear (Theorem~\ref{thm:Rhat-structure}). This extension
of scalars is essential for the subsequent decomposition
of linearly compact modules into local components.

We next investigate the relationship between
$\Omega$-adic completeness and Matlis reflexivity.
Writing
\[
E=\bigoplus_{\mathfrak m\in\Omega}E_R(R/\mathfrak m),
\]
we consider the usual Matlis dual
$D(-)=\operatorname{Hom}_R(-,E)$.
Using the reflexivity criterion of Belshoff, Enochs
and Garc\'ia Rozas \cite{BER},
we prove that an $\Omega$-adically separated $R$-module
is Matlis reflexive if and only if it is finitely
generated and $\Omega$-adically complete
(Theorem~\ref{thm:reflexive}).

In this connection, Krause \cite[Proposition~6.1]{Kr}
characterizes reflexivity for locally finitely supported
$\widehat R$-modules. His terminology of completeness in
Section~6 refers to an action extending to $\widehat R$,
not to Hausdorff completeness for the $\Omega$-adic topology.
The separation hypothesis and the topology in our criterion
are therefore essential to its formulation.

We also show that $R$ is Hausdorff complete for the
$\Omega$-adic topology if and only if it is semilocal
and complete with respect to its Jacobson radical
(Theorem~\ref{thm:ring-complete}). Thus, although the $\Omega$-adic
topology is defined for arbitrary Noetherian rings,
completeness of the ring itself reduces to the
classical semilocal situation. In particular, over
a complete semilocal ring, the $\Omega$-adically
separated Matlis reflexive modules are precisely
the finitely generated modules (Theorem~\ref{thm:reflexive-complete-semilocal}).

The next group of results concerns the categorical
structure of $\mathcal{L}_R$. The natural object
playing the role of an injective cogenerator is
\[
R^{*}=
\prod_{\mathfrak m\in\Omega}E_R(R/\mathfrak m),
\]
endowed with the product topology, each factor being
discrete. Notice that, when $\Omega$ is infinite,
this object differs from the direct sum $E$ used
in ordinary Matlis duality.

We prove that $R^{*}$ is an injective cogenerator
of $\mathcal{L}_R$ (Theorem~\ref{thm:cogen}). Together with
the exactness properties established previously,
this implies that $\mathcal{L}_R$ is a co-Grothendieck
category, that is, its opposite category
$\mathcal{L}_R^{\mathrm{op}}$ is Grothendieck.
It follows, in particular, that every linearly compact
module can be realized as a closed submodule of a
product of copies of $R^*$ (Corollary~\ref{cor:embed}).

These categorical properties are closely related to
Gabriel's theory of pseudocompact modules \cite[Chap.~IV,
\S3, especially p.~395]{Ga}, including his observation that
Artinian quotients can replace finite-length quotients.
The finite-length version is also developed by Brumer
\cite{Br}. Our direct proofs identify the relevant objects
and morphisms over the original ring $R$.

The proof of injectivity requires particular attention
to continuity. Algebraic injectivity alone does not
ensure the existence of continuous extensions.
We overcome this difficulty by constructing extensions
componentwise and exploiting the fact that morphisms
in $\mathcal{L}_R$ are open onto their images.

On the projective side, we prove that the
$\Omega$-adic completion $\widehat R$, endowed with
its inverse limit topology, is a projective object
of $\mathcal{L}_R$ (Lemma~3.2.1), and that the
canonical epimorphism
\[
\widehat R\longrightarrow
\prod_{\mathfrak m\in\Omega}R/\mathfrak m
\]
is a projective cover in $\mathcal{L}_R$
(Theorem~\ref{thm:proj-cover}). This extends a result of Macdonald
\cite[5.13]{Ma} from the complete local
setting to arbitrary Noetherian rings.

Having established these structural results, we turn
to the decomposition and duality theory. The canonical
$\widehat R$-module structure of linearly compact
modules, together with the product decomposition of
$\widehat R$, yields a canonical decomposition
\[
M\cong\prod_{\mathfrak m\in\Omega}M^{(\mathfrak m)},
\]
where each $M^{(\mathfrak m)}$ is a linearly compact
$\widehat{R_{\mathfrak m}}$-module
(Theorem~\ref{thm:local-decomp}). The decomposition is compatible
with morphisms and induces an equivalence of categories
\[
\mathcal{L}_R\simeq
\prod_{\mathfrak m\in\Omega}
\mathcal{L}_{\widehat{R_{\mathfrak m}}}
\]
(Theorem~\ref{thm:decomp}).

At this stage, the classical Matlis--Macdonald duality
over complete local rings becomes available. Applying
it to each local component, we obtain the global
equivalence
\[
\mathcal{L}_R\simeq
\left(
\prod_{\mathfrak m\in\Omega}
\operatorname{Mod}(\widehat{R_{\mathfrak m}})
\right)^{\mathrm{op}}
\]
(Corollary~\ref{cor:duality-general}).

We also identify $\mathcal L_R$ with the pro-category of
Artinian $R$-modules (Proposition~\ref{prop:pro-art}).
Together with Krause's duality \cite[Proposition~3.2]{Kr}
between Artinian modules and Noetherian locally finitely
supported modules over $\widehat R$, this gives an alternative
categorical route to the global equivalence. Our direct
structural proofs provide its topological realization.

The direct constructions of the injective cogenerator and the
projective cover do not depend on the subsequent duality theorem.
They also distinguish two roles that coincide in the semilocal
case: the discrete coefficient module $E_\Omega=\bigoplus_\frm E_R(R/\frm)$
and the topological injective cogenerator $R^*=\prod_\frm E_R(R/\frm)$.

It is important to distinguish the product of module
categories appearing on the right-hand side from the
category of all modules over the product ring
$\widehat R$. When $\Omega$ is infinite, these
categories cannot simply be identified. Indeed, the completion is
not Noetherian in this case. The above
equivalence therefore provides a precise categorical
formulation of Matlis--Macdonald duality in the
non-semilocal setting.

The duality also admits an intrinsic description in
terms of Macdonald's topological dual
\[
M^{\sharp}=
\operatorname{Hom}^{\mathrm{cont}}_R(M,E).
\]
More precisely, it induces a biduality between
$\mathcal{L}_R$ and the category $\mathcal{S}_R$
of direct sums of arbitrary
$\widehat{R_{\mathfrak m}}$-modules, endowed with
the appropriate linearly discrete topologies and
with $\widehat R$-linear homomorphisms
(Theorem~\ref{thm:biduality}). The requirement of
$\widehat R$-linearity is essential: ordinary
$R$-linear homomorphisms need not respect the
canonical structures over the completion.

The global duality has several further consequences.
It provides a description of the derived category
of linearly compact modules through the equivalence
\[
\mathrm{D}(\mathcal{L}_R)\simeq
\left(
\prod_{\mathfrak m\in\Omega}
\mathrm{D}(\widehat{R_{\mathfrak m}})
\right)^{\mathrm{op}}
\]
(Theorem~\ref{thm:derived}), and relates local homology to local
cohomology via Matlis duality. After forgetting the topologies,
our construction agrees with algebraic derived $\Om$-adic completion
(Corollary~\ref{cor:algebraic-derived-completion}), extending the
comparison with Greenlees--May completion \cite{GM} beyond the
semilocal setting.
Cuong and Nam \cite[Proposition~3.5 and Theorem~6.4]{CN}
previously established the relevant local homology and
duality identities. In our global formulation, derived $\Om$-adic completion in $D(\LR)$ is a reflector
onto complexes with profinite cohomology, and its homology is
computed by the inverse limits of $\operatorname{Tor}_i^R(R/I,M)$ over $I\in\Ical$
(Proposition~\ref{prop:omega-derived}). In infinite Krull dimension, the derived completion of the injective cogenerator has nonzero cohomology in arbitrarily negative degrees (Example~\ref{ex:unbounded-completion}).

We also give a componentwise description of the global MGM equivalence
(Theorem~\ref{thm:global-mgm}) and relate it to the topological reflector
(Proposition~\ref{prop:mgm-topological}). The abstract MGM equivalence
belongs to the general theory of localization and colocalization with
supports \cite{NY}; our emphasis is on its explicit realization for the
maximal system and its relation to linear compactness.

The global dimensions of $\LR$ and $R$ coincide (Theorem~\ref{thm:derived}).
The equivalence also induces a symmetric monoidal
structure on $\mathcal{L}_R$, whose unit object
is $R^{*}$ (Proposition~\ref{prop:monoidal}). This structure
differs from the completed tensor product, which
in general does not admit a unit
(Remark~\ref{rem:nonunital}). Moreover, we characterize
the objects $M$ for which $-\odot M$ admits a right
adjoint: precisely those isomorphic to products of finite
powers of the injective envelopes $E_R(R/\frm)$, indexed
by $\frm\in\Om$ (Proposition~\ref{prop:odot-adjoint}).

Proposition~\ref{prop:odot-hat} also describes this monoidal product by Hom modules with the topology of pointwise convergence.

A particularly illustrative example is provided by
$R=\mathbb Z$. In this case, the $\Omega$-adic
completion is the profinite completion
\[
\widehat{\mathbb Z}\cong\prod_p\mathbb Z_p,
\]
where $p$ ranges over all prime numbers.
Its topological dual is $\mathbb Q/\mathbb Z$,
recovering a classical Pontryagin dual pair.
Moreover, the canonical epimorphism
\[
\widehat{\mathbb Z}\longrightarrow
\prod_p\mathbb F_p
\]
is a projective cover in $\mathcal{L}_{\mathbb Z}$.
This example illustrates how the global theory
simultaneously incorporates the contributions of
infinitely many maximal ideals.

Throughout the paper, counterexamples are used to
clarify the scope of the results and the necessity
of their hypotheses. In particular, we show that
$\Omega$-adic completeness does not imply Matlis
reflexivity, even over a complete semilocal ring
(Counterexample~\ref{cex:Rnat}); that Artinian $R$-modules
and Artinian $\widehat R$-modules do not coincide
in general (Counterexample~1.2.6); and that
algebraic homomorphisms into $R^{*}$ need not be
continuous (Counterexample~3.1.2).

The global duality established here is a concrete realization
of Anh's general topological duality theory
\cite[Theorems~2.5 and~4.11]{Anh}; see Proposition~\ref{prop:anh-comparison}.
Our direct structural results extend those of Fakhruddin
\cite{Fa} beyond Noetherian $h$-local domains, without a domain
or $h$-locality assumption. The category $\mathcal S_R$ is the
topological realization of the category of locally finitely
supported modules studied by Krause \cite[Section~3]{Kr}.
The direct proofs in Section~3 establish the categorical
properties independently of the subsequent duality and make
the topology of the projective cover explicit. Beyond this
structural description, we emphasize the criterion for Matlis
reflexivity of $\Omega$-adically separated modules, the
characterization of objects admitting right adjoints to tensoring
in the transported monoidal structure, and the derived categorical
formulation of the duality. Our emphasis is on the infinite
maximal-ideal setting, not on a claim of novelty for the
classical duality itself.

The paper is organized as follows. Section~1
introduces the $\Omega$-adic topology and
$\Omega$-torsion modules and characterizes
$\Omega$-adically complete Noetherian rings.
Section~2 develops the structure theory of linearly
compact modules and investigates Matlis reflexivity.
Section~3 establishes the existence of an injective
cogenerator and studies the projective properties
of $\widehat R$. Section~4 develops the decomposition
and duality theory, together with its derived and
monoidal consequences. Finally, Section~5 presents
further questions and directions arising from this work.

\section{The \texorpdfstring{$\Om$}{Om}-adic topology and \texorpdfstring{$\Om$}{Om}-torsion}

\subsection{The \texorpdfstring{$\Om$}{Om}-adic topology}
\label{sec:omega}

Let $\Ical$ denote the collection of all ideals of $R$
of the form
\[
I=\frm_1^{n_1}\cap\cdots\cap\frm_k^{n_k},
\qquad
\frm_i\in\Om,\quad n_i\ge1,\quad k\ge0,
\]
where the maximal ideals $\frm_1,\dots,\frm_k$
are pairwise distinct and the empty intersection
is understood to be $R$.

\begin{lemma}\label{lem:I}
The following statements hold:
\begin{enumerate}[label=\textup{(}\roman*\textup{)}]

\item For $I=\frm_1^{n_1}\cap\cdots\cap\frm_k^{n_k}$
as above, we have
\[
I=\frm_1^{n_1}\cdots\frm_k^{n_k}
\quad\text{and}\quad
R/I\cong\prod_{i=1}^k R/\frm_i^{n_i}.
\]
In particular, $R/I$ is Artinian for every $I\in\Ical$.

\item The collection $\Ical$ is closed under finite
intersections and finite products. In particular,
$\Ical$ is a directed set under reverse inclusion.

\item If $R$ is semilocal with Jacobson radical $J$,
then $J^n\in\Ical$ for every $n\ge1$, and the family
$\{J^n\}_{n\ge1}$ is cofinal in $\Ical$.

\end{enumerate}
\end{lemma}

\begin{proof}
\textup{(i)} Since the powers of distinct maximal
ideals are pairwise comaximal, both identities follow
from the Chinese remainder theorem. Moreover, since
$R$ is Noetherian, each $R/\frm_i^{n_i}$ is Artinian,
and hence so is $R/I$.

\textup{(ii)} Stability under finite intersections
follows directly from the definition of $\Ical$,
whereas stability under finite products follows
from \textup{(i)}.

\textup{(iii)} Write $\Om=\{\frm_1,\dots,\frm_s\}$.
Since $J=\bigcap_{i=1}^s\frm_i$, by \textup{(i)} we have
$J^n=\prod_{i=1}^s\frm_i^n
=\bigcap_{i=1}^s\frm_i^n\in\Ical$.
Given $I=\bigcap_{i=1}^s\frm_i^{n_i}\in\Ical$,
where $n_i\ge0$, choose $n\ge1$ such that
$n\ge n_i$ for every $i$.
Then $J^n\subseteq I$, proving the cofinality assertion.
\end{proof}

For an $R$-module $M$, the \emph{$\Om$-adic topology}
on $M$ is the linear topology for which the submodules
$IM$, with $I\in\Ical$, form a neighborhood basis
at zero. Equivalently, a subset $U\subseteq M$ is open
if for every $x\in U$ there exists $I\in\Ical$ such
that $x+IM\subseteq U$.

By Lemma~\ref{lem:I}\textup{(iii)}, if $R$ is semilocal
with Jacobson radical $J$, the $\Om$-adic topology
on any $R$-module coincides with its $J$-adic topology.

Equipped with its $\Om$-adic topology, $M$ is a
topological $R$-module, since
$(r+I)(x+IM)\subseteq rx+IM$ for every $r\in R$,
$x\in M$ and $I\in\Ical$. This topology is Hausdorff
if and only if $\bigcap_{I\in\Ical}IM=0$,
in which case $M$ is said to be
\emph{$\Om$-separated}.

By \cite[Chapter~III, \S7.3, Corollary~2]{Bou},
the Hausdorff completion of $M$ is the pair
$(\widehat M,\iota_M)$, where
\[
\widehat M:=\varprojlim_{I\in\Ical}M/IM
\]
is endowed with the inverse limit topology, each
quotient $M/IM$ being discrete, and
\[
\iota_M\colon M\to\widehat M
\]
is the canonical homomorphism.
Thus the kernels of the canonical projections
$\widehat M\to M/IM$ form a neighborhood basis
at zero in $\widehat M$.

The module $M$ is $\Om$-separated if and only if
$\iota_M$ is injective, and it is
\emph{Hausdorff complete} for the $\Om$-adic topology
if and only if $\iota_M$ is bijective.
In the latter case, we also say that $M$ is
\emph{$\Om$-complete}.

In the particular case $M=R$, the $\Om$-adic
completion $\widehat R$ is naturally equipped
with a topological ring structure.
We denote by $\pi_I\colon\widehat R\to R/I$
the canonical projections.
The canonical map $\iota_R\colon R\to\widehat R$
is a continuous ring homomorphism with dense image,
and the ideals $\ker\pi_I$, with $I\in\Ical$,
form a neighborhood basis at zero in $\widehat R$.

Notice that the $\Om$-adic topology on $R$ is
Hausdorff. Indeed, if $x\in\bigcap_{I\in\Ical}I$,
then $x\in\frm^n$ for every $\frm\in\Om$ and
every $n\ge1$. Thus, for each $\frm\in\Om$,
we have
\[
\frac{x}{1}\in
\bigcap_{n\ge1}(\frm R_\frm)^n=0,
\]
where the equality follows from the Krull
intersection theorem. Since $x/1=0$ in every
$R_\frm$, we conclude that $x=0$.

\begin{lemma}\label{lem:Rhat-prod}
For each $\frm\in\Om$, let
\[
\widehat R_{\frm}:=\varprojlim_{n\ge1}R/\frm^n,
\]
which is canonically isomorphic to the completion
of the local ring $R_{\frm}$ with respect to its
maximal ideal.

There is a canonical isomorphism of topological rings
\[
\widehat R\cong
\prod_{\frm\in\Om}\widehat R_{\frm},
\]
where the right-hand side is endowed with the
product topology. Under this isomorphism, if
$I=\prod_{i=1}^k\frm_i^{n_i}$ with the $\frm_i$
pairwise distinct, then
\[
\ker\pi_I=
\prod_{i=1}^k\frm_i^{n_i}\widehat R_{\frm_i}
\times
\prod_{\frm\notin\{\frm_1,\dots,\frm_k\}}
\widehat R_{\frm}.
\]
Moreover, $\ker\pi_I=I\widehat R$ for every $I\in\Ical$.
In particular, the ideal of finitely supported
elements $\bigoplus_{\frm\in\Om}\widehat R_{\frm}$
is dense in $\widehat R$. For every $\frm\in\Om$,
we denote by $e_{\frm}$ the idempotent whose
$\frm$-component is $1$ and whose remaining
components are zero.
\end{lemma}

\begin{proof}
For each $\frm\in\Om$, the canonical projections
$\widehat R\to R/\frm^n$ induce a continuous ring
homomorphism $\widehat R\to\widehat R_{\frm}$.
Together, these homomorphisms define a continuous
ring homomorphism
\[
\Phi\colon\widehat R\longrightarrow
\prod_{\frm\in\Om}\widehat R_{\frm}.
\]

Conversely, given $y=(y_{\frm})_{\frm}$ with
$y_{\frm}=(y_{\frm,n})_{n\ge1}$, and
$I=\prod_{i=1}^k\frm_i^{n_i}$ as above, let
$x_I\in R/I$ be the element corresponding to
$(y_{\frm_i,n_i})_{i=1}^k$ under the isomorphism
of Lemma~\ref{lem:I}\textup{(i)}.
The elements $x_I$ are compatible with the transition
maps and hence define an element of $\widehat R$.
This construction gives the inverse of $\Phi$.

Since the kernel of the canonical projection
$\widehat R_{\frm}\to R/\frm^n$ is
$\frm^n\widehat R_{\frm}$, the asserted description
of $\ker\pi_I$ follows. It also shows that $\Phi$
is a homeomorphism.

Since $I$ is finitely generated, its extension to the product
is $\prod_\frm I\widehat R_\frm$: the same finite list of
 generators works in every coordinate. This is exactly the
kernel described above.

Finally, given $x\in\widehat R$ and a basic
neighborhood $\ker\pi_I$ as above, let $x'$ be
the element obtained from $x$ by retaining only
the components indexed by $\frm_1,\dots,\frm_k$.
Then $x'$ has finite support and
$x-x'\in\ker\pi_I$, which proves the density
assertion.
\end{proof}

\subsection{\texorpdfstring{$\Om$}{Omega}-torsion modules}\label{sec:torsion}

An $R$-module $M$ is said to be
\emph{$\Om$-torsion} if every element of $M$ is
annihilated by some ideal in $\Ical$.
If $M$ is finitely generated, this is equivalent
to the existence of an ideal $I\in\Ical$ such
that $IM=0$.

The following characterization relates
$\Om$-torsion to the support of a module.

\begin{lemma}\label{lem:torsion-supp}
An $R$-module $M$ is $\Om$-torsion if and only if
$\Supp(M)\subseteq\Om$.
In particular, every Artinian $R$-module is
$\Om$-torsion.
\end{lemma}

\begin{proof}
Suppose first that $\Supp(M)\subseteq\Om$ and
let $0\ne x\in M$.
Since
\[
V(\Ann(x))=\Supp(Rx)\subseteq\Supp(M)\subseteq\Om,
\]
the minimal prime ideals
$\frm_1,\dots,\frm_k$ over $\Ann(x)$ are maximal.
As $R$ is Noetherian, there exists $r\ge1$ such that
\[
\Ann(x)\supseteq\sqrt{\Ann(x)}^{\,r}
=(\frm_1\cap\cdots\cap\frm_k)^r
=\frm_1^r\cdots\frm_k^r.
\]
By Lemma~\ref{lem:I}, the ideal
$I:=\frm_1^r\cdots\frm_k^r$ belongs to $\Ical$,
and $Ix=0$. Hence $M$ is $\Om$-torsion.

Conversely, suppose that $M$ is $\Om$-torsion
and let $\frp\in\Supp(M)$.
Choose $x\in M$ such that $x/1\ne0$ in $M_{\frp}$,
or equivalently, $\Ann(x)\subseteq\frp$.
There exists $I=\prod_{i=1}^k\frm_i^{n_i}\in\Ical$
such that $Ix=0$. Thus
\[
\prod_{i=1}^k\frm_i^{n_i}
\subseteq\Ann(x)\subseteq\frp.
\]
Since $\frp$ is prime, it contains some $\frm_i$,
and the maximality of $\frm_i$ yields
$\frp=\frm_i\in\Om$.

Finally, suppose that $M$ is Artinian and let
$\frp\in\Supp(M)$. Choose $x\in M$ with
$\Ann(x)\subseteq\frp$.
The cyclic module $Rx\cong R/\Ann(x)$ is Artinian.
Consequently, $R/\Ann(x)$ is an Artinian ring,
so every prime ideal containing $\Ann(x)$ is
maximal. In particular, $\frp\in\Om$.
The last assertion now follows from the equivalence
just established.
\end{proof}

\begin{remark}\label{rem:serre}
By Lemma~\ref{lem:torsion-supp} and the standard properties of support,
the class of $\Om$-torsion modules is closed under submodules,
quotients, extensions and arbitrary direct sums. Thus it forms a
localizing Serre subcategory of $\operatorname{Mod}(R)$.
\end{remark}

The relevance of $\Om$-torsion to the theory developed
in this paper stems from the fact that every
$\Om$-torsion $R$-module admits a canonical module
structure over $\widehat R$.
The following lemma extends \cite[Lemma~3.6]{Hi}
and gives an explicit description of this structure.

\begin{lemma}\label{lem:Rhat-str}
Let $M$ be an $\Om$-torsion $R$-module.

\begin{enumerate}[label=\textup{(}\alph*\textup{)}]

\item Let $\hat r=(r_I+I)_{I\in\Ical}\in\widehat R$
and $x\in M$. If $I\in\Ical$ satisfies $Ix=0$,
then the element $r_Ix$ is independent of the
choice of $I$ and of the representative $r_I$.
The assignment
\[
\hat r\cdot x:=r_Ix
\]
defines an $\widehat R$-module structure on $M$
extending its original $R$-module structure along
$\iota_R\colon R\to\widehat R$.

\item If $Ix=0$ and $\hat r\in\ker\pi_I$, then
$\hat r\cdot x=0$.

\item A subset of $M$ is an $R$-submodule if and
only if it is an $\widehat R$-submodule.
Moreover, every $R$-linear homomorphism between
$\Om$-torsion modules is $\widehat R$-linear
with respect to their canonical $\widehat R$-module
structures.

\end{enumerate}
\end{lemma}

\begin{proof}
\textup{(a)}
The independence of the representative $r_I$
follows immediately from $Ix=0$.
If $Ix=I'x=0$, then $(I\cap I')x=0$.
By compatibility of the components of $\hat r$,
we have
$r_{I\cap I'}-r_I\in I$ and
$r_{I\cap I'}-r_{I'}\in I'$, whence
\[
r_Ix=r_{I\cap I'}x=r_{I'}x.
\]
Thus the assignment is well defined.

To verify the module axioms, observe that any
finite family of elements of $M$ is annihilated
by a common ideal $I\in\Ical$.
The additivity and distributivity properties
then follow from those of the original
$R$-module structure.
For associativity, if
$\hat s=(s_I+I)_{I\in\Ical}$ and $Ix=0$,
then $I(s_Ix)=0$, so
\[
(\hat r\hat s)\cdot x
=r_Is_Ix
=\hat r\cdot(s_Ix)
=\hat r\cdot(\hat s\cdot x).
\]
The identity of $\widehat R$ acts as the identity
on $M$. Finally, for every $r\in R$, the
$I$-component of $\iota_R(r)$ is $r+I$,
so $\iota_R(r)\cdot x=rx$.

\textup{(b)}
If $\hat r\in\ker\pi_I$, then $r_I\in I$.
Since $Ix=0$, it follows that
$\hat r\cdot x=r_Ix=0$.

\textup{(c)}
Let $N\subseteq M$ be an $R$-submodule and
let $x\in N$. Choosing $I\in\Ical$ with $Ix=0$,
we obtain $\hat r\cdot x=r_Ix\in N$.
Hence $N$ is an $\widehat R$-submodule.
The converse follows by restriction of scalars.

Now let $f\colon M\to M'$ be an $R$-linear
homomorphism between $\Om$-torsion modules.
If $Ix=0$, then $If(x)=0$, and consequently
\[
f(\hat r\cdot x)
=f(r_Ix)
=r_If(x)
=\hat r\cdot f(x).
\]
Thus $f$ is $\widehat R$-linear.
\end{proof}

An $\widehat R$-module $N$ is said to be
\emph{$\widehat\Om$-torsion} if every element
of $N$ is annihilated by $\ker\pi_I$ for some
$I\in\Ical$.

\begin{corollary}\label{cor:equiv-art}
Restriction of scalars along
$\iota_R\colon R\to\widehat R$ induces an
equivalence between the category of
$\widehat\Om$-torsion $\widehat R$-modules
and the category of $\Om$-torsion $R$-modules,
with quasi-inverse given by
Lemma~\ref{lem:Rhat-str}.

This equivalence preserves submodule lattices
and, in particular, restricts to an equivalence
between Artinian $R$-modules and
$\widehat\Om$-torsion Artinian
$\widehat R$-modules.
\end{corollary}

\begin{proof}
By Lemma~\ref{lem:Rhat-str}\textup{(b)}, every
$\Om$-torsion $R$-module, endowed with its
canonical $\widehat R$-module structure, is
$\widehat\Om$-torsion.

Conversely, let $N$ be a $\widehat\Om$-torsion
$\widehat R$-module and let $x\in N$.
Choose $I\in\Ical$ such that
$(\ker\pi_I)x=0$.
Since $\iota_R(I)\subseteq\ker\pi_I$, we have
$Ix=0$ after restriction of scalars.
Thus $N$ is $\Om$-torsion as an $R$-module.

Moreover, the canonical $\widehat R$-module
structure obtained from Lemma~\ref{lem:Rhat-str}
coincides with the original one. Indeed, for
$\hat r=(r_I+I)_{I\in\Ical}\in\widehat R$,
we have $\hat r-\iota_R(r_I)\in\ker\pi_I$,
and hence $\hat rx=r_Ix$.

The two constructions are therefore mutually
inverse. The assertions concerning morphisms
and submodule lattices follow from
Lemma~\ref{lem:Rhat-str}\textup{(c)}.
Since every Artinian $R$-module is $\Om$-torsion
by Lemma~\ref{lem:torsion-supp}, the final assertion
follows.
\end{proof}

\begin{remark}
The preceding equivalence also shows that the
canonical $\widehat R$-module structure on an
$\Om$-torsion $R$-module is the unique extension
of its $R$-module structure for which it is
$\widehat\Om$-torsion. In fact, by Lemma~\ref{lem:Rhat-prod},
$Ix=0$ if and only if $(I\widehat R)x=0$ for any
$\widehat R$-module and any $I\in\Ical$. Thus torsion is
preserved and reflected by restriction of scalars, and every
extension of the action on an $\Om$-torsion module is canonical.
Also $R/I\cong\widehat R/I\widehat R$ naturally, and these
quotients recover $\widehat R$ as a topological inverse limit.

The coincidence of $R$-linear and
$\widehat R$-linear homomorphisms established in
Lemma~\ref{lem:Rhat-str}\textup{(c)} does not
extend to arbitrary $\widehat R$-modules.
For instance, when $R=\mathbb Z_{(p)}$, the
$R$-linear homomorphism
\[
\mathbb Z_p\longrightarrow
\mathbb Z_p/\mathbb Z_{(p)}
\longrightarrow\mathbb Z(p^\infty)
\]
constructed in \S\ref{sec:macdonald-dual}
is not $\mathbb Z_p$-linear.
Notice that $\mathbb Z_p$ is not an
$\Om$-torsion $R$-module.
\end{remark}

The torsion hypothesis in
Corollary~\ref{cor:equiv-art} cannot be omitted,
even when the $\widehat R$-module under
consideration is simple.

\begin{counterexample}\label{cex:ultra}
Let $R=\mathbb Z$. By Lemma~\ref{lem:Rhat-prod},
we have $\widehat R=\prod_p\mathbb Z_p$, where
$p$ ranges over all prime numbers.

Consider the ideal of finitely supported elements
$\mathfrak b=\bigoplus_p\mathbb Z_p$.
Since $\mathfrak b$ is proper, there exists a
maximal ideal $\frn$ of $\widehat R$ containing
$\mathfrak b$.
The quotient $K:=\widehat R/\frn$ is a field
and hence a simple, in particular Artinian,
$\widehat R$-module.

We claim that $K$ has characteristic zero.
Suppose, to the contrary, that $n\cdot1\in\frn$
for some integer $n\ge1$.
Let $u=(u_p)_p\in\widehat R$ be defined by
\[
u_p=
\begin{cases}
n,& p\nmid n,\\
1,& p\mid n.
\end{cases}
\]
Each $u_p$ is a unit in $\mathbb Z_p$, so $u$
is a unit in $\widehat R$. On the other hand,
\[
u-n\cdot1=\sum_{p\mid n}(1-n)e_p
\in\mathfrak b\subseteq\frn.
\]
It follows that $u\in\frn$, a contradiction.

Thus $\operatorname{char}K=0$, and the canonical
homomorphism $\mathbb Z\to K$ is injective.
Consequently,
\[
K\supseteq\mathbb Z\supsetneq2\mathbb Z
\supsetneq4\mathbb Z\supsetneq\cdots
\]
is an infinite strictly descending chain of
$\mathbb Z$-submodules.
Hence $K$ is not Artinian as a $\mathbb Z$-module.
\end{counterexample}

\begin{example}\label{ex:E}
Let
\[
E:=\bigoplus_{\frm\in\Om}E_R(R/\frm)
\]
be the minimal injective cogenerator of
$\operatorname{Mod}(R)$.
Each $E_R(R/\frm)$ is Artinian
\cite[Theorem~10.2.5]{BS}, and hence
$\Om$-torsion by Lemma~\ref{lem:torsion-supp}.
Since the class of $\Om$-torsion modules is closed
under direct sums, $E$ is $\Om$-torsion.

For $R=\mathbb Z$, we recover
\[
E=\bigoplus_p\mathbb Z(p^\infty)
\cong\mathbb Q/\mathbb Z.
\]
For $R=k[[x]]$, where $k$ is a field, we have
$E\cong k((x))/k[[x]]$, which is Artinian but
not finitely generated.
\end{example}

For the remainder of the paper, we write
$\Dual(-):=\Hom_R(-,E)$ for the generalized
Matlis dual functor, where $E$ is the minimal
injective cogenerator introduced in
Example~\ref{ex:E}.

If $M$ is an $\Om$-torsion $R$-module, then
\[
M=\bigcup_{I\in\Ical}(0:_MI)
\cong\varinjlim_{I\in\Ical}\Hom_R(R/I,M).
\]
Here the transition maps are induced by the
canonical surjections between the quotients
$R/I$.

Recall also that, for $R$-modules $N$ and $P$,
there is a natural homomorphism
\[
\Hom_R(N,E)\otimes_RP
\longrightarrow
\Hom_R(\Hom_R(P,N),E),
\]
given by
$\varphi\otimes p\mapsto
(f\mapsto\varphi(f(p)))$.
Since $E$ is injective, this homomorphism is an
isomorphism whenever $P$ is finitely presented
\cite[Lemma~9.71]{Ro}.

These observations yield the following
completeness property of the Matlis dual of
an $\Om$-torsion module.

\begin{proposition}\label{prop:Dcomplete}
If $M$ is an $\Om$-torsion $R$-module, then
$\Dual(M)$ is Hausdorff complete with respect
to the $\Om$-adic topology.
\end{proposition}

\begin{proof}
Since $R$ is Noetherian, the quotient $R/I$
is finitely presented for every $I\in\Ical$.
Applying the preceding observations with
$N=M$ and $P=R/I$, we obtain natural
isomorphisms
\begin{align*}
\Dual(M)
&\cong
\Dual\left(
\varinjlim_{I\in\Ical}\Hom_R(R/I,M)
\right)\\
&\cong
\varprojlim_{I\in\Ical}
\Dual(\Hom_R(R/I,M))\\
&\cong
\varprojlim_{I\in\Ical}
\bigl(\Dual(M)\otimes_R R/I\bigr)\\
&\cong
\varprojlim_{I\in\Ical}
\Dual(M)/I\Dual(M)\\
&=\Dual(M)^c.
\end{align*}

It remains to verify that the resulting isomorphism
is the canonical homomorphism
\[\iota_{\Dual(M)}\colon\Dual(M)\to\Dual(M)^c.\]
Under the natural isomorphism
\[
\Dual(M)/I\Dual(M)
\cong\Dual((0:_MI)),
\]
the class $\varphi+I\Dual(M)$ corresponds to
the restriction $\varphi|_{(0:_MI)}$.
Consequently, the composite of the above
isomorphisms sends $\varphi\in\Dual(M)$ to
$(\varphi+I\Dual(M))_{I\in\Ical}$, which is
precisely $\iota_{\Dual(M)}(\varphi)$.
Thus $\iota_{\Dual(M)}$ is an isomorphism,
as required.
\end{proof}

\subsection{\texorpdfstring{$\Om$}{Omega}-adically complete rings are semilocal}
\label{sec:ring-complete}

Although the $\Om$-adic topology is defined for
arbitrary Noetherian rings, the following theorem
shows that Hausdorff completeness with respect
to this topology forces the ring to be semilocal.

\begin{theorem}\label{thm:ring-complete}
The following conditions are equivalent:

\begin{enumerate}[label=\textup{(}\alph*\textup{)}]

\item $R$ is Hausdorff complete with respect to
the $\Om$-adic topology.

\item $R$ is semilocal and Hausdorff complete
with respect to the $J$-adic topology, where
$J$ is its Jacobson radical.

\end{enumerate}
\end{theorem}

\begin{proof}
\textup{(a)}$\Rightarrow$\textup{(b)}.
By hypothesis, the canonical homomorphism
$\iota_R\colon R\to\widehat R$ is an isomorphism.
Hence Lemma~\ref{lem:Rhat-prod} yields an
isomorphism of topological rings
\[
R\cong\prod_{\frm\in\Om}\widehat R_{\frm}.
\]
Each factor $\widehat R_{\frm}$ is nonzero,
since it admits $R/\frm$ as a quotient.

Suppose that $\Om$ is infinite. The ideal
\[
\mathfrak b=\bigoplus_{\frm\in\Om}e_{\frm}\widehat R
\]
is not finitely generated: any finite family of its elements is
supported on a finite subset of $\Om$, whereas every factor
$\widehat R_\frm$ is nonzero. This contradicts the Noetherianity
of $\widehat R\cong R$.
Thus $\Om$ is finite, so $R$ is semilocal.

By Lemma~\ref{lem:I}\textup{(iii)}, the
$\Om$-adic topology coincides with the
$J$-adic topology. Therefore $R$ is Hausdorff
complete with respect to the latter.

\textup{(b)}$\Rightarrow$\textup{(a)}.
Since $R$ is semilocal, the family
$\{J^n\}_{n\ge1}$ is cofinal in $\Ical$ by
Lemma~\ref{lem:I}\textup{(iii)}.
Consequently,
\[
\widehat R
=\varprojlim_{I\in\Ical}R/I
\cong\varprojlim_{n\ge1}R/J^n.
\]
Under this isomorphism, the canonical homomorphism
$\iota_R$ is identified with the canonical
homomorphism $R\to\varprojlim_n R/J^n$,
which is an isomorphism by hypothesis.
Hence $R$ is $\Om$-complete.
\end{proof}

\begin{remark}
Theorem~\ref{thm:ring-complete} shows that,
for Noetherian rings, $\Om$-adic completeness
does not constitute a new notion of completeness:
it is precisely the classical completeness
of a semilocal ring with respect to its
Jacobson radical.

The essential ingredient in the proof is the
fact that a Noetherian ring cannot be an
infinite product of nonzero rings.
In particular, the proof is independent of
the Matlis reflexivity criterion of \cite{BER},
which will be used in
\S\ref{sec:complete-vs-reflexive}.
\end{remark}

\begin{example}\label{ex:rings}
The following examples illustrate the scope
of Theorem~\ref{thm:ring-complete}.

\begin{enumerate}[
label=\textup{(}\arabic*\textup{)},
leftmargin=*,
itemsep=2pt
]

\item Let $R=\mathbb Z$.
The $\Om$-adic topology is the profinite topology,
and its completion is
$\widehat{\mathbb Z}\cong\prod_p\mathbb Z_p$.
Thus $\mathbb Z$ is $\Om$-separated but not
$\Om$-complete. This also follows directly
from Theorem~\ref{thm:ring-complete}, since
$\mathbb Z$ has infinitely many maximal ideals.

\item Let $R=\mathbb Z_{(p)}$.
This ring is local and hence semilocal, but
it is not complete with respect to its maximal
ideal. Thus semilocality is necessary but
not sufficient for $\Om$-adic completeness.

\item Let $R=\mathbb Z_p\times\mathbb Z_q$,
where $p$ and $q$ are distinct primes.
This ring is semilocal and $\Om$-complete,
but not local. Hence $\Om$-complete rings
need not be local.

\item Let $R=k[[x_1,\dots,x_n]]$, where $k$
is a field. This ring is local and
$\Om$-complete, and therefore belongs to
the classical setting of Matlis--Macdonald
duality.

\end{enumerate}
\end{example}

\section{Structure of linearly compact modules}
\label{sec:two}

Throughout this section, $R$ is endowed with the
$\Om$-adic topology. In Subsections~\ref{sec:lc}
and~\ref{sec:ld}, an $R$-module is understood to be
a Hausdorff linearly topologized $R$-module, whose
topology need not coincide with its $\Om$-adic
topology. In Subsection~\ref{sec:complete-vs-reflexive},
however, all $R$-modules are endowed with their
$\Om$-adic topologies, which need not be Hausdorff.

\subsection{Linearly compact modules}
\label{sec:lc}

A linearly topologized $R$-module is an $R$-module with a
linear group topology for which scalar multiplication is
continuous. Such a topology is Hausdorff precisely when the
intersection of its open submodules is zero. Unless explicitly
stated otherwise, all linearly topologized modules considered
below are Hausdorff.

\begin{lemma}\label{lem:topmod}
Let $M$ be an $R$-module with a linear topology (a group topology having a base of neighborhoods of $0$ consisting of submodules). Then the scalar multiplication $R\times M\to M$ is continuous if and only if $M/U$ is $\Om$-torsion for every open submodule $U$ of $M$.
\end{lemma}
\begin{proof}
($\Rightarrow$) Let $U$ be open and $x\in M$. Continuity at $(0,x)$ gives $I\in\Ical$ and an open submodule $V$ with $I\cdot(x+V)\subseteq U$; in particular $Ix\subseteq U$. ($\Leftarrow$) Given $(r,x)$ and an open submodule $U$, choose $I\in\Ical$ with $Ix\subseteq U$. Then $(r+I)(x+U)\subseteq rx+rU+Ix+IU\subseteq rx+U$.
\end{proof}

Recall that $M$ is \emph{semi-discrete} if every submodule of $M$ is closed. In what follows a \emph{discrete $R$-module} means a module with the discrete topology that is a linearly topologized module, i.e.\ for which the action $R\times M\to M$ is continuous; by Lemma~\ref{lem:topmod} this holds exactly when $M$ is $\Om$-torsion. (For example $R$ itself, with the discrete topology, is not such an object unless $\dim R=0$.)

\begin{lemma}\label{lem:disc}
Let $M$ be a discrete $R$-module. Then $M$ is semi-discrete and $\Om$-torsion. Conversely, an $\Om$-torsion module with the discrete topology is a linearly topologized module.
\end{lemma}
\begin{proof}
Every subset of a discrete space is closed. Since $\{0\}$ is open, Lemma~\ref{lem:topmod} (with $U=0$) shows that $M$ is $\Om$-torsion. For the converse, quotients of $\Om$-torsion modules are $\Om$-torsion (Remark~\ref{rem:serre}), so Lemma~\ref{lem:topmod} applies.
\end{proof}

\begin{lemma}\label{lem:Artdisc}
The only Hausdorff linear topology that an Artinian $R$-module $M$ can carry is the discrete one. Moreover, the discrete topology makes every Artinian module a linearly topologized module.
\end{lemma}
\begin{proof}
The set of open submodules is non-empty, so by the descending chain condition it has a minimal element $U_0$. For any open submodule $V$, the intersection $U_0\cap V$ is open and contained in $U_0$, hence equal to $U_0$, i.e.\ $U_0\subseteq V$. As the topology is Hausdorff, $U_0\subseteq\bigcap V=0$, so $\{0\}$ is open. The last assertion follows from Lemma~\ref{lem:torsion-supp} and Lemma~\ref{lem:disc}.
\end{proof}

Following Macdonald \cite[p.~216]{Ma} and Zelinsky \cite[p.~80]{Ze}, an $R$-module $M$ is \emph{linearly compact} if whenever $\{N_\gamma\}_{\gamma\in\Gamma}$ is a family of closed submodules of $M$ and $\{x_\gamma\}_{\gamma\in\Gamma}$ is a family of elements of $M$ such that the cosets $\{x_\gamma+N_\gamma\}$ have the finite intersection property, then $\bigcap_\gamma(x_\gamma+N_\gamma)\neq\emptyset$.

\begin{remark}\label{rem:Artlc}
Every Artinian module with the discrete topology is linearly compact. Indeed, let $\{x_\gamma+N_\gamma\}$ have the finite intersection property. By the descending chain condition, there is a finite set $F_0\subseteq\Gamma$ such that $N_0:=\bigcap_{\gamma\in F_0}N_\gamma$ is minimal among all finite intersections. Pick $y\in\bigcap_{F_0}(x_\gamma+N_\gamma)$, a coset of $N_0$. For any $\gamma$, the set $\bigcap_{F_0\cup\{\gamma\}}(x_\delta+N_\delta)$ is non-empty and is a coset of $N_0$ (minimality) contained in $y+N_0$, hence equals $y+N_0$; so $y\in x_\gamma+N_\gamma$.
\end{remark}

\begin{lemma}\label{lem:lcprops}
Let all modules be Hausdorff linearly topologized.
\begin{enumerate}[label=\textup{(}\roman*\textup{)}]

\item If $N$ is a linearly compact submodule of $M$
(for the induced topology), then $N$ is closed in $M$.

\item If $M$ is linearly compact and $N$ is a closed
submodule, then $N$ is linearly compact.

\item Let $N$ be a closed submodule of $M$.
Then $M$ is linearly compact if and only if $N$
and $M/N$ are linearly compact.

\item Let $\varphi\colon M\to N$ be a continuous
homomorphism. If $M$ is linearly compact, then
$\varphi(M)$ is linearly compact, hence closed in $N$;
more generally, $\varphi$ maps closed submodules
and closed cosets of $M$ onto closed subsets of $N$.

\item The inverse limit of a system of linearly
compact modules and continuous homomorphisms
is linearly compact with the limit topology.
In particular, a product of linearly compact
modules is linearly compact with the product topology.

\item If $M$ is linearly compact and
$\{U_\gamma\}_{\gamma\in\Gamma}$ is a fundamental
system of neighborhoods of zero consisting of
submodules, then the canonical map
\[
\eta_M\colon M\to\varprojlim_\gamma M/U_\gamma,
\qquad x\mapsto(x+U_\gamma)_\gamma,
\]
is a topological isomorphism, each quotient
$M/U_\gamma$ being discrete.

\end{enumerate}
\end{lemma}

\begin{proof}
We recall the arguments of \cite[\S3]{Ma}
in the present generality.

\textup{(i)} Let $x\in\overline N$.
For each open submodule $U$ of $M$, choose
$n_U\in N\cap(x+U)$.
The cosets $n_U+(U\cap N)$ are closed in $N$
and have the finite intersection property.
Since $N$ is linearly compact, there is
$y\in N$ lying in all of them.
Then $y-x\in\bigcap_U U=0$, so $x=y\in N$.

\textup{(ii)} A closed submodule inherits the
finite intersection property criterion from $M$.

\textup{(iv)} Pull back a family of closed cosets
in $\varphi(M)$ with the finite intersection
property along $\varphi$.
The resulting closed cosets have the finite
intersection property, so their intersection
is nonempty.
Thus $\varphi(M)$ is linearly compact and
hence closed in $N$ by \textup{(i)}.
By \textup{(ii)}, the same argument applies
to every closed submodule of $M$, and the
assertion for closed cosets follows by translation.

\textup{(iii)} One direction follows from
\textup{(ii)} and \textup{(iv)}.
Conversely, assume that $N$ and $M/N$ are
linearly compact.
Let $(F_j)_{j\in J}$ be a family of closed
cosets in $M$ with the finite intersection
property, and let $F_S=\bigcap_{j\in S}F_j$
for every finite subset $S$ of $J$.
To see that the images of the $F_S$ in $M/N$
are closed, write $F_S=a+L$, where $L$ is a
closed submodule of $M$.
Since $N$ is linearly compact, its image in
the Hausdorff quotient $M/L$ is closed
by \textup{(iv)}.
Hence $L+N$ is closed in $M$, and consequently
the image of $F_S$ in $M/N$ is closed.
These images have the finite intersection
property and, since $M/N$ is linearly compact,
they have a common point in $M/N$.
In the fiber over this point, the intersections
with the $F_S$ form a family of closed cosets
in a translate of $N$, with the finite
intersection property.
By the linear compactness of $N$, their
intersection is nonempty.
Thus $\bigcap_{j\in J}F_j\ne\varnothing$,
proving that $M$ is linearly compact.

\textup{(v)} Let $P=\prod_t M_t$.
Extend a family of closed cosets with the
finite intersection property to a maximal
such family by Zorn's lemma.
This maximal family contains all finite
intersections of its members.
For each $t$, the closures of the projections
of its members are closed cosets in $M_t$
with the finite intersection property.
Since $M_t$ is linearly compact, choose
a common point $x_t$.
For every open submodule $U$ of $M_t$,
the coset $\operatorname{pr}_t^{-1}(x_t+U)$
meets every finite intersection of the
members of the maximal family, and hence
belongs to that family.
It follows that $x=(x_t)_t$ lies in the
closure of every member, and thus in every
member.
Therefore $P$ is linearly compact.
An inverse limit is a closed submodule of
the product, cut out by the compatibility
equations, so \textup{(ii)} applies.

\textup{(vi)} Injectivity follows from
Hausdorffness.
A compatible family of residues gives
closed cosets with the finite intersection
property; their common point proves surjectivity.
The inverse images under $\eta_M$ of the
kernels of the coordinate projections recover
the given neighborhood basis at zero,
proving the topological assertion.
\end{proof}

\begin{theorem}[Z\"oschinger {\cite[p.~121, Theorem; proof in (1.7), p.~126]{Zo}}]\label{thm:Z}
If $M$ is linearly compact and semi-discrete, then $M$ has a finitely generated submodule $N$ such that $M/N$ is Artinian.
\end{theorem}
\begin{remark}[Comparison with the notion of \cite{Zo}]\label{rem:Zo-notion}
In \cite{Zo} no topology is fixed: a module is called linearly compact if every downward directed family of affine subsets $x_\lambda+U_\lambda$, with $U_\lambda$ arbitrary submodules, has non-empty intersection. This is the algebraic finite intersection property for cosets of arbitrary submodules. It corresponds to testing all cosets in the discrete topology, although that topology need not make scalar multiplication continuous over $R$ with its $\Om$-adic topology. The notion is algebraic, and the theorem holds over every commutative Noetherian ring, with no completeness or locality assumption. Our notion is relative to the given linear topology: only the cosets of \emph{closed} submodules are tested. The two notions are related as follows.
\begin{itemize}[leftmargin=*,itemsep=2pt]
\item If $M$ is linearly compact in the sense of \cite{Zo}, it is linearly compact in our sense for every Hausdorff linear topology on $M$ compatible with the $\Om$-adic topology of $R$, since fewer families have to be tested.
\item If every submodule of $M$ is closed, that is, if $M$ is semi-discrete, then linear compactness in our sense is the same as in the sense of \cite{Zo}. Thus a linearly compact semi-discrete module in our sense is linearly compact in the sense of \cite{Zo}; this implication will also be used in the analysis of the local dual topology.
\item In particular the two notions agree for discrete modules (Lemma~\ref{lem:disc}), hence for Artinian modules, and for finitely generated modules over a complete semilocal ring with their $J$-adic topology (Proposition~\ref{prop:fg-lcsd}).
\item They differ in general. For $R=\mathbb Z$ the module $\widehat{\mathbb Z}$ is linearly compact in our sense (Theorem~\ref{thm:main}), but $\mathbb Z\subsetneq\widehat{\mathbb Z}$ is a dense, hence non-closed, submodule, so $\widehat{\mathbb Z}$ is not semi-discrete and the theorem of \cite{Zo} does not apply to it; it does not admit a finitely generated submodule with Artinian quotient: every minimax $\mathbb Z$-module is countable (an Artinian abelian group is a finite direct sum of finite groups and Pr\"ufer groups), whereas $\widehat{\mathbb Z}$ is uncountable. This is why the structure of linearly compact modules for the $\Om$-adic topology, Theorem~\ref{thm:main}, is not a formal consequence of \cite{Zo}.
\end{itemize}
\end{remark}

\begin{lemma}\label{lem:ArtZ}
An $R$-module $M$ is linearly compact, semi-discrete and $\Om$-torsion if and only if it is Artinian (with the discrete topology).
\end{lemma}
\begin{proof}
The argument adapts \cite[Lemma~11]{Mu71} and the finite
Goldie dimension argument of Sandomierski \cite[Lemma~2.3]{Sa}.
It also gives a direct proof of the semilocal result of
Nascimento Filho \cite[Theorem~1.7]{NF}, without invoking
Z\"oschinger's structure theorem.
Assume $M$ is linearly compact, semi-discrete and $\Om$-torsion.
Every cyclic submodule $Rx$ is a quotient of $R/I$ for some
$I\in\Ical$, hence has finite length. Thus $\Soc(M)$ is
essential in $M$. Since $M$ is semi-discrete, its socle is
closed and linearly compact. If $\Soc(M)=\bigoplus_{i\in T}S_i$
were an infinite direct sum of simple modules, choose
$0\ne s_i\in S_i$. The closed cosets
\[
\sum_{i\in F}s_i+\bigoplus_{i\notin F}S_i
\qquad(F\subseteq T\text{ finite})
\]
would have the finite intersection property but empty
intersection, contradicting linear compactness. Hence the
socle has finite length. By injectivity and essentiality,
$M$ embeds in the injective envelope of its socle, a finite
sum of modules $E_R(R/\frm)$, each Artinian over the
Noetherian ring $R$. Therefore $M$ is Artinian. Conversely,
an Artinian module is discrete (Lemma~\ref{lem:Artdisc}),
semi-discrete and $\Om$-torsion (Lemma~\ref{lem:disc}),
and linearly compact (Remark~\ref{rem:Artlc}).
\end{proof}

The next result extends \cite[Theorem~2.1]{Fa}.

\begin{proposition}\label{prop:Art-lc}
An $R$-module $M$ is Artinian if and only if it carries a topology making it a discrete linearly compact module. In that case the topology is necessarily the discrete one.
\end{proposition}
\begin{proof}
If $M$ is Artinian, use Lemma~\ref{lem:Artdisc} and Remark~\ref{rem:Artlc}. Conversely, a discrete module is semi-discrete and $\Om$-torsion (Lemma~\ref{lem:disc}), so Lemma~\ref{lem:ArtZ} applies.
\end{proof}

\begin{corollary}\label{cor:open-art}
If $M$ is linearly compact and $N$ is an open submodule of $M$, then $M/N$ is Artinian.
\end{corollary}
\begin{proof}
An open submodule is closed, so $M/N$ is linearly compact by Lemma~\ref{lem:lcprops}(iii); it is discrete because $N$ is open. Apply Proposition~\ref{prop:Art-lc}.
\end{proof}

Following Leptin \cite[p.~246]{Le}, we say that a linearly compact module $M$ is \emph{strictly linearly compact} if every continuous homomorphism from $M$ into a Hausdorff linearly topologized $R$-module $L$ is open as a map $M\to\varphi(M)$ (where $\varphi(M)$ has the subspace topology).

We can now prove the main result of this section, which generalizes \cite[5.5]{Ma} and \cite[Theorem~2.3]{Fa}. 

\begin{theorem}\label{thm:main}
Let $M$ be a Hausdorff linearly topologized $R$-module. The following are equivalent.
\begin{enumerate}[label=\textup{(}\alph*\textup{)}]
\item $M$ is linearly compact;
\item $M$ is topologically isomorphic to an inverse limit of discrete Artinian $R$-modules, endowed with the inverse limit topology;
\item $M$ is strictly linearly compact.
\end{enumerate}
\end{theorem}
\begin{proof}
\textup{(a)}$\Rightarrow$(b). Let $\{U_\gamma\}_{\gamma\in\Gamma}$ be the set of all open submodules of $M$. By Lemma~\ref{lem:lcprops}(vi) the map $\eta_M\colon M\to\varprojlim M/U_\gamma$ is a topological isomorphism, and each $M/U_\gamma$ is Artinian by Corollary~\ref{cor:open-art}.

\textup{(b)}$\Rightarrow$(a). Artinian modules are linearly compact (Proposition~\ref{prop:Art-lc}), so Lemma~\ref{lem:lcprops}(v) applies.

\textup{(a)}$\Rightarrow$(c). Let $\varphi\colon M\to L$ be continuous, $L$ Hausdorff linearly topologized, and let $U$ be an open submodule of $M$. Put $N:=\varphi(M)$. Since $U$ is closed in $M$, $\varphi(U)$ is linearly compact and hence closed in $L$ (Lemma~\ref{lem:lcprops}(ii),(iv),(i)). Algebraically, $N/\varphi(U)\cong M/(U+\ker\varphi)$ is a quotient of the Artinian module $M/U$ (Corollary~\ref{cor:open-art}), hence Artinian. The module $N/\varphi(U)$, with the quotient topology from $N$, is Hausdorff (as $\varphi(U)$ is closed) and linearly topologized, so it is discrete by Lemma~\ref{lem:Artdisc}. That is, $\varphi(U)$ is open in $N$. Hence $\varphi\colon M\to N$ is open.

\textup{(c)}$\Rightarrow$(a). Strictly linearly compact modules are linearly compact by definition.
\end{proof}

Let $\LR$ denote the category of linearly compact $R$-modules and continuous homomorphisms.

\begin{corollary}\label{cor:abelian}
$\LR$ is an abelian category satisfying Grothendieck's axiom AB5$^*$.
\end{corollary}
\begin{proof}
Let $f\colon M\to N$ be a morphism of $\LR$. Then $\ker f$ is closed in $M$, hence linearly compact, and $f(M)$ is closed in $N$ and linearly compact (Lemma~\ref{lem:lcprops}); the cokernel is $N/f(M)$, which is Hausdorff and linearly compact. By Theorem~\ref{thm:main}(c), the continuous bijection $M/\ker f\to f(M)$ is open, hence an isomorphism in $\LR$. Finite products are finite direct sums, so $\LR$ is abelian. An exact sequence in $\LR$ is a sequence $0\to A\to B\to C\to0$ in which $A\to B$ is a closed embedding and $B\to C$ is a continuous surjection with kernel $A$.

For AB5$^*$, let $0\to A_i\to B_i\xrightarrow{g_i}C_i\to0$ be an inverse system of exact sequences over a directed set $\Lambda$ (transition maps $p_{ij}\colon B_j\to B_i$ for $i\le j$, etc.). Left exactness of $\varprojlim$ is clear, so we show that $g=\varprojlim g_i$ is onto. Let $c=(c_i)\in\varprojlim C_i$. In the linearly compact module $\prod_iB_i$ consider the closed cosets
\[
Y_i:=\{b:\ g_i(b_i)=c_i\},\qquad X_{ij}:=\{b:\ p_{ij}(b_j)=b_i\}\quad(i\le j).
\]
(They are closed because the $B_i$ and $C_i$ are Hausdorff, and they are cosets of closed submodules.) They have the finite intersection property: given finitely many indices, pick $i_0\in\Lambda$ above all of them and $b_{i_0}\in B_{i_0}$ with $g_{i_0}(b_{i_0})=c_{i_0}$; put $b_i:=p_{ii_0}(b_{i_0})$ for the indices involved and $b_i=0$ otherwise. Then $g_i(b_i)=p'_{ii_0}(c_{i_0})=c_i$, and the relations $X_{ij}$ among the chosen indices hold. By linear compactness the total intersection is non-empty; any element of it is a compatible family $b\in\varprojlim B_i$ with $g(b)=c$.
\end{proof}

The following theorem extends the action of the completion
on linearly compact modules over a Noetherian local ring
established by Cuong and Nam \cite[Lemma~7.1]{CN}.

\begin{theorem}\label{thm:Rhat-structure}
The following statements hold:
\begin{enumerate}[label=\textup{(}\roman*\textup{)}]
\item Every linearly compact $R$-module $M$ admits
a unique $\widehat R$-module structure extending
its $R$-module structure and making scalar
multiplication $\widehat R\times M\to M$ continuous.
With this structure, $M$ is a linearly compact
$\widehat R$-module.

\item Every continuous $R$-linear homomorphism
between linearly compact $R$-modules is
$\widehat R$-linear.
\end{enumerate}
\end{theorem}
\begin{proof}
\textup{(i)} Let $\mathcal U$ denote the collection of open submodules of $M$. By Corollary~\ref{cor:open-art}, each $M/U$ is Artinian, hence $\Om$-torsion. Lemma~\ref{lem:Rhat-str} endows each quotient with a canonical $\widehat R$-module structure, and the transition maps are $\widehat R$-linear. Transporting the resulting structure through the canonical topological isomorphism $M\cong\varprojlim_{U\in\mathcal U}M/U$, we obtain the desired extension of scalars. Explicitly, $\hat r x$ is characterized by $\hat r x+U=\hat r(x+U)$ for every $U\in\mathcal U$.

To verify continuity, fix $\hat r\in\widehat R$, $x\in M$ and $U\in\mathcal U$. Choose $I\in\Ical$ with $I(x+U)=0$. By Lemma~\ref{lem:Rhat-str}(b),
\[
(\hat r+\ker\pi_I)(x+U)\subseteq\hat r x+U.
\]
Thus scalar multiplication is continuous. Uniqueness follows from the density of $\iota_R(R)$ in $\widehat R$ and the Hausdorff property of $M$, by considering the orbit maps for each $x\in M$. Finally, every closed $\widehat R$-submodule is a closed $R$-submodule, so linear compactness over $R$ implies linear compactness over $\widehat R$.

\textup{(ii)} For a continuous $R$-linear homomorphism $\varphi\colon M\to N$ and $x\in M$, the continuous maps $\hat r\mapsto\varphi(\hat r x)$ and $\hat r\mapsto\hat r\varphi(x)$ from $\widehat R$ to $N$ agree on the dense image of $R$. Since $N$ is Hausdorff, they agree everywhere.
\end{proof}

\begin{corollary}\label{cor:closed-scalars}
Every closed $R$-submodule of a linearly compact
$R$-module $M$ is a $\widehat R$-submodule with
respect to the canonical $\widehat R$-module
structure on $M$. Moreover, restriction of scalars
induces an equivalence between the category of
Hausdorff linearly compact topological
$\widehat R$-modules, where $\widehat R$ is endowed
with the product topology, and $\LR$.
\end{corollary}
\begin{proof}
For $x$ in a closed $R$-submodule $N$, continuity of the orbit map and density of $R$ give $\widehat Rx\subseteq\overline{Rx}\subseteq N$. The same argument applies to any Hausdorff topological $\widehat R$-module. Its open $R$-submodules are therefore $\widehat R$-submodules, and its closed submodules over the two rings coincide. Thus restriction preserves linear compactness. The inverse functor and full faithfulness follow from Theorem~\ref{thm:Rhat-structure}.
\end{proof}

\begin{corollary}\label{cor:ann-closed}
If $M$ is a linearly compact $R$-module, then $\Ann_{\widehat R}(M)$ is a closed ideal of $\widehat R$.
\end{corollary}
\begin{proof}
For each $x\in M$, the map $\widehat R\to M$, $\hat r\mapsto\hat r x$, is continuous by Theorem~\ref{thm:Rhat-structure}. Since $M$ is Hausdorff, its kernel $\Ann_{\widehat R}(x)$ is closed. Hence $\Ann_{\widehat R}(M)=\bigcap_{x\in M}\Ann_{\widehat R}(x)$ is closed.
\end{proof}

\begin{lemma}\label{lem:mtorsion}
Let $\frm\in\Om$ and let $N$ be an Artinian $R$-module such that every element is killed by some power of $\frm$. Then $N$ has a natural structure of $\widehat R_\frm$-module extending the $R$-structure, the $R$-submodules of $N$ are exactly its $\widehat R_\frm$-submodules, and $N$ is an Artinian $\widehat R_\frm$-module. Moreover $R$-linear maps between such modules are $\widehat R_\frm$-linear.
\end{lemma}
\begin{proof}
Repeat the proof of Lemma~\ref{lem:Rhat-str} with the family $\{\frm^n\}_n$ in place of $\Ical$ (each element of $N$ is killed by some $\frm^n$, which is all that the formula uses): for $\hat r=(r_n+\frm^n)_n\in\widehat R_\frm$ and $x\in N$ with $\frm^nx=0$, put $\hat r\cdot x:=r_nx$.
\end{proof}

The following theorem generalizes \cite[Theorem~2.5]{Fa}.

\begin{theorem}[Local decomposition]\label{thm:local-decomp}
A Hausdorff linearly topologized $R$-module $M$ is linearly compact if and only if there is an isomorphism of topological modules
\[
M\cong\prod_{\frm\in\Om}M(\frm),
\]
where each $M(\frm)$ is a linearly compact $\widehat R_\frm$-module. Moreover, the decomposition is canonical, with $M(\frm)\cong e_\frm M$ endowed with the induced topology.
\end{theorem}
\begin{proof}
Assume $M$ is linearly compact. By Theorem~\ref{thm:main}, $M\cong\varprojlim_\gamma M_\gamma$ with $M_\gamma$ Artinian. By \cite[Proposition~1.4]{Sh}, for each $\gamma$ only finitely many maximal ideals $\frm$ satisfy $\Gamma_\frm(M_\gamma)\ne0$ and $M_\gamma=\bigoplus_{\frm}\Gamma_\frm(M_\gamma)$. Put $N_\gamma(\frm):=\Gamma_\frm(M_\gamma)$; it is an Artinian $\frm$-torsion module, hence an $\widehat R_\frm$-module (Lemma~\ref{lem:mtorsion}). The transition maps are $R$-linear and preserve $\Gamma_\frm$, so they are $\widehat R_\frm$-linear. Since $M_\gamma$ is discrete, $M_\gamma\cong\prod_\frm N_\gamma(\frm)$ topologically, and since inverse limits commute with products,
\[
M\cong\varprojlim_\gamma\prod_\frm N_\gamma(\frm)\cong\prod_\frm\varprojlim_\gamma N_\gamma(\frm)=:\prod_\frm M(\frm).
\]
Each $M(\frm)$ is an inverse limit of discrete Artinian $\widehat R_\frm$-modules, hence a linearly compact $\widehat R_\frm$-module by Theorem~\ref{thm:main} applied to the complete local ring $\widehat R_\frm$.

By construction, the decomposition is $\widehat R$-linear, with componentwise action on the product. Since $e_\frm$ acts as the identity on the $\frm$-component and as zero elsewhere, it identifies $M(\frm)$ topologically with $e_\frm M$.

Conversely, let each $M(\frm)$ be a linearly compact $\widehat R_\frm$-module. Via the continuous map $R\to\widehat R_\frm$, $M(\frm)$ is a linearly topologized $R$-module: for an open $U$, the quotient $M(\frm)/U$ is Artinian over $\widehat R_\frm$ (Corollary~\ref{cor:open-art}), so each element is killed by some $\frm^n\widehat R_\frm$, hence by $\frm^n\subseteq R$; apply Lemma~\ref{lem:topmod}. Moreover every closed $R$-submodule $N$ of $M(\frm)$ is an $\widehat R_\frm$-submodule: let $x\in N$, $\hat r\in\widehat R_\frm$ and let $U$ be an open submodule; choose $n$ with $\frm^n\widehat R_\frm\cdot(x+U)=0$ in $M(\frm)/U$ and $r\in R$ with $\hat r-r\in\frm^n\widehat R_\frm$. Then $\hat rx\in rx+U\subseteq N+U$ for every $U$, so $\hat rx\in\overline N=N$. Hence linear compactness over $R$ and over $\widehat R_\frm$ are the same property for this topology, and the product is linearly compact by Lemma~\ref{lem:lcprops}(v).
\end{proof}

\begin{lemma}\label{lem:disc-plus-sd}
Let $A$ be an Artinian module (discrete) and $B$ a linearly compact semi-discrete module. Then $A\oplus B$, with the product topology, is linearly compact and semi-discrete.
\end{lemma}
\begin{proof}
Linear compactness is Lemma~\ref{lem:lcprops}(v). Let $P\subseteq A\oplus B$ be a submodule and $(a,b)\in\overline P$. For each open submodule $V$ of $B$ there is $(a,b')\in P$ with $b-b'\in V$. Put $P_a:=\{b'\in B:(a,b')\in P\}$ and $P_0:=\{b':(0,b')\in P\}$. Then $P_a\ne\emptyset$ is a coset of $P_0$, and $b\in\overline{P_a}$. Since $B$ is semi-discrete, $P_0$ is closed, hence so is its coset $P_a$, and $b\in P_a$, i.e.\ $(a,b)\in P$.
\end{proof}

\begin{proposition}\label{prop:fg-lcsd}
Suppose that $R$ is a complete semilocal ring. If $M$ is a finitely generated $R$-module, then $M$ (with its $J$-adic $=\Om$-adic topology) is linearly compact and semi-discrete.
\end{proposition}
\begin{proof}
Let $J$ be the Jacobson radical of $R$ and let $\varphi\colon R^t\to M$ be a surjection with kernel $N$. As $R$ is $J$-adically complete, $R\cong\varprojlim R/J^n$ is linearly compact by Theorem~\ref{thm:main} (the $R/J^n$ are Artinian rings), and so is $R^t$. By the Krull intersection theorem applied to $R^t/P$, every submodule $P$ of $R^t$ satisfies $\bigcap_n(P+J^nR^t)=P$, i.e.\ is closed. So $R^t$ is semi-discrete, and $N$ is closed. Therefore $M=R^t/N$ is linearly compact (Lemma~\ref{lem:lcprops}(iii)), its quotient topology has base $\varphi(J^nR^t)=J^nM$, i.e.\ it is the $J$-adic topology, and it is Hausdorff. Finally, if $P\subseteq M$ is a submodule, then $\varphi^{-1}(P)$ is closed in $R^t$, so $P$ is closed in the quotient topology.
\end{proof}

\begin{example}\label{ex:lcsd-notArt}
As seen above, the class of linearly compact semi-discrete modules contains the Artinian modules, and, over a complete semilocal ring, the finitely generated ones. In the same context there are linearly compact semi-discrete modules that are neither Artinian nor finitely generated. Let $R=k[[x]]$, $A=E=k((x))/k[[x]]$ (Artinian, of infinite length, hence not finitely generated) and $B=R$ (finitely generated, of infinite length, hence not Artinian). Then $M=A\oplus B$ is linearly compact and semi-discrete by Proposition~\ref{prop:fg-lcsd} and Lemma~\ref{lem:disc-plus-sd}; it is not finitely generated because its quotient $A$ is not, and it is not Artinian because its submodule $B$ is not.
\end{example}

\subsection{Linearly discrete modules}\label{sec:ld}

We say that a Hausdorff linearly topologized $R$-module $M$ is \emph{linearly discrete} if every $\Om$-torsion quotient $M/N$ of $M$, with the quotient topology, is discrete.

Given $\frm\in\Om$, the injective envelope $E_R(R/\frm)$ is Artinian \cite[Theorem~10.2.5]{BS}, so by Lemma~\ref{lem:Artdisc} the only Hausdorff linear topology it can carry is the discrete one. We put
\[
\Rs:=\prod_{\frm\in\Om}E_R(R/\frm)
\]
with the product topology. It is an injective $R$-module (a product of injectives) and a Hausdorff linearly topologized module: a base of neighborhoods of $0$ consists of the submodules $V_F=\{x:x_\frm=0,\ \frm\in F\}$, $F\subseteq\Om$ finite, and $\Rs/V_F\cong\prod_{\frm\in F}E_R(R/\frm)$ is $\Om$-torsion, so Lemma~\ref{lem:topmod} applies. By Proposition~\ref{prop:Art-lc} and Lemma~\ref{lem:lcprops}(v), $\Rs$ is a linearly compact $R$-module.

\begin{lemma}\label{lem:ld1}
The following statements hold:
\begin{enumerate}[label=\textup{(}\roman*\textup{)}]
\item An $R$-module $M$ is discrete if and only if it is linearly discrete and $\Om$-torsion.
\item $R$ is linearly discrete as an $R$-module.
\end{enumerate}
\end{lemma}
\begin{proof}
\textup{(i)} A discrete module has discrete quotients and is $\Om$-torsion by Lemma~\ref{lem:disc}. Conversely, if $M$ is linearly discrete and $\Om$-torsion, then $M=M/0$ is an $\Om$-torsion quotient of itself, hence discrete.

\textup{(ii)} Let $\fra$ be an ideal with $R/\fra$ $\Om$-torsion. Then some $I\in\Ical$ kills $1+\fra$, i.e.\ $I\subseteq\fra$, so $\fra$ is an open ideal and $R/\fra$ is discrete.
\end{proof}

The following result extends \cite[6.2]{Ma}.

\begin{lemma}\label{lem:ld2}
If $M$ is a linearly discrete $R$-module, then every $R$-homomorphism $M\to\Rs$ is continuous.
\end{lemma}
\begin{proof}
Let $\varphi\colon M\to\Rs$ be $R$-linear and let $p_\frm\colon\Rs\to E_R(R/\frm)$ be the projection. The quotient $M/\ker(p_\frm\varphi)$ embeds algebraically in the Artinian module $E_R(R/\frm)$, hence is $\Om$-torsion (Lemma~\ref{lem:torsion-supp}), hence discrete by hypothesis. So $\ker(p_\frm\varphi)$ is open and $p_\frm\varphi$ is continuous into the discrete space $E_R(R/\frm)$. Since this holds for every $\frm$, $\varphi$ is continuous into the product.
\end{proof}

\begin{lemma}\label{lem:ld3}
A linearly discrete $R$-module is semi-discrete.
\end{lemma}
\begin{proof}
Let $N\subsetneq M$ be a submodule; we show $N$ is closed. For $x\in M\setminus N$ let $\bar x\ne0$ be its class in $M/N$. Since $\Ann(\bar x)$ is a proper ideal, pick $\frm\in\Om$ containing it. The map $\psi\colon R\bar x\to R/\frm$, $a\bar x\mapsto a+\frm$, is well defined and $R$-linear. As $\Rs$ is injective, $\iota\circ\psi$ extends to $\theta_x\colon M/N\to\Rs$, where $\iota\colon R/\frm\hookrightarrow\Rs$. Then $\varphi_x:=\theta_x\circ\pi\colon M\to\Rs$ is continuous by Lemma~\ref{lem:ld2}, so $\ker\varphi_x$ is closed. We have $N\subseteq\ker\varphi_x$ and $x\notin\ker\varphi_x$, hence $N=\bigcap_{x\in M\setminus N}\ker\varphi_x$ is closed.
\end{proof}

For a family $\{M_i\}$ of modules, $\bigoplus M_i$ carries the \emph{direct sum topology}, with base of neighborhoods of $0$ given by the submodules $\bigoplus U_i$, $U_i$ open in $M_i$; this is a Hausdorff linearly topologized module (an element has finite support, so it is killed by a common $I\in\Ical$ modulo any $\bigoplus U_i$). For a direct system, $\varinjlim M_i$ carries the quotient topology of $\bigoplus M_i$. For finite families this is the product topology.

\begin{lemma}\label{lem:ld4}
The following statements hold:
\begin{enumerate}[label=\textup{(}\roman*\textup{)}]
\item If $M$ is linearly discrete and $N$ is a
submodule of $M$, then $M/N$, endowed with the
quotient topology, is linearly discrete.

\item If $\varphi\colon M\to N$ is a continuous
homomorphism that is open onto its image and $M$
is linearly discrete, then $\varphi(M)$ is linearly
discrete.

\item The direct sum of any family of linearly
discrete modules is linearly discrete.

\item The direct limit of any direct system of
linearly discrete modules and continuous
homomorphisms is linearly discrete.
\end{enumerate}
\end{lemma}
\begin{proof}
\textup{(i)} By Lemma~\ref{lem:ld3}, $N$ is closed in $M$, so $M/N$ is Hausdorff. An $\Om$-torsion quotient of $M/N$ is an $\Om$-torsion quotient of $M$, with the same topology, because quotient topologies compose. (ii) $\varphi(M)\cong M/\ker\varphi$ topologically; apply (i). (iii) Let $Q=(\bigoplus M_i)/P$ be $\Om$-torsion. Each image $(M_i+P)/P\cong M_i/(M_i\cap P)$ is a submodule of $Q$, hence $\Om$-torsion (Remark~\ref{rem:serre}), hence discrete for its quotient topology, so $M_i\cap P$ is open in $M_i$. Then $\bigoplus(M_i\cap P)\subseteq P$ is open in $\bigoplus M_i$, so $P$ is open and $Q$ is discrete. (iv) The direct limit is the quotient of $\bigoplus M_i$, which is linearly discrete by (iii) and hence semi-discrete (Lemma~\ref{lem:ld3}), by the submodule $P$ of relations. Since $P$ is closed, the quotient is Hausdorff, and it is linearly discrete by (i).
\end{proof}

From Lemma~\ref{lem:torsion-supp}, Lemma~\ref{lem:ArtZ}, Lemma~\ref{lem:ld1}(i) and Lemma~\ref{lem:ld3} we obtain a characterization of Artinian modules.

\begin{proposition}\label{prop:Art-char}
For an $R$-module $M$, the following conditions
are equivalent:
\begin{enumerate}[label=\textup{(}\alph*\textup{)}]
\item $M$ is Artinian and discrete.
\item $M$ is linearly compact, semi-discrete
and $\Om$-torsion.
\item $M$ is linearly compact, linearly discrete
and $\Om$-torsion.
\end{enumerate}
\end{proposition}
\begin{proof}
\textup{(a)}$\Rightarrow$(c): $M$ is discrete, hence $\Om$-torsion and linearly discrete (Lemma~\ref{lem:ld1}(i)), and linearly compact (Remark~\ref{rem:Artlc}). (c)$\Rightarrow$(b): Lemma~\ref{lem:ld3}. (b)$\Rightarrow$(a): Lemma~\ref{lem:ArtZ}.
\end{proof}

\subsection{\texorpdfstring{$\Om$}{Omega}-adic completeness and Matlis reflexivity}
\label{sec:complete-vs-reflexive}

In this subsection, all modules carry the $\Om$-adic
topology, which need not be Hausdorff.

Following Belshoff, Enochs and García Rozas
\cite[p.~1307]{BER}, an $R$-module $M$ is
\emph{Matlis reflexive} if the canonical map
$M\to\Dual\Dual(M)$ is an isomorphism.

\begin{lemma}[{\cite[Theorem~12]{BER}}]\label{lem:reflexive}
An $R$-module $M$ is Matlis reflexive if and only if it has a finitely generated submodule $S$ such that $M/S$ is Artinian and $R/\Ann(M)$ is a complete semilocal ring.
\end{lemma}

Here we consider modules with their $\Om$-adic topology, which need not be Hausdorff.

\begin{lemma}\label{lem:fgtop}
Let $M$ be an $R$-module endowed with the $\Om$-adic topology and $N$ a submodule.
\begin{enumerate}[label=\textup{(}\roman*\textup{)}]
\item The $\Om$-adic topology on $M/N$ coincides with the quotient topology.
\item If $M$ is finitely generated, the $\Om$-adic topology of $M$ restricts to the $\Om$-adic topology of $N$.
\item If $M$ is finitely generated, then $M$ is Hausdorff complete if and only if $M$ is linearly compact.
\item If $M$ is finitely generated, then $M$ is $\Om$-separated and semi-discrete.
\end{enumerate}
\end{lemma}
\begin{proof}
\textup{(i)} Let $\pi\colon M\to M/N$. If $U$ is an open submodule for the quotient topology, then $IM\subseteq\pi^{-1}(U)$ for some $I\in\Ical$, so $I(M/N)=\pi(IM)\subseteq U$ and $U$ is $\Om$-adically open. Conversely $\pi^{-1}(I(M/N))=IM+N\supseteq IM$ is open in $M$.

\textup{(ii)} The subspace topology has base $N\cap IM\supseteq IN$, so it is coarser than the $\Om$-adic topology of $N$. Conversely, by the Artin--Rees lemma there is $c$ with $I^{c+1}M\cap N=I(I^cM\cap N)\subseteq IN$, and $I^{c+1}\in\Ical$ by Lemma~\ref{lem:I}(ii).

\textup{(iii)} If $M$ is Hausdorff complete, then $\iota_M\colon M\to\varprojlim M/IM$ is bijective, and it is a homeomorphism (it maps $IM$ onto the kernel of the projection to $M/IM$). Each $M/IM$ is a finitely generated module over the Artinian ring $R/I$, hence of finite length, hence a discrete Artinian module. By Theorem~\ref{thm:main}, $M$ is linearly compact. Conversely, if $M$ is linearly compact (in particular Hausdorff), apply Lemma~\ref{lem:lcprops}(vi) to the fundamental system $\{IM\}_{I\in\Ical}$: the map $\iota_M$ is a topological isomorphism.
\textup{(iv)} Let $Q=M/N$. If $y\in\bigcap_{I\in\Ical}IQ$, its image in every $Q_\frm$ belongs to $\bigcap_{n\ge1}(\frm R_\frm)^nQ_\frm=0$ by the Krull intersection theorem. Hence $y=0$. By \textup{(i)}, $N$ is closed in $M$. Taking $N=0$ proves separatedness.
\end{proof}

The following proposition complements Lemma~\ref{lem:fgtop}(iii) without any finiteness assumption.

\begin{proposition}\label{prop:omegalc}
Let $M$ be an $R$-module with its $\Om$-adic topology. Then $M$ is linearly compact if and only if $M$ is Hausdorff complete and $M/IM$ is Artinian for every $I\in\Ical$.
\end{proposition}
\begin{proof}
($\Rightarrow$) $M$ is Hausdorff, so by Lemma~\ref{lem:lcprops}(vi) applied to the base $\{IM\}$, $\iota_M$ is a topological isomorphism. Each $IM$ is open, so $M/IM$ is Artinian by Corollary~\ref{cor:open-art}. ($\Leftarrow$) The map $\iota_M$ is bijective and maps $IM$ onto the kernel of $M^c\to M/IM$, so it is a topological isomorphism onto an inverse limit of discrete Artinian modules; apply Theorem~\ref{thm:main}.
\end{proof}

\begin{lemma}\label{lem:quotprojection}
Let $\fra$ be an ideal of $R$ and let $\widetilde\Om$ be the set of maximal ideals of $\widetilde R:=R/\fra$, with corresponding collection $\widetilde\Ical$. Let $\pi\colon R\to\widetilde R$ be the projection.
\begin{enumerate}[label=\textup{(}\roman*\textup{)}]
\item $\pi(\Ical)=\widetilde\Ical$. Hence $\pi$ is continuous and open when $R$ has the $\Om$-adic and $\widetilde R$ the $\widetilde\Om$-adic topology, and the $\widetilde\Om$-adic topology on the ring $\widetilde R$ coincides with the $\Om$-adic topology on $\widetilde R$ seen as an $R$-module.
\item If $\widetilde R$, endowed with the $\Om$-adic topology, is a linearly compact $R$-module, then $\widetilde R$ is a complete semilocal ring.
\end{enumerate}
\end{lemma}
\begin{proof}
\textup{(i)} The maximal ideals of $\widetilde R$ are the $\pi(\frm)$ with $\frm\in\Om$, $\frm\supseteq\fra$. Let $I=\prod_i\frm_i^{r_i}\cdot\prod_j\frn_j^{s_j}\in\Ical$ with $\frm_i\supseteq\fra$ and $\frn_j\not\supseteq\fra$. Then $\frn_j^{s_j}+\fra=R$, so $\pi(\frn_j^{s_j})=\widetilde R$, while $\pi(\frm_i^{r_i})=\pi(\frm_i)^{r_i}$. Since $\pi$ of a product is the product of the images,
\[
\pi(I)=\prod_i\pi(\frm_i)^{r_i}=\bigcap_i\pi(\frm_i)^{r_i}\in\widetilde\Ical,
\]
and every element of $\widetilde\Ical$ arises in this way. Now $\pi^{-1}(\pi(I))=I+\fra\supseteq I$ is open, so $\pi$ is continuous; and the image of an open ideal $\mathfrak b\supseteq I$ contains $\pi(I)\in\widetilde\Ical$, so $\pi$ is open. The last assertion holds because the base $\{I\widetilde R\}=\{\pi(I)\}$ of the module topology is the base $\widetilde\Ical$ of the ring topology.

\textup{(ii)} If $\widetilde R=0$, the assertion is immediate (with the zero ring regarded as complete semilocal). Otherwise, by \textup{(i)}, the $\widetilde\Om$-adic topology on $\widetilde R$ coincides with its $\Om$-adic topology as an $R$-module. Since $\widetilde R$ is linearly compact, it is Hausdorff complete by Lemma~\ref{lem:lcprops}\textup{(vi)}. Theorem~\ref{thm:ring-complete} applied to $\widetilde R$ now gives the assertion.
\end{proof}

The following elementary argument extends the local result of Macdonald \cite[7.2, p.~226]{Ma}; see also \cite[Proposition~2.1]{NF} for the semilocal case.
\begin{lemma}\label{lem:ArtComplete}
Let $M$ be an Artinian $R$-module. If $M$ is $\Om$-separated (that is, Hausdorff for the $\Om$-adic topology), then $M$ is finitely generated (indeed of finite length).
\end{lemma}
\begin{proof}
Since $M$ is Artinian, the family $\{IM:I\in\Ical\}$ has a minimal element $I_0M$. For any $I\in\Ical$ we have $(I\cap I_0)M\subseteq I_0M$, so by minimality $(I\cap I_0)M=I_0M$ and hence $I_0M\subseteq IM$. Thus $I_0M\subseteq\bigcap_IIM=\ker\iota_M=0$. So $M$ is an Artinian module over the Artinian ring $R/I_0$. An Artinian module over a commutative Artinian ring has finite length, as follows by filtering it by powers of the nilpotent Jacobson radical.
\end{proof}

For finitely generated modules over a Noetherian semilocal
ring, the relation between Matlis biduality and completion
was established by Ooishi \cite[Theorem~1.6(4)]{Oo}.
The following theorem also derives finite generation from
reflexivity under the assumption of $\Om$-adic separatedness.

\begin{theorem}\label{thm:reflexive}
Let $M$ be an $\Om$-separated $R$-module.
The following conditions are equivalent:
\begin{enumerate}[label=\textup{(}\alph*\textup{)}]
\item $M$ is Matlis reflexive;
\item $M$ is finitely generated and Hausdorff complete
with respect to the $\Om$-adic topology.
\end{enumerate}
\end{theorem}

\begin{proof}
The assertion is immediate if $M=0$. Assume that $M\ne0$.

\textup{(a)}$\Rightarrow$\textup{(b)}.
By Lemma~\ref{lem:reflexive}, there exists a finitely
generated submodule $S\subseteq M$ such that $M/S$
is Artinian, and $A:=R/\Ann(M)$ is a complete
semilocal ring. In particular, $S$ is a finitely
generated $A$-module. Let $J_A$ denote the Jacobson
radical of $A$.

By Lemma~\ref{lem:I}\textup{(iii)}, the $J_A$-adic
and $\Om_A$-adic topologies on $S$ coincide.
Thus, by Proposition~\ref{prop:fg-lcsd}, $S$ endowed
with its $J_A$-adic topology $\tau_J$ is a linearly
compact semi-discrete $A$-module. We claim that
$\tau_J$ coincides with the topology $\tau_{\rm ind}$
induced on $S$ by the $\Om$-adic topology of $M$.

Indeed, since $M$ is $\Om$-separated,
$\tau_{\rm ind}$ is Hausdorff. For each $I\in\Ical$,
its image $\bar I$ in $A$ belongs to $\Ical_A$
by Lemma~\ref{lem:quotprojection}\textup{(i)}.
Hence $\bar I$ contains some power $J_A^n$,
and consequently
\[
S\cap IM\supseteq IS=\bar IS\supseteq J_A^nS.
\]
It follows that $\tau_{\rm ind}\subseteq\tau_J$.
Furthermore, if $U$ is an open submodule of
$(S,\tau_{\rm ind})$, then $U$ contains $S\cap IM$
for some $I\in\Ical$. Since $S/(S\cap IM)$ embeds
into $M/IM$, the quotient $S/U$ is annihilated
by $\bar I$. Lemma~\ref{lem:topmod} therefore
ensures that $(S,\tau_{\rm ind})$ is a topological
$A$-module.

The identity map
\[
(S,\tau_J)\longrightarrow(S,\tau_{\rm ind})
\]
is thus a continuous bijective homomorphism from
a linearly compact $A$-module to a Hausdorff
linearly topologized $A$-module. By
Theorem~\ref{thm:main}, it is open, and hence
$\tau_J=\tau_{\rm ind}$, as claimed.

Since the $R$-submodules and the $A$-submodules
of $S$ coincide, it follows that $S$, with the
topology induced from $M$, is a linearly compact
$R$-module. In particular, $S$ is closed in $M$
by Lemma~\ref{lem:lcprops}\textup{(i)}.
Consequently, $M/S$ is Hausdorff with respect to
its quotient topology, which coincides with its
$\Om$-adic topology by
Lemma~\ref{lem:fgtop}\textup{(i)}.

Being Artinian and $\Om$-separated, $M/S$ has
finite length by Lemma~\ref{lem:ArtComplete},
and its topology is discrete by
Lemma~\ref{lem:Artdisc}. Since both $S$ and $M/S$
are finitely generated, so is $M$. Moreover,
both are linearly compact, and hence
Lemma~\ref{lem:lcprops}\textup{(iii)} implies
that $M$ is linearly compact. Finally,
Lemma~\ref{lem:fgtop}\textup{(iii)} shows that
$M$ is Hausdorff complete with respect to its
$\Om$-adic topology.

\medskip
\noindent
\textup{(b)}$\Rightarrow$\textup{(a)}.
By Lemma~\ref{lem:reflexive}, it suffices to prove
that $A:=R/\Ann(M)$ is a complete semilocal ring.
Let $x_1,\dots,x_t$ be a generating set of $M$.
By Lemma~\ref{lem:fgtop}\textup{(iii)}, $M$ is
linearly compact, and hence so is $M^t$.
Moreover, $M^t$ is semi-discrete by
Lemma~\ref{lem:fgtop}\textup{(iv)}.

Consider the injective homomorphism
\[
\theta\colon A\longrightarrow M^t,\qquad
r+\Ann(M)\longmapsto(rx_1,\dots,rx_t).
\]
Since $M^t$ is finitely generated,
Lemma~\ref{lem:fgtop}\textup{(ii)} ensures that
the topology induced on $\theta(A)$ coincides
with its $\Om$-adic topology. Furthermore,
$\theta(A)$ is closed in $M^t$ by semi-discreteness
and is therefore linearly compact.

Identifying $A$ with $\theta(A)$, we conclude
that $A$, endowed with its $\Om$-adic topology,
is linearly compact. By
Lemma~\ref{lem:quotprojection}\textup{(ii)},
$A$ is a complete semilocal ring, as required.
\end{proof}

\begin{example}\label{ex:Kx}
Let $R=k[[x]]$ and $K=k((x))$. Then $S=R\subseteq K$ is finitely generated, $K/R=E$ is Artinian and $R/\Ann(K)=R$ is complete semilocal, so $K$ is Matlis reflexive by Lemma~\ref{lem:reflexive}; likewise $E$ and $E\oplus R$ are reflexive. None of them is finitely generated. They are not $\Om$-separated ($x^nK=K$ and $x^nE=E$ for all $n$), so the hypothesis ``$\Om$-separated'' in Theorem~\ref{thm:reflexive} cannot be dropped.
\end{example}

\begin{theorem}\label{thm:reflexive-complete-semilocal}
Assume that $R$ is a complete semilocal ring and let $M$ be an $\Om$-separated $R$-module. The following are equivalent:
\begin{enumerate}[label=\textup{(}\alph*\textup{)}]
\item $M$ is Matlis reflexive;
\item $M$ is finitely generated;
\item $M$ is finitely generated and Hausdorff complete.
\end{enumerate}
In particular, for $R$ complete semilocal, a Hausdorff complete module need not be Matlis reflexive; it is if and only if it is finitely generated.
\end{theorem}
\begin{proof}
\textup{(a)}$\Leftrightarrow$(c) is Theorem~\ref{thm:reflexive}, and (c)$\Rightarrow$(b) is trivial. For \textup{(b)}$\Rightarrow$\textup{(a)}, apply Lemma~\ref{lem:reflexive} with $S=M$, since a quotient of a complete semilocal Noetherian ring is complete semilocal.
\end{proof}

\begin{counterexample}\label{cex:Rnat}
One might expect that, over a complete semilocal ring, every Hausdorff complete module is Matlis reflexive: \emph{this is false}. Let $R=k[[x]]$ and $M=\prod_{\mathbb N}R$. Then $x^nM=\prod_{\mathbb N}x^nR$ and
\[
\varprojlim_nM/x^nM=\varprojlim_n\prod_{\mathbb N}R/x^nR=\prod_{\mathbb N}\varprojlim_nR/x^nR=\prod_{\mathbb N}R=M,
\]
and the displayed identification is the canonical completion map, so $M$ is Hausdorff complete. But $M$ is not reflexive: if $S\subseteq M$ were finitely generated with $M/S$ Artinian, then $M/(S+xM)$ would be an Artinian $k$-vector space, hence finite-dimensional; yet $M/xM=k^{\mathbb N}$ is infinite-dimensional and the image of $S$ in it is finite-dimensional. (It also contradicts Theorem~\ref{thm:reflexive}, since $M$ is not finitely generated.)
\end{counterexample}

\begin{example}\label{ex:lc-vs-complete}
Let $R=k[[x]]$. The module $M=\prod_{\mathbb N}R$ is Hausdorff complete for the $\Om$-adic topology (Counterexample~\ref{cex:Rnat}), but $M/xM=k^{\mathbb N}$ is not Artinian, so by Proposition~\ref{prop:omegalc} $M$ is \emph{not} linearly compact in the $\Om$-adic topology. (It is linearly compact for the product topology of the $x$-adic topologies on the factors, which is a different and strictly coarser topology: $x^nM$ is open for the $x$-adic topology but not for the product topology, since it imposes a condition on infinitely many coordinates.) So ``Hausdorff complete'' and ``linearly compact for the $\Om$-adic topology'' are different conditions for modules that are not finitely generated. On the other hand every finitely generated module over a complete semilocal ring is both (Proposition~\ref{prop:fg-lcsd} and Lemma~\ref{lem:fgtop}(iii)).
\end{example}

\section{The category of linearly compact modules}
\label{sec:three}

As before, $R$ is endowed with the $\Om$-adic topology.
Throughout this section, all modules are understood to be
Hausdorff linearly topologized $R$-modules.
Recall that $\LR$ denotes the category of linearly compact
$R$-modules and continuous $R$-homomorphisms.
By Corollary~\ref{cor:abelian}, $\LR$ is an abelian category
satisfying AB5$^*$. Recall also that
$\Rs=\prod_{\frm\in\Om}E_R(R/\frm)$, endowed with the
product of the discrete topologies, is a linearly compact
$R$-module.

\subsection{An injective cogenerator and the co-Grothendieck property}
\label{sec:cogroth}

\begin{lemma}\label{lem:cogen-lemma}
Let $M$ be a Hausdorff linearly topologized $R$-module.
For every nonzero element $x\in M$, there exists a continuous
$R$-homomorphism $\varphi\colon M\to\Rs$ such that
$\varphi(x)\ne0$.
\end{lemma}

\begin{proof}
Since $M$ is Hausdorff, there exists an open submodule
$N$ of $M$ such that $x\notin N$.
Let $\pi\colon M\to M/N$ be the canonical projection and
set $\bar x=\pi(x)\ne0$.
Choose a maximal ideal $\frm$ containing $\Ann(\bar x)$.
As in the proof of Lemma~\ref{lem:ld3}, the homomorphism
\[
R\bar x\longrightarrow R/\frm\hookrightarrow\Rs,
\qquad
a\bar x\longmapsto a+\frm,
\]
extends to an $R$-homomorphism
$\theta\colon M/N\to\Rs$, since $\Rs$ is injective
as an $R$-module.
Since $M/N$ is discrete, $\theta$ is continuous.
Thus $\varphi=\theta\circ\pi$ is continuous and
$\varphi(x)\ne0$.
\end{proof}

The algebraic injectivity of $\Rs$ does not immediately
imply its injectivity in $\LR$, since an algebraic extension
of a continuous homomorphism need not be continuous.
The following example illustrates this distinction.

\begin{counterexample}\label{cex:disc}
Let $R=k[[x]]$, so that $\Rs=E_R(k)\supseteq k$,
and consider the linearly compact $R$-module
$M=\prod_{\mathbb N}k$, endowed with the product topology
and with $x$ acting as zero.
Since $\bigoplus_{\mathbb N}k$ is a proper subspace of $M$,
there exists a nonzero $k$-linear functional
$\lambda\colon M\to k$ vanishing on
$\bigoplus_{\mathbb N}k$.

Composing $\lambda$ with the inclusion $k\hookrightarrow\Rs$
yields a nonzero $R$-linear map $M\to\Rs$ vanishing on the
dense submodule $\bigoplus_{\mathbb N}k$. Since $\Rs$ is
Hausdorff, this map is not continuous.
\end{counterexample}

The continuous extension argument below is classical; see
Leptin \cite[\S6]{Le2} and M\"uller \cite[Lemma~1]{Mu71}.
\begin{theorem}\label{thm:cogen}
The module $\Rs$ is an injective cogenerator of $\LR$.
Consequently, $\LR$ is a co-Grothendieck category,
that is, its opposite category is a Grothendieck category.
\end{theorem}

\begin{proof}
By Lemma~\ref{lem:cogen-lemma}, $\Rs$ is a cogenerator
of $\LR$. Indeed, if $f\colon M\to M'$ is a nonzero
morphism, there exists $x\in M$ with $f(x)\ne0$,
and hence a morphism $\varphi\colon M'\to\Rs$
such that $\varphi(f(x))\ne0$.

To prove injectivity, let $\imath\colon N\to M$ be a
monomorphism in $\LR$ and let $\varphi\colon N\to\Rs$
be a morphism.
By Theorem~\ref{thm:main}\textup{(c)}, we may identify
$N$ with a closed submodule of $M$ endowed with the
subspace topology.

For each $\frm\in\Om$, set $E_\frm=E_R(R/\frm)$
and let $p_\frm\colon\Rs\to E_\frm$ be the canonical
projection.
Since $\varphi_\frm=p_\frm\circ\varphi$ is continuous
and $E_\frm$ is discrete, $K:=\ker\varphi_\frm$
is open in $N$.
Thus there exists an open submodule $W$ of $M$
such that $N\cap W\subseteq K$.

The homomorphism $\varphi_\frm$ therefore induces
an $R$-homomorphism
\[
(N+W)/W\cong N/(N\cap W)\longrightarrow E_\frm.
\]
By the injectivity of $E_\frm$, this homomorphism
extends to an $R$-homomorphism
$\bar\psi_\frm\colon M/W\to E_\frm$.
Composing with the canonical projection $M\to M/W$,
we obtain a continuous homomorphism
$\psi_\frm\colon M\to E_\frm$ extending $\varphi_\frm$.
By the universal property of the product, the
homomorphisms $\psi_\frm$ define a continuous
homomorphism $\psi\colon M\to\Rs$ extending $\varphi$.
Hence $\Rs$ is injective in $\LR$.

Finally, $\LR^{\rm op}$ is an abelian category satisfying
AB5 by Corollary~\ref{cor:abelian}.
It admits arbitrary coproducts, since $\LR$ admits
arbitrary products by
Lemma~\ref{lem:lcprops}\textup{(v)},
and $\Rs$ is a generator of $\LR^{\rm op}$.
Therefore $\LR^{\rm op}$ is a Grothendieck category.
\end{proof}

\begin{corollary}\label{cor:embed}
Every linearly compact $R$-module is topologically
isomorphic to a closed submodule of a product of copies
of $\Rs$.
\end{corollary}

\begin{proof}
Let $M$ be a linearly compact $R$-module and set
$\Gamma=\Hom_{\LR}(M,\Rs)$.
The evaluation homomorphism
\[
\theta\colon M\longrightarrow
\prod_{\varphi\in\Gamma}\Rs,
\qquad
x\longmapsto(\varphi(x))_{\varphi\in\Gamma},
\]
is continuous and injective, since $\Rs$ is a cogenerator
of $\LR$.
By Theorem~\ref{thm:main}\textup{(c)} and
Lemma~\ref{lem:lcprops}\textup{(iv)},
$\theta$ is a topological isomorphism onto its closed image.

\end{proof}

\subsection{Projectivity and projective covers}
\label{sec:projcover}

\begin{lemma}\label{lem:Rhat-proj}
The $\Om$-adic completion $\widehat R$, endowed with
its inverse limit topology, is a projective generator of $\LR$.
Moreover, evaluation at $1$ gives a natural isomorphism
$\Hom_{\LR}(\widehat R,M)\cong M$ of underlying $R$-modules.
\end{lemma}

\begin{proof}
Since $\widehat R=\varprojlim_{I\in\Ical}R/I$ and each
$R/I$ is Artinian, $\widehat R$ is linearly compact by
Theorem~\ref{thm:main}.
Moreover, its canonical $\widehat R$-module structure
given by Theorem~\ref{thm:Rhat-structure} is the one
induced by its ring structure.

Let $\phi\colon N\to M$ be an epimorphism in $\LR$
and let $\sigma\colon\widehat R\to M$ be a morphism.
Since $\phi$ is surjective, there exists $n_0\in N$
such that $\phi(n_0)=\sigma(1)$.
Define
\[
\beta\colon\widehat R\longrightarrow N,
\qquad
\hat r\longmapsto\hat r\cdot n_0.
\]
Theorem~\ref{thm:Rhat-structure} ensures that
$\beta$ is continuous and that $\phi$ and $\sigma$
are $\widehat R$-linear. Hence
\[
\phi\beta(\hat r)
=\hat r\phi(n_0)
=\hat r\sigma(1)
=\sigma(\hat r).
\]
Thus $\beta$ is a morphism in $\LR$ satisfying
$\phi\circ\beta=\sigma$, which proves that
$\widehat R$ is projective.
Evaluation at $1$ is bijective: every morphism is $\widehat R$-linear, and every $x\in M$ defines the continuous orbit map $\hat r\mapsto\hat rx$. These maps separate distinct morphisms, so $\widehat R$ is a generator.
\end{proof}

Recall that an epimorphism $\theta\colon P\to K$
in $\LR$ is a \emph{projective cover} if $P$ is projective
and $\ker\theta$ is a superfluous subobject of $P$,
that is, if every closed submodule $N$ of $P$ satisfying
$N+\ker\theta=P$ necessarily coincides with $P$.
The following theorem extends the local result of Macdonald
\cite[5.13]{Ma} and the semilocal result of Nascimento Filho
\cite[Proposition~1.10]{NF}. In the complete semilocal case,
Ooishi \cite[p.~576]{Oo} had already described projective
covers of finitely generated modules by dualizing injective
envelopes. For the semisimple module $R/J(R)$ this construction
recovers the canonical epimorphism $R\to R/J(R)$. In contrast,
when $\Om$ is infinite, the product of residue fields in the
following theorem need not be semisimple as an algebraic module.

\begin{theorem}\label{thm:proj-cover}
Let $K=\prod_{\frm\in\Om}R/\frm$, endowed with the
product of the discrete topologies.
Then $K$ is a linearly compact $R$-module, and the
canonical epimorphism
\[
\theta\colon\widehat R\longrightarrow K
\]
is a projective cover in $\LR$.
\end{theorem}

\begin{proof}
As a product of discrete simple $R$-modules,
$K$ is linearly compact.
By Lemma~\ref{lem:Rhat-prod}, we have a canonical
isomorphism of topological rings
\[
\widehat R\cong
\prod_{\frm\in\Om}\widehat R_\frm.
\]
The residue maps $\widehat R_\frm\to R/\frm$
induce a continuous surjection
\[
\theta\colon\widehat R\longrightarrow K.
\]
Moreover,
\[
\ker\theta
=\prod_{\frm\in\Om}\frm\widehat R_\frm
=\operatorname{Jac}(\widehat R),
\]
where $\operatorname{Jac}(\widehat R)$ is the
Jacobson radical of $\widehat R$; here we use the fact that the Jacobson radical of a product of rings is the product of their Jacobson radicals, as follows from the componentwise criterion for invertibility.

By Lemma~\ref{lem:Rhat-proj}, $\widehat R$ is projective
in $\LR$. It remains to show that $\ker\theta$
is superfluous.

Let $N$ be a closed $R$-submodule of $\widehat R$
such that $N+\ker\theta=\widehat R$.
By Corollary~\ref{cor:closed-scalars},
$N$ is a $\widehat R$-submodule of $\widehat R$,
hence an ideal of $\widehat R$.

Since $N+\operatorname{Jac}(\widehat R)=\widehat R$,
there exist $a\in N$ and
$b\in\operatorname{Jac}(\widehat R)$ such that
$1=a+b$.
Then $a=1-b$ is a unit of $\widehat R$.
Consequently, $N=\widehat R$.

Therefore $\ker\theta$ is superfluous, and $\theta$
is a projective cover in $\LR$.
\end{proof}

If $\Om$ is infinite, $K=\widehat R/J(\widehat R)$ is not semisimple as an algebraic $\widehat R$-module: it is cyclic but contains an infinite direct sum of nonzero simple submodules, whereas a finitely generated semisimple module has finite length.

\begin{example}\label{ex:projcover}
\begin{enumerate}[label=\textup{(}\roman*\textup{)}]

\item For $R=\mathbb Z$, the canonical homomorphism
\[
\widehat{\mathbb Z}=\prod_p\mathbb Z_p
\longrightarrow\prod_p\mathbb F_p
\]
is a projective cover in $\LR$.
In this case, $\Rs=\prod_p\mathbb Z(p^\infty)$.

\item If $R$ is a complete local ring with maximal
ideal $\frm$ and residue field $k$, then
$\Rs=E_R(k)$ and $\widehat R=R$.
The canonical projection $R\to k$ is a projective
cover in $\LR$, recovering Macdonald's result
\cite[5.13]{Ma}.

\item For $R=\mathbb Z_p\times\mathbb Z_q$, with $p\ne q$,
we have $\widehat R=R$, and the canonical homomorphism
$R\to\mathbb F_p\times\mathbb F_q$ is a projective
cover in $\LR$.

\end{enumerate}
\end{example}
\section{Matlis--Macdonald duality and its applications}\label{sec:four}

We distinguish the global coefficient $E_\Omega=\bigoplus_{\frm\in\Om}E_R(R/\frm)$ from $R^*=\prod_{\frm\in\Om}E_R(R/\frm)$. In the local case $E$ denotes the injective envelope of the residue field. The symbol $\Dual$ denotes algebraic Matlis duality (with pointwise topology when viewed as a functor into $\LR$), $(-)^\vee$ the local continuous dual, and $(-)^\sharp$ the global topological dual.

As before, $R$ is endowed with the $\Om$-adic topology. For a ring $A$, we write $\mathrm{Mod}(A)$ for the category of $A$-modules. For each $\frm\in\Om$, the ring $\widehat R_\frm$ is a complete local Noetherian ring, and $\mathcal L_{\widehat R_\frm}$ denotes the category of linearly compact $\widehat R_\frm$-modules for the $\frm\widehat R_\frm$-adic topology on $\widehat R_\frm$.

We first establish the categorical form of the local decomposition theorem. We then combine it with classical Matlis duality and realize the resulting global duality through Macdonald's topological dual. Finally, we discuss monoidal structures, derived categories and local homology.

\subsection{Decomposition of \texorpdfstring{$\LR$}{LR}}\label{sec:decomp-cat}

\begin{theorem}\label{thm:decomp}
The functor
\[
\Phi\colon
\prod_{\frm\in\Om}\mathcal L_{\widehat R_\frm}
\longrightarrow\LR,
\]
defined on objects by
$\Phi((M(\frm))_\frm)=\prod_\frm M(\frm)$
and on morphisms by
$\Phi((f_\frm)_\frm)=\prod_\frm f_\frm$,
is an equivalence of categories.
\end{theorem}

\begin{proof}
By Theorem~\ref{thm:local-decomp}, the functor
$\Phi$ is well defined and essentially surjective.
It is clearly faithful, so it remains to prove
that it is full.

Let
\[
f\colon\prod_{\frm\in\Om}M(\frm)
\longrightarrow\prod_{\frm\in\Om}N(\frm)
\]
be a morphism in $\LR$. The componentwise
$\widehat R$-actions on these products are
continuous and extend the respective $R$-actions.
By the uniqueness assertion in
Theorem~\ref{thm:Rhat-structure}, they coincide
with the canonical $\widehat R$-module structures.
The same theorem therefore implies that $f$
is $\widehat R$-linear.

For each $\frm\in\Om$, let $e_\frm\in\widehat R$
be the canonical idempotent corresponding to
the $\frm$-th factor. Since
$f(e_\frm x)=e_\frm f(x)$, the map $f$ sends
$M(\frm)$ into $N(\frm)$ and thus induces a
continuous homomorphism
$f_\frm\colon M(\frm)\to N(\frm)$.
The surjectivity of the canonical projection
$\pi_\frm\colon\widehat R\to\widehat R_\frm$
ensures that $f_\frm$ is $\widehat R_\frm$-linear.

Moreover, for every $x=(x_\frm)_\frm$, the identity
\[
e_\frm f(x)=f(e_\frm x)=f_\frm(x_\frm)
\]
shows that the $\frm$-th component of $f(x)$
is $f_\frm(x_\frm)$. Consequently,
$f=\prod_\frm f_\frm$, proving that $\Phi$ is full
and hence an equivalence of categories.
\end{proof}

\subsection{Matlis duality}\label{sec:duality}

First suppose that $R$ is a complete local ring with maximal ideal $\frm$, residue field $k$ and $E=E_R(k)$; $E$ is Artinian, endowed with the discrete topology (Lemma~\ref{lem:Artdisc}). For an $R$-module $N$ put $\Dual(N)=\Hom_R(N,E)$ with the topology of pointwise convergence, i.e.\ with base of neighborhoods of $0$ the submodules $U_F=\{\varphi:\varphi|_F=0\}$, $F\subseteq N$ finite. For a linearly compact $M$ put $M^\vee:=\Hom_{\rm cont}(M,E)$, an $R$-module. We use classical Matlis duality over a complete local ring \cite[\S10.2]{BS}: \emph{(M1)} if $N$ is finitely generated, then $\Dual(N)$ is Artinian and $N\to\Dual\Dual(N)$ is an isomorphism; \emph{(M2)} if $A$ is Artinian, then $\Dual(A)$ is finitely generated and $A\to\Dual\Dual(A)$ is an isomorphism.

The following local anti-equivalence is the categorical form of Macdonald's duality \cite[6.6--6.7, 7.3 and 9.13]{Ma}; for finite modules and Artinian modules in the complete semilocal case, see Ooishi \cite[Theorem~1.6(6)]{Oo}. We include a direct proof to specify the topologies and functors.

\begin{theorem}[Matlis--Macdonald duality]\label{thm:duality}
Let $R$ be a complete local ring. The functors
\[
\Dual\colon\mathrm{Mod}(R)\rightleftarrows\LR
\colon(-)^\vee
\]
are mutually quasi-inverse contravariant equivalences,
with natural isomorphisms given by the evaluation
maps $N\to\Dual(N)^\vee$ and $M\to\Dual(M^\vee)$.
The same conclusion holds when $R$ is a complete semilocal ring, using $E=\bigoplus_{\frm\in\Om}E_R(R/\frm)$ with the discrete topology.
\end{theorem}

\begin{proof}
Suppose first that $R$ is local. For every $R$-module
$N$, the module $\Dual(N)$ is a closed submodule of
the product $E^N$, since it is defined by the
relations $\varphi(x+y)=\varphi(x)+\varphi(y)$
and $\varphi(rx)=r\varphi(x)$. As $E$ is discrete
and Artinian, Lemma~\ref{lem:lcprops} implies that
$\Dual(N)$ is linearly compact. Moreover, for every
finite subset $F\subseteq N$, the quotient
$\Dual(N)/U_F$ embeds into the $\Om$-torsion
module $E^F$. Thus $\Dual(N)$ is a topological
$R$-module by Lemma~\ref{lem:topmod}.
Since every homomorphism $f\colon N\to N'$
induces a continuous homomorphism $\Dual(f)$,
the functor $\Dual$ takes values in $\LR$.

Write $N=\bigcup_\alpha N_\alpha$ as the directed
union of its finitely generated submodules.
Restriction induces an isomorphism
\[
\Dual(N)\cong\varprojlim_\alpha\Dual(N_\alpha),
\]
whose transition maps are surjective by the
injectivity of $E$. Each $\Dual(N_\alpha)$ is
Artinian by \textup{(M1)} and discrete, since
$U_F=0$ whenever $F$ is a finite generating set
of $N_\alpha$. Moreover, every finite subset of
$N$ is contained in some $N_\alpha$, so the
pointwise topology on $\Dual(N)$ coincides with
the inverse limit topology.

It follows that every continuous homomorphism
$\Dual(N)\to E$ factors through some
$\Dual(N_\alpha)$. Conversely, every homomorphism
$\Dual(N_\alpha)\to E$ induces a continuous
homomorphism $\Dual(N)\to E$. Hence, by
\textup{(M1)}, we obtain natural isomorphisms
\[
\begin{aligned}
\Dual(N)^\vee
&\cong\varinjlim_\alpha
   \Hom(\Dual(N_\alpha),E)\\
&=\varinjlim_\alpha\Dual\Dual(N_\alpha)\\
&\cong\varinjlim_\alpha N_\alpha
=N.
\end{aligned}
\]
By naturality of the classical Matlis evaluation
maps, the resulting isomorphism
$N\to\Dual(N)^\vee$ is precisely the evaluation
map.

Now let $M$ be a linearly compact $R$-module.
By Theorem~\ref{thm:main} and
Lemma~\ref{lem:lcprops}\textup{(vi)}, we have
\[
M\cong\varprojlim_U M/U,
\]
where $U$ ranges over the open submodules of $M$
and each $M/U$ is Artinian. Since every continuous
homomorphism $M\to E$ factors through some $M/U$,
we may identify $M^\vee$ with the directed union
$\bigcup_U\Dual(M/U)$. By \textup{(M2)}, each
$\Dual(M/U)$ is finitely generated, and therefore
\[
\begin{aligned}
\Dual(M^\vee)
&\cong\varprojlim_U\Dual\Dual(M/U)\\
&\cong\varprojlim_U M/U\\
&\cong M.
\end{aligned}
\]
These isomorphisms are also topological. Indeed,
every finite subset of $M^\vee$ is contained in
some $\Dual(M/U)$, and each $\Dual(M/U)$ is
finitely generated. Consequently, the submodules
\[
\{\psi\in\Dual(M^\vee):
  \psi|_{\Dual(M/U)}=0\}
\]
form a neighborhood basis at zero for the
pointwise topology on $\Dual(M^\vee)$.
Under the above identifications, they are
precisely the kernels of the projections onto
$M/U$. Thus the pointwise topology coincides
with the inverse limit topology, and the
evaluation map
\[
M\longrightarrow\Dual(M^\vee),\qquad
x\longmapsto(\varphi\longmapsto\varphi(x)),
\]
is an isomorphism in $\LR$.

Since both evaluation maps are natural
isomorphisms, $\Dual$ and $(-)^\vee$ are mutually
quasi-inverse contravariant equivalences.

Finally, if $R$ is complete semilocal, then
Lemma~\ref{lem:Rhat-prod} gives a finite product
decomposition $R\cong\prod_{\frm\in\Om}\widehat R_\frm$.
The corresponding equivalences
\[
\mathrm{Mod}(R)\simeq
\prod_{\frm\in\Om}\mathrm{Mod}(\widehat R_\frm),
\qquad
\LR\simeq
\prod_{\frm\in\Om}\mathcal L_{\widehat R_\frm},
\]
the latter given by Theorem~\ref{thm:decomp},
identify the duality functors and their evaluation
maps with the corresponding componentwise
constructions. The result therefore follows
from the local case.
\end{proof}

\begin{corollary}\label{cor:duality-general}
For any commutative Noetherian ring $R$, there is
an equivalence of categories
\[
\LR\simeq
\Big(\prod_{\frm\in\Om}
\mathrm{Mod}(\widehat R_\frm)\Big)^{\rm op},
\]
induced by the assignment
\[
M\longmapsto
\big(\Hom_{\rm cont}
(M(\frm),E_{\widehat R_\frm}(R/\frm))\big)_\frm,
\]
where $M\cong\prod_{\frm\in\Om}M(\frm)$ is the
decomposition given by Theorem~\ref{thm:local-decomp}.
In particular, if $R$ is semilocal, then
$\LR\simeq\mathrm{Mod}(\widehat R)^{\rm op}$.
\end{corollary}

\begin{proof}
Combining the equivalence of
Theorem~\ref{thm:decomp} with the Matlis--Macdonald
duality of Theorem~\ref{thm:duality} over each
$\widehat R_\frm$ yields the asserted equivalence.

If $R$ is semilocal, then $\Om$ is finite and the
decomposition $\widehat R\cong
\prod_{\frm\in\Om}\widehat R_\frm$ induces an
equivalence
\[
\prod_{\frm\in\Om}\mathrm{Mod}(\widehat R_\frm)
\simeq\mathrm{Mod}(\widehat R),
\]
from which the last assertion follows.
\end{proof}

\begin{example}
If $R$ is a Dedekind domain that is not a field, each $\widehat R_\frm$ is a complete discrete valuation ring. Corollary~\ref{cor:duality-general} describes $\LR$ as the opposite of the product of the module categories of these rings. In particular this applies to $\mathbb Z$, $k[x]$ for a field $k$, and rings of integers of number fields.
\end{example}

\begin{proposition}\label{prop:pro-art}
Let $\operatorname{Art}(R)$ denote the essentially small
category of Artinian $R$-modules. Taking inverse limits,
with the limit topology of discrete modules, induces an
equivalence
\[
\operatorname{Pro}(\operatorname{Art}(R))\simeq\LR.
\]
\end{proposition}
\begin{proof}
The category is essentially small: every Artinian module
embeds into a finite direct sum of injective envelopes of
simple modules, since its socle is essential and has finite
length. We work with a small skeleton of this category.
By the dual of Deligne's cofinality theorem
\cite[Expos\'e~I, Proposition~8.1.6]{SGA4}, every small
cofiltered category admits an initial functor from the
opposite of a directed partially ordered set. Thus, up to
isomorphism in the pro-category, we may assume that each
inverse system is indexed by a directed set.
Every pro-object in this category can be represented by an
inverse system with surjective transition maps. Indeed, for
a cofiltered system $(A_i)$, the images of all arrows into
$A_i$ form a downward directed family of submodules of the
Artinian module $A_i$. This family has a least member $A_i'$
which is attained by some arrow. The transition maps restrict
to surjections between these stable images: for an arrow
$j\to i$, choose a further arrow into $j$ attaining $A_j'$,
and a common refinement with an arrow attaining $A_i'$.
The image of this refinement in $A_j$ is $A_j'$ and its
image in $A_i$ is $A_i'$. The inclusions $(A_i')\to(A_i)$
are a pro-isomorphism, since for each $i$ some transition
into $A_i$ factors through $A_i'$.

For a system with surjective transitions, put
$A=\varprojlim_i A_i$. By Theorem~\ref{thm:main}, $A$ is
linearly compact. Each projection $A\to A_i$ is surjective:
for a prescribed element of $A_i$, the compatibility
conditions and the prescribed coordinate define closed
cosets in $\prod_j A_j$ with the finite intersection
property. Surjectivity of transitions and directedness give
finite solvability, and linear compactness of the product
gives a simultaneous solution.

For another such system $(B_j)$, any continuous map
$A\to B_j$, with $B_j$ discrete, has open kernel and hence
factors through some projection $A\to A_i$. Surjectivity
of the projections ensures that two such factorizations
agree precisely when they agree at a common later stage.
Thus, writing $B=\varprojlim_j B_j$, we obtain naturally
\[
\operatorname{Hom}_{\LR}(A,B)
\cong\varprojlim_j\varinjlim_i\Hom_R(A_i,B_j).
\]
The right-hand side is the defining morphism set in the
pro-category. This proves full faithfulness. Essential
surjectivity follows from Theorem~\ref{thm:main}, using
the system of quotients by open submodules.
\end{proof}

\begin{remark}\label{rem:krause-pro}
Let $\mathcal C$ be the category of locally finitely supported
$\widehat R$-modules in the sense of Krause \cite[Section~3]{Kr}.
It identifies with $\prod_{\frm\in\Om}\mathrm{Mod}(\widehat R_\frm)$
by taking the direct sum of the components. This is precisely the underlying module category of $\mathcal S_R$ introduced below; the additional structure there specifies the topologies and continuous morphisms. Its Noetherian
objects have finite support and finitely generated components.
Krause's Proposition~3.2 gives an anti-equivalence between
$\operatorname{Art}(R)$ and the Noetherian objects of
$\mathcal C$. Since $\mathcal C$ is locally Noetherian,
it is the Ind-category of its Noetherian objects. Passing
to Pro- and Ind-categories therefore recovers
Corollary~\ref{cor:duality-general}. Proposition~\ref{prop:pro-art}
identifies this categorical construction with the actual
limit topologies and continuous morphisms of $\LR$.
\end{remark}

By Corollary~\ref{cor:duality-general}, we have an
equivalence $\LR\simeq\mathcal A^{\rm op}$, where
\[
\mathcal A=
\prod_{\frm\in\Om}\mathrm{Mod}(\widehat R_\frm).
\]
This equivalence has several categorical consequences.

\begin{corollary}\label{cor:categorical}
The following statements hold:
\begin{enumerate}[label=\textup{(}\roman*\textup{)}]
\item $\LR$ is complete and cocomplete.
Products and inverse limits are the topological
ones. Under the above equivalence, coproducts
in $\LR$ correspond to products in $\mathcal A$.
In general, the coproduct of a family $(M_i)$
cannot be realized as the algebraic direct sum
$\bigoplus_i M_i$ endowed with any topology.
In particular, the forgetful functor
$\LR\to\mathrm{Mod}(R)$ does not preserve
coproducts.

\item $\LR$ is abelian and satisfies AB3, AB3$^*$,
AB4, AB4$^*$ and AB5$^*$. In particular, products,
coproducts and cofiltered limits are exact,
and $\LR^{\rm op}$ is a Grothendieck category.

\item $\widehat R$ is a projective generator
of $\LR$.

\item $\LR$ does not satisfy
AB5 and is therefore not a Grothendieck category.
\end{enumerate}
\end{corollary}

\begin{proof}
Since each $\mathrm{Mod}(\widehat R_\frm)$ is a
Grothendieck category with exact products, and
limits and colimits in $\mathcal A$ are computed
componentwise, $\mathcal A$ is itself a Grothendieck
category with exact products. The equivalence
$\LR\simeq\mathcal A^{\rm op}$ therefore implies
that $\LR$ is complete, cocomplete and abelian,
and satisfies AB3, AB3$^*$, AB4, AB4$^*$ and
AB5$^*$. The description of products and inverse
limits follows from Lemma~\ref{lem:lcprops}.

To see that coproducts need not coincide with
algebraic direct sums,
fix $\frm\in\Om$ and put $k=R/\frm$.
Under the duality, the coproduct of countably
many copies of $k$ is identified with
$\Hom_k(k^{\mathbb N},k)$. By the
Erd\H{o}s--Kaplansky dimension theorem,
$k^{\mathbb N}$ has uncountable dimension over
$k$. Its algebraic dual has dimension at least
as large, since the coordinate functionals
associated with a basis are linearly independent.
Consequently, this coproduct is not isomorphic,
even as an $R$-module, to the algebraic direct
sum $k^{(\mathbb N)}$.

That $\widehat R$ is a projective generator of
$\LR$ follows from Lemma~\ref{lem:Rhat-proj}.

Finally, under the equivalence
$\LR\simeq\mathcal A^{\rm op}$, condition AB5
for $\LR$ corresponds to condition AB5$^*$ for
$\mathcal A$. It therefore suffices to exhibit
a failure of exactness of cofiltered limits in
one of the component categories.

Fix $\frm\in\Om$, put $S=\widehat R_\frm$, and
consider the free $S$-module
$F=\bigoplus_{i\ge1}S$ together with its descending
filtration $F_n=\bigoplus_{i\ge n}S$. The short
exact sequences
\[
0\longrightarrow F_n\longrightarrow F
\longrightarrow F/F_n\longrightarrow0
\]
form a short exact sequence of inverse systems,
with the middle system being constant. However,
\[
\varprojlim_n F_n=0,\qquad
\varprojlim_n F=F,\qquad
\varprojlim_n F/F_n\cong\prod_{i\ge1}S.
\]
Since $S\ne0$, the canonical homomorphism
$F\to\prod_{i\ge1}S$ is not surjective.
Thus cofiltered limits are not exact in
$\mathrm{Mod}(S)$, and hence neither in
$\mathcal A$. It follows that $\LR$ does not
satisfy AB5.
\end{proof}

\begin{remark}\label{rem:consistency}
Theorem~\ref{thm:duality} recovers and explains the results of Section~\ref{sec:three} (for $R$ complete local): $\LR^{\rm op}\simeq\mathrm{Mod}(R)$ is Grothendieck (Theorem~\ref{thm:cogen}); $R^*=E=\Dual(R)$ is an injective cogenerator because $R$ is a projective generator; $\widehat R=R=\Dual(E)$ is projective because $E$ is injective (Lemma~\ref{lem:Rhat-proj}); and $\widehat R\to K=R/\frm$ is a projective cover because $E$ is the injective envelope of the socle (Theorem~\ref{thm:proj-cover}). Counterexample~\ref{cex:disc} also becomes transparent: $\Hom_{\LR}(\prod_{\mathbb N}k,E)=\Hom_{\rm cont}(\prod k,E)=\bigoplus_{\mathbb N}k$, so discontinuous functionals are excluded. Moreover, $\LR$ has enough projectives: since $E$ is a cogenerator, every $R$-module $N$ embeds in a product $E^I$, so every linearly compact module $M=\Dual(N)$ is a quotient of $\Dual(E^I)$, which is the coproduct in $\LR$ of $I$ copies of the projective object $\widehat R=\Dual(E)$ (not the product $\prod_I\widehat R$).
\end{remark}

A topological module is called \emph{profinite} if it is an inverse limit (with the limit topology) of discrete modules of finite length.

\begin{proposition}\label{prop:profinite}
Let $R$ be a complete semilocal ring and let
$J=\operatorname{Jac}(R)$. Under the duality of
Theorem~\ref{thm:duality}, the following
correspondences hold:
\begin{enumerate}[label=\textup{(}\alph*\textup{)}]
\item Finitely generated modules correspond to
discrete Artinian modules.
\item $J$-torsion modules correspond to profinite
linearly compact modules.
\item Modules of finite length correspond to
modules of finite length.
\end{enumerate}
\end{proposition}
\begin{proof}
The correspondences in \textup{(a)} and
\textup{(c)} follow from \textup{(M1)} and
\textup{(M2)}, together with the finite product
decomposition of $R$ into complete local rings
and the fact that Matlis duality preserves
finite length.

Now let $N$ be a $J$-torsion module. Since every
finitely generated submodule $N_\alpha$ of $N$
has finite length, the isomorphism
\[
\Dual(N)\cong\varprojlim_\alpha\Dual(N_\alpha)
\]
exhibits $\Dual(N)$ as an inverse limit of
modules of finite length and hence as a
profinite linearly compact module.

Conversely, suppose that $M=\Dual(N)$ is
profinite, and write
$M\cong\varprojlim_\gamma F_\gamma$, where each
$F_\gamma$ has finite length. Replacing each
$F_\gamma$ by the image of the canonical
projection $M\to F_\gamma$, we may assume
that these projections, and hence the
transition maps, are surjective.

Dualizing the canonical projections and using
the evaluation isomorphism
$N\cong M^\vee$ of Theorem~\ref{thm:duality},
we identify each $\Dual(F_\gamma)$ with a
submodule of $N$. Since every continuous
homomorphism $M\to E$ factors through some
$F_\gamma$, we obtain
\[
N=\bigcup_\gamma\Dual(F_\gamma).
\]
Thus $N$ is a directed union of submodules
of finite length and is therefore $J$-torsion.
\end{proof}

\begin{corollary}\label{cor:profinite-global}
For $M\in\LR$, profinitude is equivalent to profinitude of every
$M(\frm)$, and to $\frn_\frm$-torsion of every $M(\frm)^\vee$,
where $\frn_\frm=\frm\widehat R_\frm$.
\end{corollary}
\begin{proof}
A closed submodule of a profinite module is the inverse limit
of its images in the finite-length quotients. Each component
is a closed direct summand. Conversely a product of profinite
modules is the inverse limit of finite products of their
finite-length quotients. The last equivalence follows from
Proposition~\ref{prop:profinite} applied to each local factor.
\end{proof}

\subsection{Macdonald's topological dual and biduality}\label{sec:macdonald-dual}

The construction below has its origins in Leptin
\cite[\S6]{Le2} and Macdonald \cite[\S\S8--9]{Ma}; see also
M\"uller \cite[Lemma~10]{Mu71} and Anh
\cite[Theorem~4.11]{Anh}. We give a direct componentwise
construction and then compare it with Anh's general theorem.

Throughout this subsection a \emph{topological module} is a Hausdorff linearly topologized $R$-module in the sense of Subsection~\ref{sec:lc} (so for every open $U$ and every $x\in M$ there is $I\in\Ical$ with $Ix\subseteq U$, Lemma~\ref{lem:topmod}). Put
\[
E_{\frm}=E_R(R/\frm),\qquad
E_\Omega=\bigoplus_{\frm\in\Om}E_{\frm}\ \text{(discrete)},
\qquad
\Dual_{\frm}=\Hom_{\widehat R_{\frm}}(-,E_{\frm}).
\]
Then $E_\Omega$ is an injective $\Om$-torsion cogenerator.
For a topological module $M$, let
$M^\sharp=\Hom_{\rm cont}(M,E_\Omega)$
denote the module of continuous $R$-linear maps.
We endow $M^\sharp$ with the linear topology generated by the annihilators
$C^\circ=\{u:u(C)=0\}$, where $C\subseteq M$ runs over the linearly compact $\Om$-separated submodules ($\bigcap_{I\in\Ical}IC=0$); this is Macdonald's topology \cite[\S8]{Ma}, written for the discrete module $E_\Omega$. Whenever the dual is again a topological module, let $\omega\colon M\to M^{\sharp\sharp}$ be the evaluation map.

\medskip
\noindent\textbf{The category $\mathcal S_R$.}
The modules on the other side of the duality
are modules over $\widehat R$, and their
topologies are defined relative to $\widehat R$
rather than to $R$.

Let $\mathcal S_R$ be the category whose objects
are $\widehat R$-modules $X$ satisfying
\[
X=\bigoplus_{\frm\in\Om}X_\frm,
\qquad X_\frm=e_\frm X,
\]
and whose morphisms are $\widehat R$-linear maps.
Thus every element of $X$ has finite support.
Equivalently, an object of $\mathcal S_R$ is
a direct sum of arbitrary $\widehat R_\frm$-modules
$X_\frm$, with $\widehat R=\prod_{\frm\in\Om}
\widehat R_\frm$ acting componentwise.

For each $X\in\mathcal S_R$, we endow $X$ with
the topology $\tau_X$ having as a basis of
neighborhoods of zero the $\widehat R$-submodules
$U\subseteq X$ for which $X/U$ is $\Om$-torsion.
Every $\widehat R$-linear map between objects
of $\mathcal S_R$ is continuous with respect
to these topologies.

Since every $\widehat R$-linear map commutes
with the idempotents $e_\frm$, we have a natural
isomorphism
\[
\Hom_{\widehat R}(X,Y)
\cong
\prod_{\frm\in\Om}
\Hom_{\widehat R_\frm}(X_\frm,Y_\frm).
\]
Consequently, there is an equivalence of categories
\[
\mathcal S_R\simeq
\prod_{\frm\in\Om}\mathrm{Mod}(\widehat R_\frm).
\]

It is important to distinguish the topology
$\tau_X$ from the notion of linear discreteness
relative to $R$ introduced in
Subsection~\ref{sec:ld}.
Indeed, take $R=\mathbb Z_{(p)}$ and
$X=\widehat R=\mathbb Z_p$, endowed with its
$p$-adic topology. The $R$-submodule
$\mathbb Z_{(p)}$ of $\mathbb Z_p$ is dense
and proper, hence not closed. By
Lemma~\ref{lem:ld3}, every submodule of a
linearly discrete $R$-module is closed.
Thus $X$ is not linearly discrete as an
$R$-module.

Moreover, an $R$-linear map between objects
of $\mathcal S_R$ need not be $\widehat R$-linear
or continuous. To see this, consider the composite
\[
\mathbb Z_p
\longrightarrow
\mathbb Z_p/\mathbb Z_{(p)}
\xrightarrow{h}
E_{(p)}=\mathbb Z(p^\infty),
\]
where $h$ is a nonzero $R$-linear map.
Such a map exists because $E_{(p)}$ is an
injective cogenerator of $\mathrm{Mod}(R)$
and $\mathbb Z_p/\mathbb Z_{(p)}\ne0$.
The composite is nonzero but vanishes on
$\mathbb Z_{(p)}$. Since it vanishes at $1$,
it cannot be $\mathbb Z_p$-linear. Nor can it
be continuous, since it vanishes on a dense
submodule and its codomain is discrete.

This example explains why the morphisms of
$\mathcal S_R$ are required to be
$\widehat R$-linear rather than merely
$R$-linear.
\begin{lemma}\label{lem:SR}
Let $X,Y\in\mathcal S_R$ and $\frm\in\Om$.
The following statements hold:
\begin{enumerate}[label=\textup{(}\roman*\textup{)}]
\item $\tau_X$ is a Hausdorff linear topology
for which scalar multiplication
$\widehat R\times X\to X$
\textup{(}and hence $R\times X\to X$\textup{)}
is continuous, and every $\widehat R$-submodule
of $X$ is closed. Moreover, $X_\frm$, endowed
with the induced topology, is a linearly discrete
module over the complete local ring
$\widehat R_\frm$ in the sense of
Subsection~\ref{sec:ld}.

\item A map $f\colon X\to Y$ is continuous and
$R$-linear if and only if it is $\widehat R$-linear.
In particular,
\[
\Hom_{\rm cont}(X,E_\Omega)
=
\Hom_{\widehat R}(X,E_\Omega)
\cong
\prod_{\frm\in\Om}\Dual_\frm(X_\frm).
\]
\end{enumerate}
\end{lemma}

\begin{proof}
The submodules defining $\tau_X$ are closed
under finite intersections, since
\[
X/(U\cap V)\hookrightarrow X/U\oplus X/V
\]
and the class of $\Om$-torsion modules is closed
under finite direct sums and submodules.
Thus $\tau_X$ is a linear topology.

For each basic open submodule $U$ of $X$
and each $x\in X$, there exists $I\in\Ical$
such that $Ix\subseteq U$. Since $U$ is an
$\widehat R$-submodule, we also have
$(I\widehat R)x\subseteq U$. As $I\widehat R$
is open in $\widehat R$, the neighborhood
criterion for continuity of scalar multiplication
applies. In particular, scalar multiplication
$R\times X\to X$ is continuous.

Let $N$ be an $\widehat R$-submodule of $X$
and let $x\in X\setminus N$. Writing $\bar x$
for the image of $x$ in $X/N$, choose
$\frm\in\Om$ such that $e_\frm\bar x\ne0$.
The cyclic $\widehat R_\frm$-module
$\widehat R_\frm e_\frm\bar x$ has a simple
quotient and therefore admits a nonzero
$\widehat R_\frm$-linear map to
$E_\frm=E_{\widehat R_\frm}(R/\frm)$.
By injectivity of $E_\frm$, this map extends
to $e_\frm(X/N)$. Composing with the canonical
projection $X/N\to e_\frm(X/N)$, we obtain
an $\widehat R$-linear map
$\varphi\colon X/N\to E_\frm$ such that
$\varphi(\bar x)\ne0$.

Let $U$ be the kernel of the composite
\[
X\longrightarrow X/N
\xrightarrow{\varphi}E_\frm.
\]
Since $X/U$ embeds into the $\Om$-torsion
module $E_\frm$, the submodule $U$ is open.
Moreover, $N\subseteq U$ and $x\notin U$.
Taking $N=0$ shows that $\tau_X$ is Hausdorff,
while the general case shows that every
$\widehat R$-submodule of $X$ is closed.

The open submodules of $X_\frm$ in the induced
topology are precisely the $\widehat R_\frm$-submodules
$U_\frm$ for which $X_\frm/U_\frm$ is $\frm$-torsion.
Indeed, if $U$ is open in $X$, then
$X_\frm/(U\cap X_\frm)$ embeds into $X/U$
and is therefore $\frm$-torsion. Conversely,
if $X_\frm/U_\frm$ is $\frm$-torsion, then
\[
U_\frm\oplus
\bigoplus_{\frm'\ne\frm}X_{\frm'}
\]
is open in $X$. Thus every $\frm$-torsion
quotient of $X_\frm$ is discrete, proving
that $X_\frm$ is linearly discrete over
$\widehat R_\frm$. This establishes
\textup{(i)}.

To prove \textup{(ii)}, let $f\colon X\to Y$
be $\widehat R$-linear. For every open submodule
$V$ of $Y$, the quotient $X/f^{-1}(V)$ embeds
into the $\Om$-torsion module $Y/V$.
Hence $f^{-1}(V)$ is open, and $f$ is continuous.

Conversely, suppose that $f$ is continuous
and $R$-linear. For each fixed $x\in X$,
the continuous maps $\widehat R\to Y$ given by
\[
\hat r\longmapsto f(\hat rx)
\qquad\text{and}\qquad
\hat r\longmapsto\hat rf(x)
\]
agree on the dense image of $R$ in $\widehat R$.
Since $Y$ is Hausdorff, they agree everywhere.
Thus $f$ is $\widehat R$-linear.

Finally, $E_\Omega$ belongs to $\mathcal S_R$
and its topology is discrete. The equality
\[
\Hom_{\rm cont}(X,E_\Omega)
=
\Hom_{\widehat R}(X,E_\Omega)
\]
therefore follows from what we have just proved.
Since every $\widehat R$-linear map commutes
with the idempotents $e_\frm$, restriction
to the components yields the natural isomorphism
\[
\Hom_{\widehat R}(X,E_\Omega)
\cong
\prod_{\frm\in\Om}
\Hom_{\widehat R_\frm}(X_\frm,E_\frm)
=
\prod_{\frm\in\Om}\Dual_\frm(X_\frm).
\]
\end{proof}

\begin{lemma}\label{lem:omega-components}
The following statements hold:
\begin{enumerate}[label=\textup{(}\roman*\textup{)}]
\item Let $\frm\ne\frm'$ and let $Y$ be a
topological $\widehat R_{\frm'}$-module, where
$\widehat R_{\frm'}$ is endowed with its
$\frm'$-adic topology. Then every continuous
$R$-linear map $f\colon Y\to E_\frm$, with
$E_\frm$ endowed with the discrete topology,
is zero.

\item Let $X$ be a Hausdorff topological
$R$-module on which
$\widehat R=\prod_{\frm\in\Om}\widehat R_\frm$
acts continuously, extending the $R$-module
structure. Every closed $R$-submodule $C$ of
$X$ is an $\widehat R$-submodule; in particular,
$e_\frm C\subseteq C$ for every $\frm\in\Om$.
If $X=\prod_{\frm\in\Om}X_\frm$ has the product
topology and $\widehat R$ acts componentwise,
then $C=\prod_{\frm\in\Om}e_\frm C$.

\item Let $C=\prod_{\frm\in\Om}C(\frm)$, where
each $C(\frm)$ is an $\widehat R_\frm$-module.
Then $C$ is $\Om$-separated if and only if
each $C(\frm)$ is $\frm$-separated.

\item Let $R$ be complete local and let $M$
be a linearly compact $R$-module. Set
$N=M^\vee$, so that $M\cong\Dual(N)$ by
Theorem~\ref{thm:duality}. For every finitely
generated ideal $\mathfrak a$ of $R$, there
is a natural topological isomorphism
\[
M/\mathfrak a M\cong\Dual(0:_N\mathfrak a).
\]

\item Under the hypotheses of \textup{(iv)},
the following conditions are equivalent:
$M$ is $\frm$-separated, $N$ is torsion,
and $M$ is profinite.
Moreover, quotients of $\frm$-separated
linearly compact modules by closed submodules
are $\frm$-separated, and every discrete
$\frm$-separated linearly compact module
has finite length.
\end{enumerate}
\end{lemma}
\begin{proof}
(i) Take $s\in\frm'\setminus\frm$ and $y\in Y$. The map $\widehat R_{\frm'}\to Y$, $\hat r\mapsto\hat ry$, is continuous at $0$, and $\ker f$ is an open neighborhood of $0=0\cdot y$ in $Y$, so $\frm'^{\,n}y\subseteq\ker f$ for some $n$ (here $\frm'^{\,n}$ means $\frm'^{\,n}\widehat R_{\frm'}$). In particular $s^ny\in\ker f$, i.e.\ $s^nf(y)=0$. Since $s\notin\frm$ acts invertibly on the $\frm$-torsion module $E_{\frm}$, $f(y)=0$.

(ii) The image of $R$ is dense in $\widehat R$, and for fixed $x\in C$ the map $\widehat R\to X$, $\hat r\mapsto\hat rx$, is continuous; hence $\hat rx$ lies in the closure of $Rx\subseteq C$, which is $C$. If $X=\prod X_{\frm}$ and $x_{\frm}\in e_{\frm}C$, the finite partial sums of the family $(x_{\frm})$ lie in $C$ (as $e_\frm C\subseteq C$) and converge to it, so $(x_{\frm})\in C$; the inclusion $C\subseteq\prod e_\frm C$ is clear.

(iii) Let $I=(a_1,\dots,a_t)=\frm_1^{n_1}\cdots\frm_k^{n_k}$. Then $I\widehat R_{\frm}=\widehat R_{\frm}$ for $\frm\notin\{\frm_i\}$, and since $I$ is finitely generated, $IC=\prod_{i\le k}\frm_i^{n_i}C(\frm_i)\times\prod_{\frm\ne\frm_i}C(\frm)$. Hence $\bigcap_IIC=\prod_{\frm}\bigcap_n\frm^nC(\frm)$.

(iv) For $\mathfrak a=(a_1,\dots,a_r)$ one has $\mathfrak a\Dual(N)=\{\psi\in\Dual(N):\psi|_{(0:_N\mathfrak a)}=0\}$: if $\psi=\sum a_i\varphi_i$ it vanishes on $(0:_N\mathfrak a)$; conversely such a $\psi$ factors through the image of $N\to N^r$, $x\mapsto(a_ix)$, and extends to $N^r\to E$ by injectivity of $E$. Restriction onto $\Dual(0:_N\mathfrak a)$ is surjective by injectivity and is continuous for the pointwise topologies; it induces a topological isomorphism on the quotient by the exact topological duality. 

\textup{(v)} Taking $\mathfrak a=\frm^n$ in \textup{(iv)}, we obtain $\bigcap_n\frm^n\Dual(N)=\Dual(N/\Gamma_{\frm}N)$, which is $0$ iff $N=\Gamma_{\frm}N$, because $E$ is a cogenerator. The equivalence with ``profinite'' is Proposition~\ref{prop:profinite}. A quotient $M/U$ is $\Dual(N')$ with $N'=(M/U)^\vee\subseteq N$, again torsion. If $M$ is discrete and linearly compact, it is Artinian, $N=\Dual(M)$ is finitely generated by (M2), hence of finite length when torsion, and so is $M=\Dual(N)$.
\end{proof}

\begin{proposition}\label{prop:local-macdonald-topology}
Let $R$ be complete local.
\begin{enumerate}[label=\textup{(}\alph*\textup{)}]
\item If $N$ is a linearly discrete module, then $N^\sharp=\Dual(N)$ with the topology of pointwise convergence, and a linearly compact $\frm$-separated submodule of $N$ is finitely generated.
\item If $M$ is linearly compact, then $M^\sharp=M^\vee$, and the topology of $M^\sharp$ is the linearly discrete topology $\tau$, whose open submodules are the $U\subseteq M^\vee$ with $M^\vee/U$ $\frm$-torsion. If $M$ is $\frm$-separated, $M^\sharp$ is discrete.
\end{enumerate}
\end{proposition}

\begin{proof}
(a) Every $R$-linear map $N\to E$ is continuous (Lemma~\ref{lem:ld2}), so only the topologies need comparing. \emph{Each $U_F=\{\varphi:\varphi|_F=0\}$ is some $C^\circ$:} take $C=\langle F\rangle$; the induced topology on the finitely generated module $C$ is the $\frm$-adic one (an open $C\cap U$ contains $\frm^nC$ since $C/C\cap U\hookrightarrow N/U$ is torsion; conversely, if $U'\subseteq N$ is maximal with $U'\cap C=\frm^nC$ (Zorn), then $N/U'$ is an essential extension of the finite-length module $C/\frm^nC$, hence torsion (it embeds into the injective envelope of $C/\frm^nC$, a finite direct sum of copies of $E$), so $U'$ is open and $\frm^nC=C\cap U'$ is open in $C$), so $C$ is linearly compact (Proposition~\ref{prop:fg-lcsd}) and $\frm$-separated (Krull) and $C^\circ=U_F$.

\emph{Each $C^\circ$ is some $U_F$:} let $C\subseteq N$ be linearly compact and $\frm$-separated. It is semi-discrete because every submodule of $N$ is closed. By Theorem~\ref{thm:Z} and Remark~\ref{rem:Zo-notion}, $C$ is minimax. Since the quotient of a complete Noetherian local ring by its annihilator is complete local, Lemma~\ref{lem:reflexive} makes $C$ Matlis reflexive. Its algebraic separatedness and Theorem~\ref{thm:reflexive} imply that $C$ is finitely generated, recovering Macdonald's criterion \cite[7.3]{Ma}. Thus $C=\langle F\rangle$ for a finite set $F$, and $C^\circ=U_F$.

(b) Put $N=M^\vee$, so $M=\Dual(N)$ (Theorem~\ref{thm:duality}). Let $C\subseteq M$ be linearly compact; it is closed (Lemma~\ref{lem:lcprops}), and the inclusion $\iota\colon C\to M$ is a monomorphism of $\LR$. Since $(-)^\vee$ is an exact anti-equivalence, $\iota^\vee\colon N\to C^\vee$ is onto, and its kernel is $\{u:u|_C=0\}=C^\circ$; so $C^\vee\cong N/C^\circ$. By Lemma~\ref{lem:omega-components}\textup{(v)}, $C$ is $\frm$-separated iff $C^\vee$ is torsion, i.e.\ iff $N/C^\circ$ is $\frm$-torsion.

Conversely, let $U\subseteq N$ be a submodule with $N/U$ torsion. Then $C:=\Dual(N/U)\subseteq\Dual(N)=M$ is a closed linearly compact submodule, it is $\frm$-separated by the same lemma, and $C^\circ=U$ because $E$ is a cogenerator. Hence the sets $C^\circ$ are exactly the submodules $U\subseteq N$ with $N/U$ $\frm$-torsion, which are the open submodules of $\tau$. The last assertion is $M^\circ=0$.
\end{proof}

In the complete semilocal case the dual topology used here
also agrees with the construction in Nascimento Filho \cite{NF}.
The distinction between the direct sum $E_\Omega$ and the product $R^*$
is essential in the general case.

\begin{theorem}[Biduality for arbitrary $\Om$]
\label{thm:biduality}
The following statements hold:
\begin{enumerate}[label=\textup{(}\roman*\textup{)}]
\item If $M=\prod_{\frm}M(\frm)\in\LR$, then
\[
M^\sharp=\bigoplus_{\frm}M(\frm)^\vee
\in\mathcal S_R,
\]
with the topology $\tau$.

\item If $X=\bigoplus_{\frm}X_{\frm}\in\mathcal S_R$,
then
\[
X^\sharp=\prod_{\frm}\Dual_{\frm}(X_{\frm})
\in\LR,
\]
with the product of the pointwise topologies.

\item The evaluation maps
$\omega_M\colon M\to M^{\sharp\sharp}$ and
$\omega_X\colon X\to X^{\sharp\sharp}$,
for $M\in\LR$ and $X\in\mathcal S_R$,
are isomorphisms of topological modules.
Consequently, the functors
\[
(-)^\sharp\colon\LR\rightleftarrows\mathcal S_R
\]
are mutually quasi-inverse contravariant
equivalences, where
$\mathcal S_R\simeq
\prod_{\frm}\mathrm{Mod}(\widehat R_\frm)$.

\item If $R$ is complete semilocal, then
$\mathcal S_R$ is the category of $R$-modules
endowed with their linearly discrete topologies,
and \textup{(iii)} recovers Macdonald's duality
theorem \cite[9.13]{Ma}.
\end{enumerate}
\end{theorem}

\begin{proof}
Let $M=\prod_\frm M(\frm)\in\LR$ and let
$u\colon M\to E_\Omega$ be a continuous
$R$-linear map. Since $E_\Omega$ is discrete,
the kernel of $u$ is open and hence contains
$\prod_{\frm\notin F}M(\frm)$ for some finite
subset $F\subseteq\Om$. Thus
$u=\sum_{\frm\in F}u_\frm$, where
$u_\frm=u\circ e_\frm$.

For each $\frm'\in\Om$, the component
$p_{\frm'}u_\frm\colon M(\frm)\to E_{\frm'}$
is continuous. Since $M(\frm)$ is a topological
$\widehat R_\frm$-module by
Theorem~\ref{thm:local-decomp},
Lemma~\ref{lem:omega-components}\textup{(i)}
implies that $p_{\frm'}u_\frm=0$ whenever
$\frm'\ne\frm$. We may therefore identify
$u_\frm$ with an element of
\[
M(\frm)^\vee=
\Hom_{\rm cont}(M(\frm),E_\frm).
\]
Conversely, every finitely supported family
of such homomorphisms defines a continuous
$R$-linear map $M\to E_\Omega$. Consequently,
as a module,
\[
M^\sharp=\bigoplus_{\frm}M(\frm)^\vee,
\]
where each $e_\frm$ acts as the corresponding
coordinate projection.

It remains to identify the topology of
$M^\sharp$. Let $C$ be a linearly compact
$\Om$-separated submodule of $M$. Since $C$
is closed, Lemma~\ref{lem:omega-components}
\textup{(ii)} and \textup{(iii)} give
\[
C=\prod_\frm C(\frm),
\qquad C(\frm)=e_\frm C,
\]
where each $C(\frm)$ is linearly compact
and $\frm$-separated. Here linear compactness
over $R$ and over $\widehat R_\frm$ are
equivalent, since the closed $R$-submodules
are precisely the closed
$\widehat R_\frm$-submodules.

Conversely, every family of linearly compact
$\frm$-separated submodules
$C(\frm)\subseteq M(\frm)$ gives a linearly
compact $\Om$-separated submodule
$C=\prod_\frm C(\frm)$ of $M$.
Under the above identification of $M^\sharp$,
we have
\[
C^\circ=\bigoplus_\frm C(\frm)^\circ.
\]
By Proposition~\ref{prop:local-macdonald-topology}
\textup{(b)}, applied to $\widehat R_\frm$,
the annihilators $C(\frm)^\circ$ run over
all submodules $U_\frm\subseteq M(\frm)^\vee$
for which $M(\frm)^\vee/U_\frm$ is
$\frm$-torsion. Hence the annihilators
$C^\circ$ are precisely the submodules
$\bigoplus_\frm U_\frm$ for which
\[
\bigoplus_\frm M(\frm)^\vee/U_\frm
\]
is $\Om$-torsion. These are exactly the
open $\widehat R$-submodules defining the
topology $\tau$. This proves \textup{(i)}.

Now let $X=\bigoplus_\frm X_\frm\in\mathcal S_R$.
By Lemma~\ref{lem:SR}\textup{(ii)}, we have
the module identification
\[
X^\sharp=
\Hom_{\widehat R}(X,E_\Omega)
\cong\prod_\frm\Dual_\frm(X_\frm).
\]

Let $C$ be a linearly compact $\Om$-separated
submodule of $X$. Since $C$ is closed,
Lemma~\ref{lem:omega-components}\textup{(ii)}
implies that it is an $\widehat R$-submodule.
The $\widehat R$-module structure induced
from $X$ is continuous and therefore coincides
with the canonical structure given by
Theorem~\ref{thm:Rhat-structure}.
By Theorem~\ref{thm:local-decomp}, we obtain
the topological decomposition
\[
C\cong\prod_\frm e_\frm C.
\]
Only finitely many of the components $e_\frm C$
can be nonzero. Otherwise, the product
decomposition would yield an element of $C$
with infinitely many nonzero components,
contrary to $C\subseteq\bigoplus_\frm X_\frm$.

Thus $C=\bigoplus_{\frm\in F}C_\frm$ for some
finite subset $F\subseteq\Om$, where each
$C_\frm=e_\frm C$ is a linearly compact
$\frm$-separated submodule of $X_\frm$.
Since $X_\frm$ is linearly discrete over
$\widehat R_\frm$ by
Lemma~\ref{lem:SR}\textup{(i)},
Proposition~\ref{prop:local-macdonald-topology}
\textup{(a)} implies that each $C_\frm$ is
finitely generated. Moreover,
\[
C^\circ=
\prod_{\frm\in F}C_\frm^\circ
\times
\prod_{\frm\notin F}\Dual_\frm(X_\frm).
\]
By the same proposition, the annihilators
$C_\frm^\circ$ form a basis of neighborhoods
of zero for the pointwise topology on
$\Dual_\frm(X_\frm)$. Conversely, every basic
neighborhood of zero in the product of the
pointwise topologies arises in this way,
by taking $C$ to be a finite direct sum of
submodules generated by finite subsets of
the corresponding $X_\frm$.

Thus the topology of $X^\sharp$ is the
product of the pointwise topologies.
Since each $\Dual_\frm(X_\frm)$ is linearly
compact by Theorem~\ref{thm:duality},
Theorem~\ref{thm:local-decomp} implies that
$X^\sharp\in\LR$. This proves \textup{(ii)}.

Combining \textup{(i)} and \textup{(ii)},
we obtain
\[
M^{\sharp\sharp}
\cong
\prod_\frm\Dual_\frm(M(\frm)^\vee).
\]
Under this identification, the evaluation
map $\omega_M$ is the product of the local
evaluation maps
\[
\omega_{M(\frm)}\colon
M(\frm)\longrightarrow
\Dual_\frm(M(\frm)^\vee).
\]
Each of these maps is a topological
isomorphism by Theorem~\ref{thm:duality},
and hence so is $\omega_M$.

Similarly, for $X\in\mathcal S_R$, we have
\[
X^{\sharp\sharp}
\cong
\bigoplus_\frm\Dual_\frm(X_\frm)^\vee
\cong
\bigoplus_\frm X_\frm=X,
\]
where the second isomorphism is induced by
the local evaluation maps. By \textup{(i)},
applied to $X^\sharp$, the topology of
$X^{\sharp\sharp}$ is the topology $\tau$
determined by its $\widehat R$-module
structure. Since the evaluation map
$\omega_X$ is an $\widehat R$-module
isomorphism, it identifies this topology
with $\tau_X$. Thus $\omega_X$ is a
topological isomorphism.

On morphisms, the dual functors are given
by $f^\sharp(u)=u\circ f$. Under the above
componentwise descriptions, these are
precisely the corresponding local dual
functors. In particular, they are well
defined and continuous. The evaluation
maps are natural, so the two functors are
mutually quasi-inverse contravariant
equivalences. Together with the previously
established equivalence
\[
\mathcal S_R\simeq
\prod_\frm\mathrm{Mod}(\widehat R_\frm),
\]
this proves \textup{(iii)}.

Finally, if $R$ is complete semilocal,
then $\Om$ is finite and
\[
R\cong\widehat R
\cong\prod_\frm\widehat R_\frm.
\]
Consequently, every $R$-module belongs to
$\mathcal S_R$, and its topology $\tau$
is precisely its linearly discrete topology.
The resulting duality is the finite product
of Macdonald's complete local dualities
\cite[9.13]{Ma}, proving \textup{(iv)}.
\end{proof}

\begin{proposition}[Comparison with Anh's duality]
\label{prop:anh-comparison}
Put $A=\widehat R$ with its product topology.
The category of linearly discrete topological
$A$-modules in the sense of
Anh \cite[Definition~4]{Anh} identifies with
$\mathcal S_R$. Under this identification,
the duality of Theorem~\ref{thm:biduality}
is a realization of Anh's Pontryagin-type
duality \cite[Theorem~4.11]{Anh}.
\end{proposition}

\begin{proof}
Write $A_\frm=\widehat R_\frm$ and let
$\frn_\frm$ be its maximal ideal.
The ring $A$ is strictly linearly compact,
being an inverse limit of finite products
of Artinian local quotients. Furthermore,
\[
J(A)=\prod_\frm\frn_\frm,
\qquad
\bigcap_{n\ge1}J(A)^n=0,
\]
where the second equality follows from
$J(A)^n\subseteq\prod_\frm\frn_\frm^n$.
Since every open ideal of $A$ contains
a basic open ideal whose quotient is a
finite product of Artinian local rings,
$A$ is topologically Noetherian in the
sense of
\cite[Definition~1 and Theorem~1.10]{Anh}.

The product topology on $A$ is also its
Leptin topology in the sense of
\cite[\S3]{Anh}. Indeed, every basic open
ideal has a finite-length quotient.
By the descending chain condition, the
zero submodule of such a quotient is a
finite intersection of completely
meet-irreducible submodules. Taking inverse
images expresses the given basic open ideal
as a finite intersection of sheltered open
ideals of $A$. Hence the sheltered open
ideals generate the original topology
of $A$.

The discrete module
$E_\Omega=\bigoplus_\frm E_\frm$ is an
essential extension of its socle and an
injective cogenerator in the category of
discrete topological $A$-modules. Indeed,
this category identifies with the category
of $\Om$-torsion $R$-modules, and injectivity
and the cogenerator property follow from
the corresponding properties over $R$.

By local Matlis duality, the endomorphism
ring of $E_\Omega$ is $A$, and its weak-star
topology coincides with the product topology.
To see this, note that the annihilators
of finite subsets of $E_\Omega$ are open.
Conversely, for each local quotient $A_\frm/\frn_\frm^n$,
its finite-length dual embeds in $E_\frm$ and has annihilator
$\frn_\frm^n$, by faithfulness of local Matlis duality.
A finite generating set of this dual has the same annihilator.
Taking the union of these sets over the finitely many restricted
components realizes each basic open ideal as the annihilator of a
finite subset of $E_\Omega$. Thus Anh's Theorem~2.5 and
the hypotheses at the beginning of the
final part of his Section~4, p.~414, apply.

Let $X$ be a semi-discrete topological
$A$-module and put
$\mathfrak b=\bigoplus_{\frm\in\Om}A_\frm$.
Since $\mathfrak b$ is dense in $A$ and
the orbit map $a\mapsto ax$ is continuous
for every $x\in X$, we have
\[
Ax\subseteq\overline{\mathfrak b x}.
\]
By semi-discreteness, $\mathfrak b x$ is
closed, so $x\in Ax=\mathfrak b x$.
Consequently, every element of $X$ has
finite support, and
\[
X=\bigoplus_\frm e_\frm X.
\]

For modules of this form, as well as for
their quotients, being primary in Anh's
sense \cite[Definition~4, p.~414]{Anh},
meaning that every element is annihilated
by some power of $J(A)$, is equivalent to
being $\Om$-torsion. Indeed, every element
has finite support, and
$e_\frm J(A)^n=\frn_\frm^n$ in the
corresponding factor.

Consequently, if $X$ is linearly discrete
in Anh's sense, a submodule $U$ of $X$
is open precisely when $X/U$ is
$\Om$-torsion. Conversely, by
Lemma~\ref{lem:SR}, every object of
$\mathcal S_R$ is semi-discrete over $A$,
and all its primary quotients are discrete.
The morphisms also agree by
Lemma~\ref{lem:SR}\textup{(ii)}.
This establishes the identification of
the two categories.

It remains to compare the topologies
defining the dual functors.
For a linearly compact $A$-module
$C=\prod_\frm C_\frm$, we claim that
\[
\overline{J(A)^nC}
=
\prod_\frm\frn_\frm^n C_\frm.
\]
Each factor on the right is closed, since
$\frn_\frm^n$ is finitely generated and
$\frn_\frm^n C_\frm$ is therefore a
continuous image of a finite power of
the linearly compact module $C_\frm$.
Moreover,
\[
\bigoplus_\frm\frn_\frm^n C_\frm
\subseteq J(A)^nC
\subseteq\prod_\frm\frn_\frm^n C_\frm.
\]
The first inclusion follows by placing
each local product in its corresponding
coordinate, and the second follows by
projection onto the factors. Since the
direct sum is dense in the product, the
claimed equality follows.

The closure is essential here, since
we do not assume that multiplication
by powers of an infinite product of
ideals commutes with products.
Taking intersections over $n$ yields
\[
\bigcap_{n\ge1}\overline{J(A)^nC}
=
\prod_\frm\bigcap_{n\ge1}
\frn_\frm^n C_\frm.
\]
Thus separation in Anh's sense is
equivalent to componentwise separation
and hence, by
Lemma~\ref{lem:omega-components},
to $\Om$-adic separation.

The annihilator topologies defining the
two dual functors therefore coincide.
Moreover, continuous $R$-linear maps
between these $A$-modules are $A$-linear
by density. The extension of scalars in
Theorem~\ref{thm:Rhat-structure} identifies
$\LR$ with the category of linearly compact
topological $A$-modules.
Anh's Theorem~4.11 now gives the stated
comparison.
\end{proof}

\begin{remark}
For infinite $\Om$, primary modules and $\Om$-torsion
modules need not agree without the finite-support condition:
$A/J(A)$ is primary, but its identity element is not killed
by any open ideal. The semi-discrete hypothesis in the
preceding comparison is therefore significant.
\end{remark}

\begin{example}\label{ex:Z-duality}
Let $R=\mathbb Z$. Then $\Om=\{p\mathbb Z\}$, $\widehat R_{(p)}=\mathbb Z_p$ and $E_{(p)}=\mathbb Z(p^\infty)$, and $\mathbb Z(p^\infty)^\vee=\operatorname{End}(\mathbb Z(p^\infty))=\mathbb Z_p$. By Theorems~\ref{thm:local-decomp} and~\ref{thm:biduality}, a linearly compact $\mathbb Z$-module is a product $\prod_pM(p)$ with $M(p)$ a linearly compact $\mathbb Z_p$-module, and $M^\sharp=\bigoplus_pM(p)^\vee$.
\begin{enumerate}[label=\textup{(}\alph*\textup{)}]
\item $\widehat{\mathbb Z}=\prod_p\mathbb Z_p$ has $M(p)^\vee=\mathbb Z(p^\infty)$, so $\widehat{\mathbb Z}^\sharp=\bigoplus_p\mathbb Z(p^\infty)=\mathbb Q/\mathbb Z$, and conversely $(\mathbb Q/\mathbb Z)^\sharp=\widehat{\mathbb Z}$, where $\mathbb Q/\mathbb Z$ is regarded as an object of $\mathcal S_{\mathbb Z}$ (a $\widehat{\mathbb Z}$-module, its topology being the discrete one). This is the classical Pontryagin pair, seen here as an instance of the global Matlis--Macdonald duality.
\item $R^*=\prod_p\mathbb Z(p^\infty)$ corresponds to $\bigoplus_p\mathbb Z_p$, a proper submodule of $\widehat{\mathbb Z}$, with the topology whose basic open submodules are $\bigoplus_p p^{n_p}\mathbb Z_p$, where the nonnegative integers $n_p$ may vary independently.
\item $\prod_p\mathbb F_p$ corresponds to $\bigoplus_p\mathbb F_p$.
\item $\mathbb Z$ itself is not linearly compact, since it is not complete, and $\mathbb Z\notin\mathcal S_{\mathbb Z}$ (Example~\ref{ex:failure-biduality}).
\end{enumerate}
These examples involve infinitely many maximal ideals at once and cannot be obtained from a single complete local ring.
\end{example}

\begin{example}[Failure of biduality]\label{ex:failure-biduality}
The construction $N\mapsto N^\sharp$ can be applied to any topological module, but outside the classes $\LR$ and $\mathcal S_R$ it need not take values in Hausdorff modules. For $R=N=\mathbb Z$ with the profinite topology the only linearly compact $\Om$-separated submodule of $\mathbb Z$ is $0$ (a subgroup $n\mathbb Z\cong\mathbb Z$ with the profinite topology is not complete), so the topology of $\mathbb Z^\sharp=\mathbb Q/\mathbb Z$ is indiscrete and, extending the continuous-dual construction to non-Hausdorff linearly topologized modules, we obtain $\mathbb Z^{\sharp\sharp}=0$. Thus the evaluation map is not an isomorphism. \end{example}

\begin{remark}\label{rem:not-in-S}
(a) At the level of categories, $\Hom_R(N,\prod_{\frm}E_{\frm})=\prod_{\frm}\Dual_{\frm}(N\otimes_R\widehat R_{\frm})$ is linearly compact and corresponds under Corollary~\ref{cor:duality-general} to the family $(N\otimes_R\widehat R_{\frm})_{\frm}$.

(b) The discrete module $E_\Omega=\bigoplus E_{\frm}$ (direct sum, not product) is the right coefficient module: $\prod E_{\frm}=R^*$ is not $\Om$-torsion when $\Om$ is infinite, hence is not discrete as a topological module.

(c) The distinction between $R$ and $\widehat R$ is essential for $\mathcal S_R$ already for $R=\mathbb Z_{(p)}$ (see the discussion at the beginning of this subsection): $M=E_{(p)}=\mathbb Z(p^\infty)$ is a discrete linearly compact $R$-module with $M^\sharp=\operatorname{End}_R(E_\Omega)=\mathbb Z_p$ carrying the $p$-adic topology. This topology is not linearly discrete over $R$, because $R\subseteq\mathbb Z_p$ is not closed.

(d) We do not treat here Macdonald's characterization \cite[9.12]{Ma} of the modules with $M\cong M^{\sharp\sharp}$, nor locally linearly compact modules, for infinite $\Om$; whether the componentwise approach extends to these settings remains to be investigated.
\end{remark}

\subsection{Tensor products and monoidal structures}\label{sec:tensor}

Throughout this subsection, unless otherwise specified, $R$ is a complete local ring with maximal ideal $\frm$, residue field $k$ and $E=E_R(k)$.

\begin{lemma}\label{lem:ArtTensor}
If $A$ and $B$ are Artinian $R$-modules, then $A\otimes_R B$ has finite length.
\end{lemma}
\begin{proof}
By tensor--Hom adjunction, $\Dual(A\otimes_R B)\cong\Hom_R(A,\Dual(B))$, and $\Dual(B)$ is finitely generated by (M2). Since $A$ is $\frm$-torsion, every homomorphism $A\to\Dual(B)$ takes values in $L:=\Gamma_\frm(\Dual(B))$, which has finite length because it is finitely generated and torsion. Choose an embedding $L\hookrightarrow E^s$ for some finite $s$. Then $\Hom_R(A,L)$ embeds in $\Dual(A)^s$, and hence is finitely generated by (M2) and Noetherianity. It is also annihilated by a power of $\frm$, so it has finite length. Thus $\Dual(A\otimes_R B)$ has finite length. Since $E$ is a cogenerator, the evaluation map $A\otimes_R B\to\Dual\Dual(A\otimes_R B)$ is injective. Its target has finite length, and so does its source.
\end{proof}

For linearly compact modules $M,N$, define the \emph{completed tensor product}
\[
M\hat\otimes N:=\varprojlim_{U,V}(M/U\otimes_R N/V),
\]
where $U,V$ range over the open submodules of $M,N$, respectively, and the tensor products of the quotients carry the discrete topology. By Lemma~\ref{lem:ArtTensor} and Corollary~\ref{cor:open-art}, this is a profinite linearly compact module. The construction is functorial and symmetric.

\begin{lemma}\label{lem:assoc}
For $M,N,P\in\LR$, there are natural topological isomorphisms
\[
\begin{aligned}
(M\hat\otimes N)\hat\otimes P
&\cong\varprojlim_{U,V,W}(M/U\otimes_R N/V\otimes_R P/W)\\
&\cong M\hat\otimes(N\hat\otimes P).
\end{aligned}
\]
In particular, the completed tensor product is associative.
\end{lemma}
\begin{proof}
Set $A_{UV}=M/U\otimes_R N/V$ and $L=\varprojlim_{U,V}A_{UV}$, with projections $p_{UV}$. The transition maps are surjective by right exactness of tensor products. The projections are also surjective: for a prescribed element in one factor, the compatibility conditions together with the prescribed coordinate define closed affine submodules of the linearly compact product of all $A_{UV}$. Every finite collection of these conditions can be satisfied by lifting the prescribed element to a common refining index and projecting to the finitely many relevant factors. Linear compactness therefore gives a compatible lift.

Consequently, $L/\ker p_{UV}\cong A_{UV}$. The kernels form a neighborhood basis at zero, so cofinality gives
\[
L\hat\otimes P\cong\varprojlim_{U,V,W}(A_{UV}\otimes_R P/W).
\]
The other bracketing follows by the same argument, with the roles of the factors reversed. The usual tensor associativity isomorphisms commute with the transition maps, giving the asserted natural topological isomorphisms. The associativity and symmetry isomorphisms satisfy the usual coherence identities, since they are induced by those of the algebraic tensor product.
\end{proof}

\begin{remark}\label{rem:nonunital}
The completed tensor product need not admit a unit. Indeed, every completed tensor product is profinite, so the existence of a unit would imply that every object of $\LR$ is profinite. For $R=k[[x]]$, however, $E=E_R(k)$ is discrete and has infinite length, hence is not profinite.

In this example $E\otimes_R E=0$: given $e,e'\in E$, choose $n$ with $x^ne'=0$ and, by divisibility, write $e=x^ne''$. Then $e\otimes e'=e''\otimes x^ne'=0$. Thus $E\hat\otimes E=0$. Moreover,
\[
\widehat R\hat\otimes E\cong\varprojlim_n E/x^nE=0,
\]
so $\widehat R$ is not a unit either.
\end{remark}

Matlis--Macdonald duality nevertheless provides a different, unital symmetric monoidal structure.

\begin{definition}\label{def:odot}
Let $R$ be complete semilocal.
For $M,N\in\LR$, we define
\[
M\odot N:=\Dual(M^\vee\otimes_R N^\vee).
\]
\end{definition}

\begin{proposition}\label{prop:monoidal}
The following statements hold:
\begin{enumerate}[label=\textup{(}\roman*\textup{)}]
\item For $R$ complete semilocal, the category
$(\LR,\odot,R^*)$ is symmetric monoidal, with
unit object $R^*=E=\Dual(R)$, and the functor
\[
\Dual\colon
(\mathrm{Mod}(R),\otimes_R,R)^{\rm op}
\longrightarrow
(\LR,\odot,R^*)
\]
is a strong symmetric monoidal equivalence.
Moreover, $\odot$ is left exact in each variable.

\item In the general case, the componentwise construction
\[
M\odot N:=
\prod_{\frm\in\Om}
\Dual_\frm\bigl(
M(\frm)^\vee
\otimes_{\widehat R_\frm}
N(\frm)^\vee
\bigr)
\]
endows $\LR$ with a symmetric monoidal structure
with unit object
\[
R^*=\prod_{\frm\in\Om}E_R(R/\frm).
\]
This operation is left exact in each variable
and agrees with that of \textup{(i)} when $R$
is complete semilocal.
\end{enumerate}
\end{proposition}

\begin{proof}
Suppose first that $R$ is complete semilocal.
Transporting the symmetric monoidal structure
of $(\mathrm{Mod}(R),\otimes_R,R)^{\rm op}$
along the equivalence of
Theorem~\ref{thm:duality} yields the symmetric
monoidal structure $(\LR,\odot,R^*)$,
with unit object $\Dual(R)=E$, and makes
$\Dual$ a strong symmetric monoidal equivalence.
The left exactness of $\odot$ in each variable
follows from the exactness of the contravariant
duality functors and the right exactness of
the tensor product.

In the general case, the category
\[
\mathcal A=
\prod_{\frm\in\Om}\mathrm{Mod}(\widehat R_\frm)
\]
has a symmetric monoidal structure given by
the componentwise tensor product, with unit
object $(\widehat R_\frm)_{\frm\in\Om}$.
Transporting this structure from
$\mathcal A^{\rm op}$ to $\LR$ along the
equivalence of Corollary~\ref{cor:duality-general}
gives the asserted symmetric monoidal structure,
with unit object
\[
\prod_{\frm\in\Om}\Dual_\frm(\widehat R_\frm)
=
\prod_{\frm\in\Om}E_R(R/\frm)=R^*.
\]
Left exactness follows componentwise from
\textup{(i)}.

When $R$ is complete semilocal, the finite
product decomposition
$R\cong\prod_{\frm\in\Om}\widehat R_\frm$
identifies the tensor product over $R$ with
the componentwise tensor product over the
rings $\widehat R_\frm$. Hence the two
constructions agree up to a canonical
topological isomorphism.
\end{proof}
\begin{remark}
The products $\odot$ and $\hat\otimes$ differ: for $R=k[[x]]$, we have $E\odot E\cong E$ but $E\hat\otimes E=0$.
\end{remark}

\begin{proposition}[Hom description of the monoidal product]\label{prop:odot-hat}
There is a natural topological isomorphism
\[
M\odot N\cong\prod_{\frm\in\Om}
\Hom_{\widehat R_\frm}(M(\frm)^\vee,N(\frm)),
\]
where each Hom carries the topology of pointwise convergence. In particular, interchanging $M$ and $N$ gives a natural topological isomorphism between the two corresponding products of Hom modules.
\end{proposition}
\begin{proof}
Locally write $A=\widehat R_\frm$, $P=M(\frm)^\vee$ and
$Q=N(\frm)^\vee$. Tensor--Hom adjunction identifies
$\Dual_\frm(P\otimes_A Q)$ with $\Hom_A(P,\Dual_\frm(Q))$.
A basic neighborhood on the latter imposes finitely many conditions
$f(p_j)(q_{jk})=0$. These are exactly annihilation conditions on
finitely many elementary tensors. Conversely every finite set of
tensors consists of finite sums of elementary tensors, so its
annihilator contains such a neighborhood. The two topologies coincide.
The symmetry of $P\otimes_A Q$ induces the asserted topological symmetry by applying $\Dual_\frm$. Taking products gives the assertion. For the local topological properties of these Hom-modules, see Macdonald \cite[8.6 and 8.10]{Ma}.
\end{proof}

\begin{proposition}\label{prop:odot-adjoint}
Let $R$ be complete local and let $M\in\LR$.
The following conditions are equivalent:
\begin{enumerate}[label=\textup{(}\roman*\textup{)}]
\item The functor $-\odot M$ admits a right adjoint.
\item $M^\vee$ is a finitely generated projective
$R$-module.
\item $M\cong E^n$ in $\LR$ for some integer $n\geq0$.
\end{enumerate}

In the general case, the functor $-\odot M$
admits a right adjoint if and only if
\[
M\cong\prod_{\frm\in\Om}E_\frm^{n_\frm}
\]
in $\LR$, where $E_\frm=E_R(R/\frm)$ is endowed
with the discrete topology and each $n_\frm$
is a nonnegative integer. No uniform bound
on the integers $n_\frm$ is required.
\end{proposition}

\begin{proof}
Suppose first that $R$ is complete local.
Under the anti-equivalence of
Theorem~\ref{thm:duality}, the functor
$-\odot M$ corresponds to $-\otimes_R A$,
where $A=M^\vee$. Thus $-\odot M$ admits
a right adjoint if and only if $-\otimes_R A$
admits a left adjoint.

If such a left adjoint exists, the functor
$-\otimes_R A$ preserves limits, in particular
kernels and arbitrary products. Preservation
of kernels implies that $A$ is flat.
To see that $A$ is finitely generated, consider
the family of copies of $R$ indexed by the
underlying set of $A$. The canonical map
\[
\left(\prod_{a\in A}R\right)\otimes_R A
\longrightarrow\prod_{a\in A}A
\]
is surjective. A preimage of the family
$(a)_{a\in A}$ can be written as a finite sum
of elementary tensors. Consequently, every
element of $A$ belongs to the submodule
generated by their finitely many second
factors. Thus $A$ is finitely generated and,
since $R$ is Noetherian, finitely presented.
Being flat and finitely presented, $A$ is
projective.

Conversely, if $A$ is finitely generated
and projective, the functor $-\otimes_R A^*$
is left adjoint to $-\otimes_R A$, where
$A^*=\Hom_R(A,R)$. This establishes the
equivalence of \textup{(i)} and \textup{(ii)}.
In this case, the right adjoint of $-\odot M$
is given by
\[
N\longmapsto\Dual(N^\vee\otimes_R A^*).
\]

Since $R$ is local, every finitely generated
projective $R$-module is free of finite rank.
By Theorem~\ref{thm:duality}, the isomorphism
$A\cong R^n$ is equivalent to the topological
isomorphism $M\cong\Dual(R^n)\cong E^n$.
This proves the equivalence of
\textup{(ii)} and \textup{(iii)}.

In the general case, the anti-equivalence of
Corollary~\ref{cor:duality-general} identifies
$-\odot M$ with the componentwise tensor
functor on the category
\[
\prod_{\frm\in\Om}\mathrm{Mod}(\widehat R_\frm).
\]
Such a functor admits a left adjoint if and
only if each component functor does.
Indeed, componentwise left adjoints assemble
into a left adjoint on the product category.
Conversely, a left adjoint on the product
category induces a left adjoint on each
component by inserting zero objects in all
other components and projecting onto the
chosen component.

Applying the local result to each
$\widehat R_\frm$, we conclude that
$-\odot M$ admits a right adjoint if and
only if
$M(\frm)\cong E_\frm^{n_\frm}$ for every
$\frm\in\Om$, with $n_\frm$ finite.
The decomposition of
Theorem~\ref{thm:local-decomp} gives the
asserted characterization, with no uniform
bound on the integers $n_\frm$.
\end{proof}

\begin{corollary}\label{cor:odot-dualizable}
For $M\in\LR$, the following conditions are equivalent:
\begin{enumerate}[label=\textup{(}\roman*\textup{)}]
\item $M$ is dualizable in the symmetric monoidal
category $(\LR,\odot,R^*)$.
\item The functor $-\odot M$ admits a right adjoint.
\item There is an isomorphism
\[
M\cong\prod_{\frm\in\Om}E_\frm^{n_\frm}
\]
in $\LR$, where each $n_\frm$ is a nonnegative
integer.
\end{enumerate}
Moreover, every dualizable object is self-dual,
up to a noncanonical isomorphism.
\end{corollary}

\begin{proof}
In any symmetric monoidal category, tensoring
with a dualizable object admits a right adjoint.
Thus \textup{(i)} implies \textup{(ii)}, while
the equivalence of \textup{(ii)} and \textup{(iii)}
follows from Proposition~\ref{prop:odot-adjoint}.

Suppose that \textup{(iii)} holds. Under the
symmetric monoidal equivalence of Proposition~\ref{prop:monoidal}\textup{(ii)}, the object
$M$ corresponds to the family
$(\widehat R_\frm^{n_\frm})_{\frm\in\Om}$.
Each $\widehat R_\frm^{n_\frm}$ is a finite free
module and hence dualizable, with dual
\[
\Hom_{\widehat R_\frm}
(\widehat R_\frm^{n_\frm},\widehat R_\frm)
\cong\widehat R_\frm^{n_\frm}.
\]
Since dualizability in the product category
is determined componentwise and is preserved
under symmetric monoidal equivalences and
passage to opposite categories, $M$ is
dualizable. The above isomorphisms also show
that $M$ is isomorphic to its monoidal dual.
\end{proof}

\begin{corollary}\label{cor:odot-not-closed}
The symmetric monoidal category $(\LR,\odot,R^*)$
is not closed.
\end{corollary}

\begin{proof}
Choose $\frm\in\Om$ and consider the linearly
compact module $M=E_\frm^{\mathbb N}$ endowed
with the product topology. Its only nonzero
dual component is
\[
M(\frm)^\vee\cong
\widehat R_\frm^{(\mathbb N)},
\]
which is not finitely generated over
$\widehat R_\frm$. By
Proposition~\ref{prop:odot-adjoint},
the functor $-\odot M$ does not admit
a right adjoint. Hence $(\LR,\odot,R^*)$
is not closed.
\end{proof}

\subsection{Derived categories and local homology}\label{sec:derived}

\begin{proposition}\label{prop:derived-support}
Put $A=\widehat R$. The inclusion of the category $\mathcal S_R$ of locally finitely supported $A$-modules into $\mathrm{Mod}(A)$ induces a fully faithful triangulated functor
\[
D(\mathcal S_R)\longrightarrow D(A).
\]
Its essential image consists precisely of complexes whose cohomology modules are locally finitely supported.
\end{proposition}
\begin{proof}
The inclusion $I$ has right adjoint $G(Y)=\bigoplus_{\frm\in\Om}e_\frm Y$: every map from a locally finitely supported module has image in this submodule. Both functors are exact, since multiplication by a central idempotent is exact and direct sums of modules are exact. The unit $\mathrm{Id}\to GI$ is an isomorphism. Applying the functors degreewise preserves quasi-isomorphisms, so their unit and counit descend to the derived categories and give an adjunction there. The unit remains invertible, proving full faithfulness. By exactness, the counit $IG(Y)\to Y$ induces the inclusion $\bigoplus_\frm e_\frm H^j(Y)\to H^j(Y)$ in every degree $j$. It is a quasi-isomorphism precisely under the asserted support condition, which characterizes the essential image.
\end{proof}

\begin{theorem}\label{thm:derived}
The following statements hold:
\begin{enumerate}[label=\textup{(}\roman*\textup{)}]
\item If $R$ is complete semilocal, then $\Dual$
induces equivalences
\[
D(\LR)\simeq D(R)^{\rm op}
\qquad\text{and}\qquad
D^\ast(\LR)\simeq D^{\ast'}(R)^{\rm op},
\]
where $(\ast,\ast')=(b,b),(+,-),(-,+)$.

\item In the general case, there is an equivalence
\[
D(\LR)\simeq
\Bigl(\prod_{\frm\in\Om}
D(\widehat R_\frm)\Bigr)^{\rm op}.
\]

\item The equivalence in \textup{(ii)} identifies
$D^b(\LR)$ with the opposite of the full
subcategory of $\prod_{\frm\in\Om}
D(\widehat R_\frm)$ consisting of families
whose cohomology is concentrated in a common
finite interval. For $D^+(\LR)$ and $D^-(\LR)$,
a common upper and lower cohomological bound,
respectively, is required on the corresponding
families.

\item $D(\LR)^{\rm op}$ is equivalent to the
full subcategory of $D(\widehat R)$ consisting
of complexes with locally finitely supported
cohomology.

\item If $R$ is complete semilocal, then there
are natural isomorphisms
\[
\mathrm{Ext}^n_{\LR}(M,N)
\cong
\mathrm{Ext}^n_R(N^\vee,M^\vee)
\]
for all $M,N\in\LR$ and $n\geq0$.
In the general case,
\[
\operatorname{gldim}\LR
=
\sup_{\frm\in\Om}
\operatorname{gldim}\widehat R_\frm
=
\operatorname{gldim}R,
\]
where global dimension is defined in terms
of the vanishing of Yoneda Ext groups.
\end{enumerate}
\end{theorem}

\begin{proof}
Suppose first that $R$ is complete semilocal.
By Theorem~\ref{thm:duality}, we have an
equivalence of abelian categories
\[
\LR\simeq\mathrm{Mod}(R)^{\rm op}.
\]
The exact contravariant duality functors induce
an anti-equivalence between the corresponding
categories of complexes by reversing degrees.
Since they preserve quasi-isomorphisms,
localization yields the asserted derived
equivalences, interchanging bounded above
and bounded below complexes.

In the general case, put
$\mathcal A_\frm=\mathrm{Mod}(\widehat R_\frm)$.
Complexes, homotopies and acyclicity in the
product category $\prod_\frm\mathcal A_\frm$
are determined componentwise. Moreover, a
complex in this category is $K$-injective if
and only if each of its components is
$K$-injective. Indeed, morphisms in the
homotopy category are computed componentwise,
and an acyclic complex in a single component
may be extended by zero to the other components.

Choosing termwise injective $K$-injective
resolutions in each component therefore yields
a $K$-injective resolution in the product
category. Computing derived morphisms using
these resolutions shows that the canonical
functor
\[
D\Bigl(\prod_\frm\mathcal A_\frm\Bigr)
\longrightarrow
\prod_\frm D(\mathcal A_\frm)
\]
is fully faithful. It is also essentially
surjective, since every family of objects in
the derived categories admits a family of
representative complexes. Hence this functor
is an equivalence.

Combining this equivalence with the exact
anti-equivalence of
Corollary~\ref{cor:duality-general}
and reversing degrees, we obtain
\[
D(\LR)\simeq
\Bigl(\prod_{\frm\in\Om}
D(\widehat R_\frm)\Bigr)^{\rm op}.
\]

Under this equivalence, cohomology is computed
componentwise, with degrees reversed. Thus
boundedness corresponds to the existence of
a common finite cohomological interval, while
boundedness above or below corresponds to the
existence of a common bound in the opposite
direction. Conversely, standard truncations
provide representative complexes satisfying
the same bounds in every component.
This establishes \textup{(iii)}.

By Proposition~\ref{prop:derived-support},
the product of the derived categories
$D(\widehat R_\frm)$ is equivalent to the
full subcategory of $D(\widehat R)$ consisting
of complexes with locally finitely supported
cohomology. Together with \textup{(ii)},
this proves \textup{(iv)}.

The natural Ext isomorphisms follow from
the exact anti-equivalence of
Theorem~\ref{thm:duality}. More generally,
the exact anti-equivalence of
Corollary~\ref{cor:duality-general}
gives natural isomorphisms
\[
\mathrm{Ext}^n_{\LR}(M,N)
\cong
\prod_{\frm\in\Om}
\mathrm{Ext}^n_{\widehat R_\frm}
\bigl(N(\frm)^\vee,M(\frm)^\vee\bigr),
\]
since Ext groups in a product of module
categories are computed componentwise using
projective resolutions. Consequently,
\[
\operatorname{gldim}\LR
=
\sup_{\frm\in\Om}
\operatorname{gldim}\widehat R_\frm.
\]

A Noetherian local ring and its completion
have the same Krull dimension and are regular
simultaneously. By the Auslander--Buchsbaum--Serre
theorem, their global dimensions therefore
coincide, including the case of infinite
global dimension. The local-global formula
for the global dimension of a commutative
Noetherian ring now yields
\[
\sup_{\frm\in\Om}
\operatorname{gldim}\widehat R_\frm
=
\sup_{\frm\in\Om}
\operatorname{gldim}R_\frm
=
\operatorname{gldim}R.
\]
\end{proof}

\begin{lemma}[Ordinary completion]\label{lem:completion-functor}
Put $A_\frm=\widehat R_\frm$ and
$\frn_\frm=\frm A_\frm$.
For $M\in\LR$, there is a natural topological
isomorphism
\[
\lambda_\Om(M):=\varprojlim_{I\in\Ical}M/IM
\cong
\prod_{\frm\in\Om}
D_\frm\bigl(\Gamma_{\frn_\frm}(M(\frm)^\vee)\bigr),
\]
where each quotient $M/IM$ carries the quotient
topology and the inverse limit is taken in $\LR$.
The functor $\lambda_\Om$ is right exact and left adjoint
to the inclusion of profinite modules in $\LR$.
\end{lemma}

\begin{proof}
Each $IM$ is closed, being the image of a finite
power of $M$ under a continuous homomorphism.
For $I=\prod_{\frm\in S}\frm^{n_\frm}$, with $S$
finite, finite generation and the componentwise
action give a topological isomorphism
\[
M/IM\cong
\prod_{\frm\in S}
M(\frm)/\frn_\frm^{n_\frm}M(\frm).
\]
Taking inverse limits gives the product of local
completions.
Writing $N=M(\frm)^\vee$, exact duality and
Lemma~\ref{lem:omega-components} identify the
local quotients with
$D_\frm(0:_N\frn_\frm^{n_\frm})$.
Duality sends their directed union to the inverse
limit, giving the asserted natural isomorphism.
The torsion functor is left exact and right
adjoint to the inclusion of torsion modules.
Transport along the exact anti-equivalence and
Corollary~\ref{cor:profinite-global} gives right exactness and the
claimed adjunction.
\end{proof}

\begin{proposition}[Derived $\Om$-adic completion]\label{prop:omega-derived}
Put $A_\frm=\widehat R_\frm$ and $\frn_\frm=\frm A_\frm$.
For $M\in D(\LR)$, define
\[
\Lambda_\Om M=\prod_{\frm\in\Om}
\Dual_\frm(R\Gamma_{\frn_\frm}(M(\frm)^\vee)).
\]
Then $\Lambda_\Om$ is left adjoint to the inclusion of
$D_{\rm pf}(\LR)$, the full subcategory of complexes with
profinite cohomology. In particular it is idempotent.
For $M\in\LR$ and $i\ge0$ there are natural isomorphisms in $\LR$
\[
\begin{aligned}
H_i^\Om(M)&:=H^{-i}(\Lambda_\Om M)\\
&\cong\varprojlim_{I\in\Ical}\operatorname{Tor}_i^R(R/I,M).
\end{aligned}
\]
Moreover, $\Lambda_\Om$ is the total left derived functor in
$\LR$ of $\lambda_\Om$; that is, $\Lambda_\Om\cong L\lambda_\Om$.
\end{proposition}
\begin{proof}
Under Theorem~\ref{thm:derived} and Corollary~\ref{cor:profinite-global},
$D_{\rm pf}(\LR)$ corresponds to the opposite of the product of
the categories $D_{\rm tors}(A_\frm)$ of complexes with torsion
cohomology. The componentwise derived torsion functor is right
adjoint to their inclusion. Transporting this adjunction proves
the assertion, including idempotence.

For a finitely generated $R$-module $F$, a resolution by finite
free modules defines the categorical topology on
$\operatorname{Tor}_i^R(F,M)$. The topology is independent, up to canonical topological isomorphism, of the chosen resolution, since comparison maps and chain homotopies induce continuous maps between the corresponding complexes in $\LR$. In particular $IM$ is closed,
being the image of a finite power of $M$. For
$I=\prod_{\frm\in S}\frm^{n_\frm}$, with $S$ finite, the Chinese
remainder theorem and flatness of $A_\frm$ over $R$ give
\[
\operatorname{Tor}_i^R(R/I,M)\cong
\prod_{\frm\in S}\operatorname{Tor}_i^{A_\frm}
(A_\frm/\frn_\frm^{n_\frm},M(\frm)).
\]
Indeed, tensoring a finite-rank free resolution in each degree
commutes with products, and products of modules are exact.
For distinct maximal ideals $\frm,\mathfrak q$, choose
$s\in\frm\setminus\mathfrak q$. Some power of $s$ annihilates
$R/\frm^n$, whereas $s$ acts invertibly on $M(\mathfrak q)$.
The two induced scalar actions on Tor agree, so
$\operatorname{Tor}_i^R(R/\frm^n,M(\mathfrak q))=0$.
Flat base change identifies the remaining diagonal terms.
The identifications respect categorical kernels and cokernels
and are natural in $R/I$. The transition maps for finite supports are coordinate projections,
combined with the local maps induced by quotienting powers.
A compatible family over all finite supports and exponents is thus
uniquely determined by its compatible families on singleton supports;
conversely these assemble into a compatible family on every finite
support. This identification and its inverse are continuous by the
universal property of the limit topology. Hence the inverse limit
is the product of the local inverse limits. Locally,
finite free resolutions and exact Matlis duality identify
these limits with
$\Dual_\frm(H^i_{\frn_\frm}(M(\frm)^\vee))$, since local
cohomology is the direct limit of the corresponding Ext groups.
This proves the homology formula.

Write $\Dual$ for the componentwise inverse duality and choose a componentwise K-injective resolution $M^\vee\to I$ with injective terms. By Theorem~\ref{thm:derived}, $P=\Dual(I)\to M$ (with degrees reversed) is a K-projective resolution with projective terms in $\LR$. Lemma~\ref{lem:completion-functor} gives $\lambda_\Om(P)\cong\Dual(\Gamma(I))$ degreewise, where $\Gamma$ denotes componentwise local torsion. The latter complex represents $\Lambda_\Om M$, proving the derived functor assertion for unbounded complexes.
\end{proof}

\begin{example}
For $R=\mathbb Z$, write $E_p=\mathbb Z(p^\infty)$.
Since $R\Gamma_{p\mathbb Z_p}(\mathbb Z_p)\cong E_p[-1]$,
we obtain $\Lambda_\Om(R^*)\cong\widehat{\mathbb Z}[1]$.
Thus $H_1^\Om(R^*)\cong\prod_p\mathbb Z_p$, and all other
local homology modules vanish. On the other hand,
$\Lambda_\Om(\widehat{\mathbb Z})\cong\widehat{\mathbb Z}$.
\end{example}

\begin{example}[Unbounded derived completion]\label{ex:unbounded-completion}
The integers $d_\frm=\dim A_\frm$ have supremum $\dim R$, since completion preserves local dimension. As $R^*(\frm)^\vee\cong A_\frm$, we have
\[
H_i^\Om(R^*)\cong\prod_\frm
\Dual_\frm(H^i_{\frn_\frm}(A_\frm)).
\]
Grothendieck's non-vanishing theorem (see \cite{BS}) gives
$H^{d_\frm}_{\frn_\frm}(A_\frm)\ne0$. Faithfulness of duality
implies $H_{d_\frm}^\Om(R^*)\ne0$. Grothendieck's vanishing theorem gives the reverse bound, and hence
\[
\dim R=\sup\{i\geq0:H_i^\Om(R^*)\ne0\}.
\]
In particular, if $R$ has infinite Krull dimension, then
$\Lambda_\Om(R^*)\notin D^+(\LR)$, although $R^*\in\LR$.
\end{example}

\begin{proposition}[Completion with respect to an ideal]\label{prop:ideal-completion}
For an ideal $\fra\subseteq R$, the functor
$M\mapsto\varprojlim_n M/\fra^nM$ on $\LR$ has total left
 derived functor
\[
\Lambda_\fra M=\prod_\frm\Dual_\frm
(R\Gamma_{\fra A_\frm}(M(\frm)^\vee)).
\]
It is a reflector onto the complexes whose component duals
have $\fra A_\frm$-torsion cohomology. For $M\in\LR$,
$H^{-i}(\Lambda_\fra M)\cong\varprojlim_n
\operatorname{Tor}_i^R(R/\fra^n,M)$ for $i\ge0$.
\end{proposition}
\begin{proof}
Choose generators $b_1,\ldots,b_t$ of $\fra^n$. The image of the map $M^t\to M$, $(x_j)\mapsto\sum_j b_jx_j$, is $\fra^nM$. Under the componentwise decomposition this map is the product of the corresponding local maps, so its image is $\prod_\frm\fra^nM(\frm)$.
The local quotient is dual to $(0:_{M(\frm)^\vee}\fra^n A_\frm)$,
by the finite-generator argument of Lemma~\ref{lem:omega-components}.
Taking limits identifies ordinary completion naturally with
transported torsion. The K-injective argument of
Proposition~\ref{prop:omega-derived} gives its total derived
functor and the derived torsion adjunction gives the reflector.
Finite free resolutions of $R/\fra^n$, flat base change to
$A_\frm$, and exact duality identify the Tor modules with the
products of the duals of the local Ext modules. Taking limits
and using the direct-limit formula for local cohomology proves
the last assertion. No uniform bound on local dimensions is needed.
\end{proof}

The forgetful functor
$\LR\to\mathrm{Mod}(R)$ is exact, since exact
sequences in $\LR$ are exact on underlying
modules. We use the same notation for the
induced functor on derived categories.

For an arbitrary $R$-module $N$, put
\[
\Gamma_\Om(N)=
\{x\in N: Ix=0\text{ for some }I\in\Ical\}
\]
and
\[
\lambda^{\mathrm{alg}}_\Om(N)=
\varprojlim_{I\in\Ical}N/IN.
\]
Thus $\Gamma_\Om$ is the $\Om$-torsion functor,
whereas $\lambda^{\mathrm{alg}}_\Om$ is the ordinary
$\Om$-adic completion functor on
$\mathrm{Mod}(R)$.

By the decomposition of $\Om$-torsion modules,
there is a natural isomorphism
\[
\Gamma_\Om(N)\cong
\bigoplus_{\frm\in\Om}\Gamma_\frm(N).
\]
Since direct sums of modules are exact,
applying this identity to a $K$-injective
resolution gives a natural isomorphism
\[
R\Gamma_\Om(X)\cong
\bigoplus_{\frm\in\Om}R\Gamma_\frm(X)
\]
for every $X\in D(R)$.

In particular, putting $T_\Om=R\Gamma_\Om(R)$,
we obtain
\[
T_\Om\cong
\bigoplus_{\frm\in\Om}R\Gamma_\frm(R).
\]

\begin{proposition}[Global comparison with
derived completion]\label{prop:global-comparison}
For every $M\in D(\LR)$, the underlying
complex of $\Lambda_\Om M$ is naturally
isomorphic to
\[
\mathrm{RHom}_R(R\Gamma_\Om(R),M)
\]
in $D(R)$.
\end{proposition}

\begin{proof}
Put $A_\frm=\widehat R_\frm$ and
$\frn_\frm=\frm A_\frm$.
By the componentwise decomposition of
linearly compact modules, we have
\[
M\cong\prod_{\mathfrak q\in\Om}M(\mathfrak q).
\]
Since derived Hom sends coproducts in the
first variable and products in the second
variable to products, we obtain
\[
\begin{aligned}
&\mathrm{RHom}_R(T_\Om,M)\\
&\quad\cong
\prod_{\frm,\mathfrak q\in\Om}
\mathrm{RHom}_R
\bigl(R\Gamma_\frm(R),M(\mathfrak q)\bigr).
\end{aligned}
\]
Here the products may be computed degreewise,
since products of $R$-modules are exact.

Suppose that $\frm\ne\mathfrak q$ and choose
$s\in\frm\setminus\mathfrak q$.
Since $s$ is invertible in $A_{\mathfrak q}$,
the complex $M(\mathfrak q)$ is naturally
a complex of $R_s$-modules.
On the other hand, the cohomology modules
of $R\Gamma_\frm(R)$ are $\frm$-torsion.
Consequently,
\[
R_s\otimes_R^L R\Gamma_\frm(R)\cong 0.
\]
Derived extension--restriction of scalars
adjunction gives
\[
\mathrm{RHom}_R
\bigl(R\Gamma_\frm(R),M(\mathfrak q)\bigr)
\cong 0.
\]
It follows that
\[
\begin{aligned}
&\mathrm{RHom}_R(T_\Om,M)\\
&\quad\cong
\prod_{\frm\in\Om}
\mathrm{RHom}_R
\bigl(R\Gamma_\frm(R),M(\frm)\bigr).
\end{aligned}
\]

Since $A_\frm$ is flat over $R$, flat base
change for local cohomology yields
\[
A_\frm\otimes_R^L R\Gamma_\frm(R)
\cong R\Gamma_{\frn_\frm}(A_\frm).
\]
Hence derived adjunction gives
\[
\begin{aligned}
&\mathrm{RHom}_R
\bigl(R\Gamma_\frm(R),M(\frm)\bigr)\\
&\quad\cong
\mathrm{RHom}_{A_\frm}
\bigl(R\Gamma_{\frn_\frm}(A_\frm),
M(\frm)\bigr).
\end{aligned}
\]

Write $X_\frm=M(\frm)^\vee$ and
$E_\frm=E_R(R/\frm)$.
By local Matlis duality,
\[
M(\frm)\cong
\mathrm{RHom}_{A_\frm}(X_\frm,E_\frm).
\]
Using the natural isomorphism
\[
R\Gamma_{\frn_\frm}(X_\frm)
\cong
R\Gamma_{\frn_\frm}(A_\frm)
\otimes_{A_\frm}^L X_\frm
\]
for Noetherian rings \cite{GM},
together with derived tensor--Hom adjunction,
we obtain
\[
\begin{aligned}
&D_\frm(R\Gamma_{\frn_\frm}(X_\frm))\\
&\quad\cong
\mathrm{RHom}_{A_\frm}
\bigl(
R\Gamma_{\frn_\frm}(A_\frm)
\otimes_{A_\frm}^L X_\frm,E_\frm
\bigr)\\
&\quad\cong
\mathrm{RHom}_{A_\frm}
\bigl(
R\Gamma_{\frn_\frm}(A_\frm),
\mathrm{RHom}_{A_\frm}(X_\frm,E_\frm)
\bigr)\\
&\quad\cong
\mathrm{RHom}_{A_\frm}
\bigl(
R\Gamma_{\frn_\frm}(A_\frm),M(\frm)
\bigr).
\end{aligned}
\]
Taking the product over $\frm\in\Om$ gives
\[
\begin{aligned}
\mathrm{RHom}_R(T_\Om,M)
&\cong
\prod_{\frm\in\Om}
D_\frm(R\Gamma_{\frn_\frm}(M(\frm)^\vee))\\
&=\Lambda_\Om M,
\end{aligned}
\]
as desired. All the identifications are
natural in $M$.
\end{proof}

The preceding proposition identifies the
topological construction of
Proposition~\ref{prop:omega-derived} with
a derived functor defined intrinsically
over the original ring $R$.
In fact, this functor is the total left
derived functor of ordinary $\Om$-adic
completion on $\mathrm{Mod}(R)$.

\begin{corollary}[Algebraic derived completion]
\label{cor:algebraic-derived-completion}
For every $X\in D(R)$, there are natural
isomorphisms
\[
\begin{aligned}
L\lambda^{\mathrm{alg}}_\Om(X)
&\cong
\prod_{\frm\in\Om}L\lambda^{\mathrm{alg}}_\frm(X)\\
&\cong
\mathrm{RHom}_R(R\Gamma_\Om(R),X),
\end{aligned}
\]
where $L\lambda^{\mathrm{alg}}_\frm$ denotes the total
left derived functor of ordinary
$\frm$-adic completion.

In particular, for every $M\in D(\LR)$,
the underlying complex of $\Lambda_\Om M$
is naturally isomorphic to
$L\lambda^{\mathrm{alg}}_\Om(M)$ in $D(R)$.
\end{corollary}

\begin{proof}
By the Chinese remainder theorem,
ordinary $\Om$-adic completion admits
a natural decomposition
\[
\begin{aligned}
\lambda^{\mathrm{alg}}_\Om(N)
&=\varprojlim_{I\in\Ical}N/IN\\
&\cong
\prod_{\frm\in\Om}
\varprojlim_{n\ge1}N/\frm^nN\\
&=\prod_{\frm\in\Om}\lambda^{\mathrm{alg}}_\frm(N)
\end{aligned}
\]
for every $R$-module $N$.

Let $P\to X$ be a $K$-projective resolution
with projective terms.
Applying the preceding decomposition
degreewise gives
\[
\lambda^{\mathrm{alg}}_\Om(P)\cong
\prod_{\frm\in\Om}\lambda^{\mathrm{alg}}_\frm(P).
\]
Since products of modules are exact,
we obtain
\[
L\lambda^{\mathrm{alg}}_\Om(X)\cong
\prod_{\frm\in\Om}L\lambda^{\mathrm{alg}}_\frm(X).
\]

For each $\frm\in\Om$, the derived completion
theorem \cite{GM,PSY} gives
\[
L\lambda^{\mathrm{alg}}_\frm(X)\cong
\mathrm{RHom}_R(R\Gamma_\frm(R),X).
\]
Consequently,
\[
\begin{aligned}
L\lambda^{\mathrm{alg}}_\Om(X)
&\cong
\prod_{\frm\in\Om}
\mathrm{RHom}_R(R\Gamma_\frm(R),X)\\
&\cong
\mathrm{RHom}_R
\left(
\bigoplus_{\frm\in\Om}R\Gamma_\frm(R),X
\right)\\
&\cong
\mathrm{RHom}_R(R\Gamma_\Om(R),X).
\end{aligned}
\]
The last assertion follows from
Proposition~\ref{prop:global-comparison}.
\end{proof}

\begin{remark}
The preceding comparison holds for unbounded
complexes and requires neither semilocality
nor a uniform bound on the dimensions of
the local rings $R_\frm$.

Although ordinary $\Om$-adic completion in
$\LR$ and ordinary $\Om$-adic completion in
$\mathrm{Mod}(R)$ agree on underlying modules,
their topological realizations need not
coincide. In $\LR$, the inverse limit is
formed using the quotient topologies on
$M/IM$, whereas the Hausdorff completion
of Subsection~\ref{sec:omega} is formed
using discrete quotients.

The comparison established above is therefore
an isomorphism in $D(R)$ after forgetting
the topologies.
\end{remark}

An algebraic antecedent is the natural
isomorphism
\[
\operatorname{Tor}_i^R(F,D(N))
\cong
D(\operatorname{Ext}_R^i(F,N))
\]
for finitely generated $F$, established
in Ooishi \cite[Corollary~1.5]{Oo},
where $D$ denotes algebraic Matlis duality.
Taking $F=R/I$, with $I\in\Ical$, and passing
to inverse limits gives the corresponding
inverse-limit identity.

The relationship between local homology
and local cohomology through Matlis and
Macdonald duality was established by Cuong
and Nam
\cite[Proposition~3.5 and Theorem~6.4]{CN}.
The semilocal homology identities are also
treated in Nascimento Filho
\cite[Proposition~3.3 and Corollary~3.4]{NF}.
Our global construction identifies these
inverse limits topologically and places
them in a derived categorical framework.

\begin{corollary}[Comparison with
Greenlees--May completion]
\label{prop:localhomology}
Suppose that $R$ is semilocal with Jacobson
radical $J$.
For every $M\in D(\LR)$, the underlying
complex of $\Lambda_\Om M$ is naturally
isomorphic to
\[
L\lambda^{\mathrm{alg}}_J(M)
\cong
\mathrm{RHom}_R(R\Gamma_J(R),M)
\]
in $D(R)$.
\end{corollary}

\begin{proof}
Since $R$ is semilocal, the family
$\{J^n\}_{n\ge1}$ is cofinal in $\Ical$
by Lemma~\ref{lem:I}\textup{(iii)}.
Consequently,
\[
\Gamma_\Om=\Gamma_J
\qquad\text{and}\qquad
\lambda^{\mathrm{alg}}_\Om=\lambda^{\mathrm{alg}}_J.
\]
The assertion follows from
Corollary~\ref{cor:algebraic-derived-completion}.
\end{proof}

In particular, if $R$ is complete semilocal,
the finite product decomposition and the
duality of Theorem~\ref{thm:duality} give
\[
\Lambda_\Om M\cong
\Dual(R\Gamma_J(M^\vee))
\]
in $D(\LR)$.
For $M\in\LR$ and $i\ge0$, we recover the
local homology identities
\[
\begin{aligned}
H_i^\Om(M)
&\cong
\Dual(H_J^i(M^\vee))\\
&\cong
\varprojlim_{n\ge1}
\operatorname{Tor}_i^R(R/J^n,M).
\end{aligned}
\]

\begin{example}
Let $R=k[[x]]$, with maximal ideal $\frm=(x)$,
and put $E=E_R(R/\frm)$.
Since $R$ is complete, we have $\widehat R=R$.
For $M=R$, we have $M^\vee\cong E$, which is
$\frm$-torsion, and hence
\[
\Lambda_\Om(R)\cong R.
\]
For $M=E=R^*$, we have $M^\vee\cong R$ and
$R\Gamma_\frm(R)\cong E[-1]$, so
\[
\Lambda_\Om(E)\cong\Dual(E)[1]\cong R[1].
\]
Thus $H_1^\Om(E)\cong R$, and all other
local homology modules vanish.

Notice that the ordinary $\Om$-adic
completion of $E$ is zero, since
$\frm^nE=E$ for every $n\ge1$.
Thus ordinary completion and derived
completion differ in this case.

More generally, if $R$ is a complete
Gorenstein local ring of dimension $d$,
with maximal ideal $\frm$ and
$E=E_R(R/\frm)$, then
\[
R\Gamma_\frm(R)\cong E[-d].
\]
Consequently,
\[
\Lambda_\Om(E)\cong R[d],
\]
and hence
\[
H_i^\Om(E)\cong
\begin{cases}
R, & i=d,\\
0, & i\ne d.
\end{cases}
\]
\end{example}

\subsection{Global MGM equivalence}\label{sec:mgm}

The preceding comparison relates our topological construction to the
MGM (Matlis--Greenlees--May) equivalence. Since $\Om$ is specialization
closed, this equivalence is an instance of localization and
colocalization with supports \cite{NY}. We give a direct proof that
exhibits its componentwise structure.

Put $T_\frm=R\Gamma_\frm(R)$ and retain the notation
$T_\Om=\bigoplus_{\frm\in\Om}T_\frm$. For $S=\Om$ or $S=\frm$, write
\[
G_S(X)=T_S\otimes_R^L X,\qquad
C_S(X)=\mathrm{RHom}_R(T_S,X).
\]
The tensor formula for local cohomology and
Corollary~\ref{cor:algebraic-derived-completion} yield
\[
G_\Om(X)\cong R\Gamma_\Om(X)\cong\bigoplus_{\frm\in\Om}G_\frm(X),
\qquad C_\Om(X)\cong L\lambda^{\mathrm{alg}}_\Om(X)\cong\prod_{\frm\in\Om}C_\frm(X).
\]
The augmentation $T_S\to R$ induces maps
$\varepsilon_X:G_S X\to X$ and $\eta_X:X\to C_S X$.
Denote by $D_{S\text{-tors}}(R)$ and $D_{S\text{-comp}}(R)$ the full
subcategories on which the respective maps are isomorphisms.

\begin{lemma}\label{lem:derived-orthogonality}
For maximal ideals $\frm,\mathfrak q$, we have
\[
T_\frm\otimes_R^L T_{\mathfrak q}\cong
\begin{cases}T_\frm,&\frm=\mathfrak q,\\0,&\frm\ne\mathfrak q.\end{cases}
\]
Both augmentation maps $T_\Om\otimes_R^L T_\Om\to T_\Om$
are isomorphisms.
\end{lemma}
\begin{proof}
The tensor formula identifies the first tensor product with
$R\Gamma_{\frm+\mathfrak q}(R)$, which vanishes for distinct maximal
ideals. On the diagonal both augmentation maps are isomorphisms by
idempotence of local derived torsion. Distributing the tensor product
over direct sums proves the last assertion.
\end{proof}

\begin{theorem}[Global MGM equivalence]\label{thm:global-mgm}
The following assertions hold.
\begin{enumerate}[label=\textup{(\roman*)}]
\item The functors $G_\Om$ and $C_\Om$ are respectively a coreflector
onto $D_{\Om\text{-tors}}(R)$ and a reflector onto
$D_{\Om\text{-comp}}(R)$, and $G_\Om\dashv C_\Om$.
\item The canonical maps $C_\Om G_\Om\to C_\Om$ and
$G_\Om\to G_\Om C_\Om$ are isomorphisms.
\item The restrictions of $G_\Om$ and $C_\Om$ induce mutually
quasi-inverse equivalences between these two subcategories.
\item There are equivalences of triangulated categories
\[
D_{\Om\text{-tors}}(R)\simeq\prod_{\frm\in\Om}D_{\frm\text{-tors}}(R),
\qquad
D_{\Om\text{-comp}}(R)\simeq\prod_{\frm\in\Om}D_{\frm\text{-comp}}(R).
\]
The inverse functors are respectively direct sum and product, and the
MGM equivalence corresponds to the product of the local MGM equivalences.
\end{enumerate}
\end{theorem}
\begin{proof}
\textup{(i)} Lemma~\ref{lem:derived-orthogonality} implies that
$G_\Om\varepsilon$ and $\varepsilon G_\Om$ are isomorphisms.
Derived tensor--Hom adjunction gives the analogous assertion for
$C_\Om\eta$ and $\eta C_\Om$. These idempotent augmented and coaugmented
functors are therefore a coreflector and a reflector, respectively.
The adjunction between them as endofunctors is tensor--Hom adjunction.

\textup{(ii)} For $X,Z\in D(R)$, the coreflection gives
\[
\Hom(G_\Om Z,G_\Om X)\cong\Hom(G_\Om Z,X),
\]
where Hom is taken in $D(R)$. Adjunction and Yoneda show that
$C_\Om\varepsilon_X$ is an isomorphism. For $Z$ in the torsion
subcategory, the map induced by $\eta_X$ on
$\Hom(Z,X)\to\Hom(Z,C_\Om X)$ is an isomorphism: under tensor--Hom
adjunction it is precomposition with the isomorphism
$\varepsilon_Z:G_\Om Z\to Z$. Applying the coreflection and Yoneda
within the torsion subcategory proves that $G_\Om\eta_X$ is an
isomorphism.

\textup{(iii)} This follows from \textup{(i)} and \textup{(ii)}.

\textup{(iv)} A torsion complex $X$ decomposes canonically as
$\bigoplus_\frm G_\frm X$. Conversely, for local torsion complexes
$Y_\frm$, the tensor formula and orthogonality give
$G_\mathfrak q(\bigoplus_\frm Y_\frm)\cong Y_\mathfrak q$ via the
canonical maps. In particular the sum is globally torsion. These
natural identifications exhibit the sum and component functors as
mutually quasi-inverse, proving full faithfulness as well.
Explicitly, for $Z=\bigoplus_{\mathfrak q\ne\frm}Y_\mathfrak q$,
$G_\frm Z=0$, so coreflection gives
$\Hom_{D(R)}(X_\frm,Z)=0$ for local torsion $X_\frm$.
Consequently morphisms between the sums are products of the
corresponding local morphism groups.

For local complete complexes $Y_\frm$, tensor--Hom adjunction gives
$C_\mathfrak q C_\frm\cong0$ off the diagonal and $C_\frm$ on the
diagonal. Since $C_\mathfrak q$ preserves products, the canonical maps
identify $C_\mathfrak q(\prod_\frm Y_\frm)$ with $Y_\mathfrak q$.
The product is globally complete, and every globally complete $Y$
is canonically $\prod_\frm C_\frm Y$. For clarity, full faithfulness also follows directly from the global and local MGM equivalences. For globally complete $Y,Y'$, with Hom taken in $D(R)$, we have natural isomorphisms
\[
\begin{aligned}
\Hom(Y,Y')&\cong\Hom(G_\Om Y,G_\Om Y')\\
&\cong\prod_\frm\Hom(G_\frm Y,G_\frm Y')\\
&\cong\prod_\frm\Hom(C_\frm Y,C_\frm Y').
\end{aligned}
\]
Here the second isomorphism uses the torsion equivalence and $G_\frm G_\Om\cong G_\frm$; the third uses the local MGM identities. Thus the component functor is fully faithful, and the product functor is its quasi-inverse.

Finally the local version of \textup{(ii)} gives
$C_\frm G_\Om\cong C_\frm G_\frm G_\Om\cong C_\frm G_\frm\cong C_\frm$,
where the middle step uses preservation of sums by $G_\frm$ and
orthogonality, not preservation of sums by $C_\frm$.
Likewise $C_\frm C_\Om\cong C_\frm$ by preservation of products.
Thus the global MGM equivalence corresponds to the local ones.
\end{proof}

\begin{remark}[Support and cosupport]\label{rem:mgm-support}
By the general theory of support and cosupport \cite{Neeman,BIK,NY},
$D_{\Om\text{-tors}}(R)$ consists of the complexes whose small support
is contained in $\Om$, and $D_{\Om\text{-comp}}(R)$ consists of those
whose cosupport is contained in $\Om$. Here small support and cosupport
are defined by the nonvanishing of $k(\frp)\otimes_R^L X$ and
$\mathrm{RHom}_R(k(\frp),X)$, respectively, with
$k(\frp)=R_\frp/\frp R_\frp$.
\end{remark}

\begin{proposition}[Compatibility with topological completion]
\label{prop:mgm-topological}
Let $U:D(\LR)\to D(R)$ be the forgetful functor. There is a natural
isomorphism $U\Lambda_\Om\cong C_\Om U$. In particular, $U$ restricts to
\[
D_{\mathrm{pf}}(\LR)\longrightarrow D_{\Om\text{-comp}}(R).
\]
This restricted functor need not be full or essentially surjective.
\end{proposition}
\begin{proof}
The comparison is Proposition~\ref{prop:global-comparison}.
For $M\in D_{\mathrm{pf}}(\LR)$ we have $\Lambda_\Om M\cong M$,
so $UM$ lies in the essential image of the reflector $C_\Om$.
For non-fullness take $R=k$ a field and $M=\prod_{n\ge1}k$ with the
product topology. Both $M$ and $k$ are profinite. A nonzero linear
functional on $M$ vanishing on the dense direct sum exists by extending
a basis of the quotient. It is not continuous. Since the embeddings of
abelian categories into their derived categories in degree zero are
fully faithful, this gives a morphism outside the image of $U$.

For failure of essential surjectivity, take $R=k$ to be a finite
field and put $V=\bigoplus_{n\ge1}k$. Since $\Om=\{0\}$,
every complex of $k$-vector spaces is derived $\Om$-complete.
However, $V$ admits no Hausdorff linearly compact linear topology:
by the duality of linearly compact vector spaces, every such space
is topologically isomorphic to a product $k^J$ for some set $J$.
This product is finite if $J$ is finite and uncountable otherwise,
whereas $V$ is countably infinite. If $UX\cong V[0]$ for some
$X\in D_{\mathrm{pf}}(\LR)$, exactness of $U$ would give
$U(H^0(X))\cong V$, contradicting this observation.
\end{proof}

\begin{example}[The MGM equivalence over the integers]\label{ex:mgm-Z}
For $R=\mathbb Z$, the two-term localization complex gives
$T_{(p)}\cong(\mathbb Z[1/p]/\mathbb Z)[-1]$ for each prime $p$.
Hence $T_\Om\cong(\mathbb Q/\mathbb Z)[-1]$. By Corollary~\ref{cor:algebraic-derived-completion}, since $\mathbb Z$ is
projective, $C_\Om(\mathbb Z)\cong\widehat{\mathbb Z}\cong\prod_p\mathbb Z_p$.
The MGM identities give
\[
G_\Om(\widehat{\mathbb Z})\cong(\mathbb Q/\mathbb Z)[-1],\qquad
C_\Om((\mathbb Q/\mathbb Z)[-1])\cong\widehat{\mathbb Z}.
\]
Unlike Matlis--Macdonald duality, this equivalence is covariant.
\end{example}

\section{Further questions and directions}
\label{sec:open}

We conclude with several questions suggested by the
preceding results. Some concern alternative proofs
of the structural theorems established in this paper,
while others point towards further developments of
Matlis--Macdonald duality.

\begin{enumerate}[
    label=\textbf{Q\arabic*.},
    leftmargin=*,
    itemsep=3pt
]

\item \textbf{Matlis reflexivity and completeness.}
The proof of Theorem~\ref{thm:reflexive} relies on
the criterion of Belshoff, Enochs and Garc\'ia Rozas
\cite{BER}, recalled in Lemma~\ref{lem:reflexive}.
Can one prove directly, without using the minimax characterization in this criterion,
that every $\Om$-separated Matlis reflexive module
is finitely generated and $\Om$-adically complete?
Can the duality developed in Section~\ref{sec:four}
provide an alternative approach to this result?

\item \textbf{Topological realizations of derived complete complexes.}
Proposition~\ref{prop:mgm-topological} gives a functor
$D_{\mathrm{pf}}(\LR)\to D_{\Om\text{-comp}}(R)$ which need not be full or essentially surjective.
Can its essential image be characterized intrinsically, and can the
topological information lost by forgetting the topologies be recovered
from additional structures on derived complete complexes?

\item \textbf{An intrinsic description of the monoidal product.}
The symmetric monoidal product $\odot$ introduced
in Subsection~\ref{sec:tensor} is obtained by
transporting the ordinary tensor product along
Matlis--Macdonald duality.
Proposition~\ref{prop:odot-hat} realizes $M\odot N$ as a product of Hom modules with pointwise topologies, using the continuous dual of one variable. Can this remaining use of duality be eliminated?
In particular, what is the precise relationship
between $\odot$ and the completed tensor product
$\hat\otimes$?

\item \textbf{Model structures on complexes.}
The duality of Corollary~\ref{cor:duality-general}
induces an equivalence
\[
\mathrm{Ch}(\LR)\simeq
\left(
\prod_{\frm\in\Om}
\mathrm{Ch}(\widehat R_\frm)
\right)^{\rm op},
\]
where passage to the opposite category involves
reversing the degrees of complexes.
Taking the product of the projective model
structures on the categories
$\mathrm{Ch}(\widehat R_\frm)$ and passing to
the opposite category yields a model structure
on $\mathrm{Ch}(\LR)$ whose weak equivalences
are the quasi-isomorphisms.
When $R$ is semilocal, this construction reduces
to dualizing the projective model structure on
$\mathrm{Ch}(\widehat R)$.

The compatibility of the resulting model structure
with the symmetric monoidal product on complexes
induced by $\odot$ is not automatic, since
pushout-products become pullback-products upon
passage to the opposite category.
Under what conditions on $R$ does this product
satisfy the pushout-product and unit axioms?
Since the underlying monoidal category is not closed,
we ask here only about these compatibility axioms, not about
a closed monoidal model category in the usual sense.
More generally, can one construct a model structure
on $\mathrm{Ch}(\LR)$ compatible with this product,
possibly under additional hypotheses on $R$?

\end{enumerate}

\section*{AI Use Statement}

During the preparation of this manuscript, the author
used ChatGPT (OpenAI) to assist with bibliographic
research, manuscript organization, language editing,
and the exploration of certain mathematical ideas.
The author independently evaluated the mathematical
arguments, established and verified all mathematical
results, and checked the bibliographic references,
taking full responsibility for the final content
of the work.

\end{document}